\documentclass[11pt,reqno]{amsart}
\usepackage[T1]{fontenc}
\usepackage{amsmath,amssymb,mathtools}
\usepackage[margin=1.06in]{geometry}
\usepackage{microtype}
\usepackage{xcolor}
\usepackage{tikz}
\usetikzlibrary{arrows.meta}
\usepackage[colorlinks=true,linkcolor=blue!45!black,citecolor=blue!45!black,urlcolor=blue!45!black]{hyperref}
\newtheorem{theorem}{Theorem}[section]
\newtheorem{lemma}[theorem]{Lemma}
\newtheorem{proposition}[theorem]{Proposition}
\newtheorem{corollary}[theorem]{Corollary}
\theoremstyle{definition}
\newtheorem{definition}[theorem]{Definition}
\newtheorem{remark}[theorem]{Remark}
\newtheorem{example}[theorem]{Example}
\newcommand{\C}{\mathbb C}
\newcommand{\Z}{\mathbb Z}
\newcommand{\N}{\mathbb N}
\newcommand{\V}{\mathcal{V}}
\newcommand{\TwoV}{2\mathcal{V}}
\newcommand{\A}{\mathcal A}

\newcommand{\Bord}{\operatorname{Bord}}
\newcommand{\Map}{\operatorname{Map}}
\newcommand{\Fun}{\operatorname{Fun}}
\newcommand{\GL}{\operatorname{GL}}
\newcommand{\Mat}{\operatorname{Mat}}

\newcommand{\gp}{\mathrm{gp}}
\newcommand{\gpd}{\mathrm{gpd}}
\newcommand{\fr}{\mathrm{fr}}
\newcommand{\id}{\mathrm{id}}

\newcommand{\hocolim}{\operatorname*{hocolim}}
\newcommand{\TFT}{\operatorname{TFT}}
\newcommand{\BTFT}{\operatorname{BTFT}}
\newcommand{\BDTFT}{\operatorname{BDTFT}}
\newcommand{\sSet}{\mathcal S}
\newcommand{\DTFT}{\operatorname{DTFT}}
\newcommand{\Sp}{\mathrm{Sp}}
\title[TFTs with Defects and Iterated \texorpdfstring{$K$}{K}-Theory]{2-Dimensional Topological Field Theories with Defects and Iterated $K$-Theory}
\author{Jacob Lebovic}
\email{jake0604@me.com}
\hypersetup{pdftitle={2-Dimensional Topological Field Theories with Defects and Iterated K-Theory},pdfauthor={Jacob Lebovic}}
\makeatletter
\renewcommand{\uppercasenonmath}[1]{}
\renewcommand{\@setauthors}{%
	\begin{center}
		\normalfont\normalsize\authors\par\smallskip
		\small December 2026
	\end{center}%
}
\makeatother
\begin{document}
	\begin{abstract}
		We study classifying spaces of 2-dimensional topological field theories with and without defects valued in Kapranov--Voevodsky 2-vector spaces. Using a simplicial enhancement of the bicategory of 2-vector spaces, we construct a classifying space of fully extended framed TFTs. Direct sum of TFTs gives rise to a $\Gamma$-space whose associated spectrum is $\mathbb S[B^2U(1)]$. In an effort to obtain a field-theoretic description of the iterated $K$-theory spectrum $K(ku)$, we must consider a construction which incorporates weakly invertible 1-morphisms of 2-vector spaces. We do this by considering TFTs on framed bordisms with domain walls. Using the cobordism hypothesis with singularities, we show that the classifying space obtained by considering chains of weakly invertible walls is equivalent in each rank to the classifying space for 2-vector bundles of Baas, Dundas and Rognes. Direct sum again gives rise to a $\Gamma$-space whose associated spectrum, by the work of Baas, Dundas, Richter and Rognes and Osorno, is $K(ku)$. We identify the resulting map of spectra $\mathbb S[B^2U(1)]\to K(ku)$ with the underlying spectrum map used by Ausoni to define the higher Bott element. We then construct families of defects between Dijkgraaf--Witten theories and determine which elements of $\pi_dK(ku)$ can be represented by families of TFTs over spheres for $d\geq 2$. By allowing our families to be parametrized by integral homology spheres, we obtain a more general construction of virtual TFTs over spheres. As an application, we construct a virtual family representing the half-monopole of Ausoni, Dundas and Rognes.
	\end{abstract}
	\maketitle
	
	\section{Introduction}
	
	Let $\V$ denote the category of finite-dimensional complex vector spaces and linear maps, and let $\V^\times$ be its core groupoid. Recall that direct sum and tensor product give $\V^\times$ the structure of a rig category. We can consider $\V$ as a topological category, where mapping spaces are equipped with the usual topology on complex linear maps. In this case, the group completion with respect to direct sum gives us
	\[
	|\V^\times|^{\gp}\simeq \Omega^\infty ku,
	\]
	where $ku$ is the connective complex $K$-theory spectrum. By the cobordism hypothesis \cite{Lurie}, a framed 1-dimensional topological field theory (TFT) valued in $\V$ is determined by the vector space it assigns to a positively framed point. By considering a simplicial enhancement of $\V$ in which the morphisms in degree $q$ are continuous families of linear maps parametrized by $\Delta^q$, we can construct a classifying space of 1-dimensional TFTs which recovers $|\V^\times|$. The direct sum of the vector spaces assigned to a point gives rise to a $\Gamma$-space whose associated spectrum is $ku$. We would like to understand what happens when we carry out a similar construction in dimension two, replacing $\V$ with the bicategory $\TwoV$ of Kapranov--Voevodsky 2-vector spaces \cite{KV}.
	
	There is reason to expect a relationship between such a construction and the iterated $K$-theory spectrum $K(ku)$. In \cite{BDR}, Baas, Dundas and Rognes introduced a notion of 2-vector bundles along with a classifying space for them, $|B\GL_n(\V)|$, in each rank $n$. Here $\GL_n(\V)$ denotes the monoidal groupoid of $n\times n$ matrices of vector spaces whose dimension matrices are invertible over $\Z$. The monoidal structure is given by matrix multiplication, using direct sum and tensor product of vector spaces. By the work of Baas, Dundas, Richter and Rognes \cite{BDRR}, the group completion of
	\[
	\coprod_{n\geq0}|B\GL_n(\V)|
	\]
	with respect to block sum is equivalent to $\Omega^\infty K(ku)$.
	
	Consider now the space of fully extended framed 2-dimensional TFTs valued in $\TwoV$. The cobordism hypothesis identifies this space with the core of $\TwoV$, since every object of $\TwoV$ is fully dualizable. Although the 1-morphisms of $\TwoV$ are matrices of vector spaces, only those whose dimension matrices are permutation matrices appear in its core. For example, the matrix
	\begin{equation}\label{eq:tri}
		\begin{pmatrix}
			\C&\C\\
			0&\C
		\end{pmatrix}
	\end{equation}
	defines a 1-morphism in $\TwoV$ which is weakly invertible in the sense of \cite{BDR}, but which is not an equivalence of 2-vector spaces. In an effort to obtain a field-theoretic description of $K(ku)$, we would like to construct a classifying space of TFTs which also takes into account these weakly invertible 1-morphisms.
	
	We can do this by considering TFTs on framed bordisms with singularities. In particular, we consider surfaces with domain walls and label the regions on either side of a wall separately. To each label we assign a bulk theory, allowing the same theory to occur on both sides. If the two bulk theories take the values $A$ and $B$ on positively framed points, we can use the cobordism hypothesis with singularities \cite[\S4.3]{Lurie} to construct a theory on such bordisms from a 1-morphism $A\to B$ in $\TwoV$. Thus a weakly invertible matrix such as \eqref{eq:tri} can occur as the value of an interval crossing a domain wall. By considering intervals crossing several successive walls, we can also realize the composition of these 1-morphisms in terms of TFTs.
	
	The interpretation of morphisms between TFTs in terms of defects and relative field theories is studied in \cite{JFS,Stewart}. Related geometric constructions of algebraic $K$-theory using stratified manifolds are developed in \cite{GIKK,Peng}. The construction we consider here uses chains of domain walls to obtain a simplicial space of TFTs whose realization can be compared with the classifying spaces of \cite{BDR}.
	
	In Section~2 we construct a simplicial enhancement $\TwoV_\bullet$ of $\TwoV$ by allowing the 2-morphisms in degree $q$ to be continuous families of linear maps parametrized by the topological simplex $\Delta^q$. We define the simplicial space of ordinary TFTs by
	\[
	\TFT_{2,\TwoV,q}
	=\Fun^\otimes(\Bord_2^{\fr},\TwoV_q)^\times
	\]
	and denote its realization by $\BTFT_{2,\TwoV}$. We write $\BTFT_{2,\TwoV,n}$ for the component consisting of theories which assign a 2-vector space of rank $n$ to a positively framed point.
	
	In Section~\ref{sec:singular} we use the cobordism hypothesis with singularities to construct a cosimplicial symmetric monoidal $(\infty,2)$-category $\mathsf B^\bullet$ of framed bordisms with domain walls. The category $\mathsf B^p$ has $p+1$ bulk labels and $p$ wall labels, with each wall separating two consecutively labeled bulk regions. In particular, $\mathsf B^0\simeq\Bord_2^{\fr}$. We can then consider the bisimplicial space
	\[
	\DTFT_{2,p,q}
	=\Fun^\otimes(\mathsf B^p,\TwoV_q)^\times.
	\]
	Let $\DTFT^w_{2,p,q,n}$ denote the subspace consisting of those theories which assign a rank-$n$ 2-vector space to each bulk point and a weakly invertible 1-morphism to each interval crossing a wall. We write
	\[
	\BDTFT^w_{2,n}
	=|\DTFT^w_{2,\bullet,\bullet,n}|,
	\qquad
	\BDTFT^w_2
	=\coprod_{n\geq0}\BDTFT^w_{2,n},
	\]
	where the realization is taken in both simplicial directions. We similarly define $\BDTFT^\times_{2,n}$ by restricting to theories whose wall values are equivalences of 2-vector spaces.
	
	Our first result is the following description of the homotopy types of these spaces.
	
	\begin{theorem}\label{thm:main}
		\begin{enumerate}
			\item There is an equivalence
			\[
			\BTFT_{2,\TwoV}
			\simeq
			\coprod_{n\geq0}(B^2U(1))^n\mathbin{//}S_n,
			\]
			where $S_n$ acts by permuting the factors.
			\item For each $n\geq0$ there is an equivalence
			\[
			\BDTFT^w_{2,n}\simeq |B\GL_n(\V)|.
			\]
			These equivalences are compatible with block sum and its symmetric monoidal structure.
			\item There is an equivalence
			\[
			\BDTFT^\times_{2,n}
			\simeq\BTFT_{2,\TwoV,n}
			\simeq(B^2U(1))^n\mathbin{//}S_n.
			\]
			Under these identifications, the map
			\[
			\BDTFT^\times_{2,n}\longrightarrow\BDTFT^w_{2,n}
			\]
			is induced by the inclusion of monomial matrices of lines into $\GL_n(\V)$. For $n=1$ this map is an equivalence.
		\end{enumerate}
	\end{theorem}
	
	As in the case of 1-dimensional TFTs, we would like to take group completion with respect to direct sum of field theories. The direct sum of 2-vector spaces and the block sum of matrices give rise to $\Gamma$-space structures on our classifying spaces. Furthermore, the inclusion of invertible walls into weakly invertible walls is compatible with these structures, so we obtain a map between the associated spectra. Using the comparison with algebraic $K$-theory of \cite{BDRR,Osorno}, we prove the following.
	
	\begin{theorem}\label{thm:intro-k}
		\begin{enumerate}
			\item The group completion of $\BTFT_{2,\TwoV}$ with respect to direct sum gives an equivalence of grouplike $E_\infty$-spaces
			\[
			(\BTFT_{2,\TwoV})^{\gp}
			\simeq\Omega^\infty\mathbb S[B^2U(1)],
			\]
			where $\mathbb S[B^2U(1)]=\Sigma^\infty_+B^2U(1)$.
			\item The group completion of $\BDTFT^w_2$ with respect to block sum gives an equivalence of grouplike $E_\infty$-spaces
			\[
			(\BDTFT^w_2)^{\gp}\simeq\Omega^\infty K(ku).
			\]
			\item The map of spectra
			\[
			\mathbb S[B^2U(1)]\longrightarrow K(ku)
			\]
			induced by the inclusion of invertible walls into weakly invertible walls has suspension-spectrum adjoint
			\[
			B^2U(1)\longrightarrow B\GL_1(ku)
			\longrightarrow\Omega^\infty K(ku),
			\]
			where the first map is obtained from the inclusion of complex lines into the multiplicative units of $ku$. Under the identification $B^2U(1)\simeq K(\Z,3)$, the adjoint of this composite is Ausoni's $\phi$ regarded as a map of spectra \cite[\S3]{Ausoni}.
		\end{enumerate}
	\end{theorem}
	
	Ausoni uses $\phi$ to define the higher Bott element in the $V(1)$-homotopy of $K(ku)$. Part (3) of Theorem~\ref{thm:intro-k} gives a field-theoretic interpretation of this map in terms of the passage from ordinary TFTs to TFTs with weakly invertible defects.
	
	Having obtained a description of $K(ku)$ using TFTs, we would like to understand how elements of its homotopy groups can be represented by families of field theories. In Section~\ref{sec:hopf} we consider defects between Dijkgraaf--Witten theories. For example, we take the same Dijkgraaf--Witten theory for $\Z/2$ on either side of a wall and use the quaternionic Hopf bundle over $S^4$ to vary one entry of the matrix assigned to the wall. Since the bulk theories on either side agree, each wall gives a loop in $\BDTFT^w_{2,2}$. Multiplying each of these loops on the right by the inverse of the loop at the basepoint of $S^4$, we obtain a based family of loops and hence an element of $\pi_5\BDTFT^w_{2,2}$. More generally, using complex vector bundles over $S^{2k}$ representing powers of the Bott element, we obtain elements of infinite order in $\pi_{2k+1}K(ku)$ for every $k\geq1$.
	
	We can now ask which elements of $\pi_dK(ku)$ are represented by families over $S^d$ at some finite rank. We will see that all the classes we can obtain in this way for $d\geq2$ already occur in rank two. For example, in degree five we obtain a subgroup of rank one, even though $\pi_5K(ku)\otimes\mathbb Q\cong\mathbb Q^2$. This leads us to consider families parametrized by integral homology spheres. Since the plus construction of an integral homology $d$-sphere is homotopy equivalent to $S^d$ for $d\geq2$, we can apply the plus construction to the classifying map of such a family to obtain a virtual family over $S^d$.
	
	Let
	\[
	w:BBU_\otimes\longrightarrow\Omega^\infty K(ku)
	\]
	be the map obtained from the identity component $BU_\otimes$ of $\GL_1(ku)$ by delooping and mapping into algebraic $K$-theory. Write
	\[
	X=\hocolim_n\BDTFT^w_{2,n},
	\]
	where the stabilization maps are given by taking block sum with a constant rank-one theory. We denote by $\Omega_d^{\mathrm{HS}}(X)_{\mathrm{PL}}$ the group of pointed maps from oriented integral PL homology $d$-spheres to $X$ modulo pointed PL homology cobordism. Using the homology sphere bordism theorem of Hausmann and Vogel \cite{HV,Jahren}, together with our description of the spaces $\BDTFT^w_{2,n}$, we prove the following.
	
	\begin{theorem}\label{thm:intro-families}
		\begin{enumerate}
			\item For every $n\geq2$ and $d\geq2$,
			\[
			\operatorname{im}\left(
			\pi_d\BDTFT^w_{2,n}\longrightarrow\pi_dK(ku)
			\right)
			=w_*(\pi_dBBU_\otimes).
			\]
			For $d=2k+1$ with $k\geq1$, every element of this image can be obtained from a family of walls parametrized by $S^{2k}$ between two fixed rank-two bulk theories, as above. For even $d$ the image is zero.
			\item The plus construction induces a map
			\[
			\Omega_d^{\mathrm{HS}}(X)_{\mathrm{PL}}
			\longrightarrow\pi_dK(ku)
			\]
			which is surjective for $d=3$ and an isomorphism for $d\geq5$. In particular, in these degrees every element of $\pi_dK(ku)$ can be represented by a finite-rank family of TFTs with weakly invertible defects over an integral PL homology $d$-sphere.
		\end{enumerate}
	\end{theorem}
	
	In \cite{ADR}, Ausoni, Dundas and Rognes study the class of the Dirac magnetic monopole in $\pi_3K(ku)$ and show that there is a class $\varsigma$, called the half-monopole, whose double agrees with the monopole modulo torsion. As a consequence of Theorem~\ref{thm:intro-families}, we will see that the half-monopole cannot be represented by a family of TFTs parametrized by $S^3$ at any finite rank. In Section~\ref{sec:virtual-families} we use families over integral homology 3-spheres to construct a virtual family representing this class.
	
		\section*{AI statement}
	AI was used to assist in drafting this paper, though almost all ideas originated with the author or the cited sources. Regarding the mathematical content of the paper, the primary use of AI occurred in Sections 9 and 10, where specific classes in the homotopy groups of $K(ku)$ are realized through examples. The use of Dijkgraaf–Witten theories was the author's idea, but the identification of examples realizing particular classes was carried out with AI assistance. Most significantly, the author was unaware of the work \cite{HV} underlying Section 10 until AI suggested its use. The author takes full responsibility for the contents of the paper.
	
	\section{Kapranov--Voevodsky 2-vector spaces}
	\subsection{The bicategory \texorpdfstring{$\TwoV$}{2V} and its duals}
	Recall that the bicategory of KV 2-vector spaces has objects $\V^n$, with $\C$-linear functors as 1-morphisms and natural transformations as 2-morphisms. We will work with the equivalent matrix description of this bicategory (see \cite[Definition 5.9]{KV} and \cite{BDR}).
	
	\begin{definition}[The bicategory $\TwoV$]
		In the matrix description, the bicategory $\TwoV$ is given as follows.
		\begin{itemize}
			\item The objects are integers $n\geq0$, representing $\V^n$.
			\item A $1$-morphism $A:n\to m$ is an $m\times n$ matrix $(A_{ji})$ of finite-dimensional complex vector spaces, corresponding to a linear functor
			\[
			(V_i)_{i=1}^n\longmapsto\left(\bigoplus_{i=1}^n A_{ji}\otimes V_i\right)_{j=1}^m.
			\]
			\item For $A,A':n\to m$, a $2$-morphism $f:A\Rightarrow A'$ is a collection of linear maps $f_{ji}:A_{ji}\to A'_{ji}$.
			\item For $A:n\to m$ and $B:m\to l$, composition is given by matrix multiplication, i.e.
			\begin{equation}\label{eq:mult}
				(B\star A)_{ki}=\bigoplus_{j=1}^m B_{kj}\otimes A_{ji}.
			\end{equation}
			The identity $I_n$ has diagonal entries $\C$ and all other entries zero. Vertical composition of $2$-morphisms is entrywise composition and horizontal composition is induced by $\star$.
			\item The symmetric monoidal structure is given by $n\otimes m=nm$ on objects and by the Kronecker product on matrices and maps of matrices. The unit is $1$.
		\end{itemize}
		The associativity, unit and symmetry constraints are induced by the canonical isomorphisms for direct sums and tensor products of vector spaces.
	\end{definition}
	
	\begin{lemma}\label{lem:dual}
		The symmetric monoidal bicategory $\TwoV$ has duals. That is, all objects are fully dualizable and every 1-morphism has left and right adjoints.
	\end{lemma}
	\begin{proof}
		The object $n$ is self-dual. The evaluation $n\otimes n\to 1$ and coevaluation $1\to n\otimes n$ have entries $\C$ on the diagonal indexed by $(i,i)$ and zero elsewhere. Matrix multiplication identifies their triangle composites with the identity of $n$. For a matrix $A:n\to m$, the transpose dual $A^\vee:m\to n$, with entries $(A^\vee)_{ij}=A_{ji}^*$, is both a left and a right adjoint. The adjunction maps come from the ordinary evaluations and coevaluations of the finite-dimensional entries and the inclusions and projections of finite direct sums. Equivalently, the adjunctions follow from the usual Hom--tensor adjunction and finite biproducts in vector spaces. Since every 1-morphism admits both a left and a right adjoint, every object of $\TwoV$ is fully dualizable.
	\end{proof}
	
	\begin{definition}[Weakly invertible matrices {\cite{BDR}}]\label{def:w}
		For $A:n\to n$ let $d(A)=(\dim_\C A_{ji})\in\Mat_n(\N)$. We call $A$ \emph{weakly invertible} if $d(A)\in\GL_n(\Z)$, and \emph{invertible} if $A$ is an equivalence in $\TwoV$. In rank zero the empty matrix is the identity and satisfies both conditions.
	\end{definition}
	Weak invertibility is precisely invertibility of the induced map on $K_0(\V^n)$. It is closed under matrix composition, and is invariant under invertible 2-morphisms and equivalences of source and target. Every equivalence is weakly invertible.
	
	\begin{lemma}\label{lem:perm}
		A matrix of vector spaces is invertible if and only if its dimension matrix is a permutation matrix.
	\end{lemma}
	\begin{proof}
		Since $\Mat_n(\N)^\times$ consists of permutation matrices, the dimension matrix of an equivalence must be a permutation matrix. Conversely, if $d(A)$ is a permutation matrix, then the dual transpose $A^\vee$ is an inverse of $A$.
	\end{proof}
	
	\subsection{The simplicial enhancement of \texorpdfstring{$\TwoV$}{2V}}
	As in the 1-dimensional case discussed in the introduction, we would like our classifying spaces to take into account the usual topology on the groups of linear isomorphisms. To do this we consider a simplicial enhancement of $\TwoV$.
	
	Let $\Delta^q$ denote the topological simplex
	\[
	\Delta^q=\{(t_0,\ldots,t_q)\in\mathbb R^{q+1}:t_i\geq0,\ \textstyle\sum_i t_i=1\}.
	\]
	For an order-preserving map $\theta:[q]\to[r]$, write $\theta_*:\Delta^q\to\Delta^r$ for the affine map sending vertex $i$ to vertex $\theta(i)$. These maps make the topological simplices into a cosimplicial space. We will take realizations of simplicial spaces in the standard sense, i.e. as colimits in the category of spaces. For a space with several simplicial indices, we will use iterated realization.
	
	\begin{definition}[The simplicial enhancement of $\TwoV$]\label{def:coeff}
		For each $q\geq0$, we define a bicategory $\TwoV_q$ as follows.
		\begin{itemize}
			\item The objects are integers $n\geq0$.
			\item A $1$-morphism $A:n\to m$ is an $m\times n$ matrix with entries $A_{ji}=\C^{d_{ji}}$, where $d_{ji}\geq0$.
			\item A $2$-morphism $A\Rightarrow A'$ is a collection of continuous maps
			\[
			\Delta^q\longrightarrow\operatorname{Hom}_{\C}(\C^{d_{ji}},\C^{d'_{ji}}).
			\]
			\item For composition and the symmetric monoidal structure, we use the matrix operations of $\TwoV$ with pointwise composition, direct sum and tensor product of maps. We use standard ordered bases. For direct sum we concatenate bases, and for tensor product we order pairs lexicographically, with the first factor indexing the outer blocks. The associativity and unit constraints for these two operations are then identities. Right distributivity $(A\oplus B)\otimes C=(A\otimes C)\oplus(B\otimes C)$ and absorption by zero hold strictly, also on maps. Left distributivity $A\otimes(B\oplus C)\cong(A\otimes B)\oplus(A\otimes C)$ is the permutation which groups the pairs according to their second factor. The two symmetries are also permutations of the ordered bases. These are the rig category conventions of \cite[Definition 3.2]{Osorno}.
		\end{itemize}
		For $\theta:[q]\to[r]$, the symmetric monoidal functor $\theta^*:\TwoV_r\to\TwoV_q$ is the identity on objects and matrices of vector spaces and acts by precomposition with $\theta_*$ on the $2$-morphisms. Since the structural isomorphisms are constant families and precomposition preserves all the operations on maps, these functors satisfy the simplicial identities.
		
		Similarly, let $\V_q$ be the category with objects $\C^d$ and morphisms $\Delta^q\to\operatorname{Hom}_{\C}(\C^d,\C^{d'})$ and write $\GL_n(\V_q)$ for the corresponding monoidal groupoid of weakly invertible matrices.
	\end{definition}
	
	Equivalently, the entries of the matrices in $\TwoV_q$ can be regarded as finite free modules over $C(\Delta^q,\C)$, with the $2$-morphisms given by module maps. The constant unit and counit matrices of Lemma~\ref{lem:dual} give the same duals and adjunctions in each $\TwoV_q$. In particular, each of these bicategories has duals. The criterion of Lemma~\ref{lem:perm} also holds in every degree, by taking dimensions and using the constant dual lines to construct the inverse of a monomial matrix.
	
	Using the nerve constructed in Appendix~\ref{app:nerve}, we can regard each $\TwoV_q$ as an $(\infty,2)$-category, modeled by a $2$-fold complete Segal space. By the naturality of the nerve and its compatibility with products, we obtain a simplicial object in symmetric monoidal $(\infty,2)$-categories (see Appendix~\ref{app:monoidal}). Note that a $2$-morphism in $\TwoV_q$ is invertible if and only if each of its entry maps is pointwise invertible. We will see below how realization in the simplicial direction recovers the topology of the groups of linear isomorphisms.
	
	\begin{lemma}\label{lem:singular}
		There is a natural equivalence
		\begin{equation}\label{eq:parameter}
			\big|q\mapsto |N\V_q^\times|\big|\simeq |\V^\times|\simeq\coprod_{d\geq0}B\GL_d(\C),
		\end{equation}
		compatible with direct sum and tensor product. The same comparison holds for finite products of the groupoids of isomorphisms.
	\end{lemma}
	\begin{proof}
		The automorphism group of $\C^d$ in $\V_q$ is the group $C(\Delta^q,\GL_d(\C))$, since the inverse of a continuous family of invertible matrices is continuous. Writing $N$ for the ordinary nerve of a discrete category, for fixed nerve degree $r$ we therefore have
		\[
		(N\V_q^\times)_r=\coprod_{d\geq0}\operatorname{Sing}_q(\GL_d(\C)^r).
		\]
		The singular realization map $|\operatorname{Sing}_\bullet X|\to X$ is a weak homotopy equivalence. Applying it in each nerve degree and then realizing gives \eqref{eq:parameter}, since geometric realizations commute with one another and with finite products in spaces. The comparison commutes with the nerve operators and the rig operations by naturality of the singular realization map.
	\end{proof}
	The BDR convention uses Hermitian vector spaces and unitary isomorphisms. The inclusion of the corresponding topological groupoid into $\V^\times$ is a map of rig categories and induces equivalences on each automorphism-group classifying space, since $U(d)\hookrightarrow\GL_d(\C)$ is a homotopy equivalence. The same holds in the matrix and bar constructions. We may thus freely use either convention when computing their homotopy types.
	
	\section{Ordinary topological field theories}\label{sec:ordinary}
	\subsection{The ordinary framed bordism category}
	We will use the symmetric monoidal $(\infty,2)$-category $\Bord_2^{\fr}$ of framed bordisms in the two-fold complete Segal-space model of Calaque and Scheimbauer \cite[\S\S5, 7 and 9]{CS}. Recall that a framing in dimension two of a $j$-manifold $N$ is a trivialization of $TN\oplus\underline{\mathbb R}^{2-j}$. In their construction the stabilized framings of the points and 1-bordisms are induced by the framing of the surface, using the collar directions.
	
\begin{figure}[htbp]
		\centering
		\begin{tikzpicture}[
			x=1cm,y=1cm,
			font=\small,
			>=Stealth,
			boundary/.style={line width=.9pt},
			collar/.style={fill=black!15},
			corner/.style={circle,fill=black,inner sep=1.8pt}
			]
			
			% Main surface
			\fill[black!4] (0,0) rectangle (6,3.6);
			
			% Collars of the four boundary faces
			\fill[collar] (0,0) rectangle (.4,3.6);
			\fill[collar] (5.6,0) rectangle (6,3.6);
			\fill[collar] (0,0) rectangle (6,.4);
			\fill[collar] (0,3.2) rectangle (6,3.6);
			
			% Boundary of the surface
			\draw[boundary] (0,0) rectangle (6,3.6);
			
			% Interior boundaries of collars
			\draw[densely dashed,black!50]
			(.4,.4) rectangle (5.6,3.2);
			
			% Corner points
			\foreach \x in {0,6}{
				\foreach \y in {0,3.6}{
					\node[corner] at (\x,\y) {};
				}
			}
			
			% Incoming and outgoing interval components
			\node[below=5pt] at (3,0) {$I_0$};
			\node[above=5pt] at (3,3.6) {$I_1$};
			
			% Side boundaries
			\node[rotate=90] at (-.4,1.8)
			{$P\times[0,1]$};
			\node[rotate=-90] at (6.4,1.8)
			{$Q\times[0,1]$};
			
			% Corner labels
			\node[below left=3pt] at (0,0)
			{$P\times\{0\}$};
			\node[below right=3pt] at (6,0)
			{$Q\times\{0\}$};
			\node[above left=3pt] at (0,3.6)
			{$P\times\{1\}$};
			\node[above right=3pt] at (6,3.6)
			{$Q\times\{1\}$};
			
			% Collar directions near a corner
			\draw[->] (.2,.2)--(1.15,.2);
			\draw[->] (.2,.2)--(.2,1.15);
			
			% Surface label
			\node at (3,1.8) {$M$};
			
			% Birth of a circle
			\begin{scope}[shift={(8.7,0)}]
				
				% Disk component
				\fill[black!4]
				(-1.15,3.6)
				.. controls (-1.15,2.2) and (-.65,1.1)
				.. (0,1.1)
				.. controls (.65,1.1) and (1.15,2.2)
				.. (1.15,3.6)
				arc[start angle=0,end angle=180,
				x radius=1.15,y radius=.28]
				--cycle;
				
				% Outline of the disk
				\draw[boundary]
				(-1.15,3.6)
				.. controls (-1.15,2.2) and (-.65,1.1)
				.. (0,1.1)
				.. controls (.65,1.1) and (1.15,2.2)
				.. (1.15,3.6);
				
				% Outgoing circle
				\filldraw[fill=black!10,boundary]
				(0,3.6) ellipse
				[x radius=1.15,y radius=.28];
				
				\node[above=10pt] at (0,3.6) {$S^1$};
				\node at (0,2.5) {$D^2$};
				
			\end{scope}
			
		\end{tikzpicture}
		\caption{A surface bordism $M$ between
			$1$-bordisms $L_0,L_1:P\to Q$, where
			$L_0=I_0$ and $L_1=I_1\amalg S^1$.
			The shaded regions of the interval component indicate
			the collars of its boundary faces.}
		\label{fig:surface-bordism}
	\end{figure}
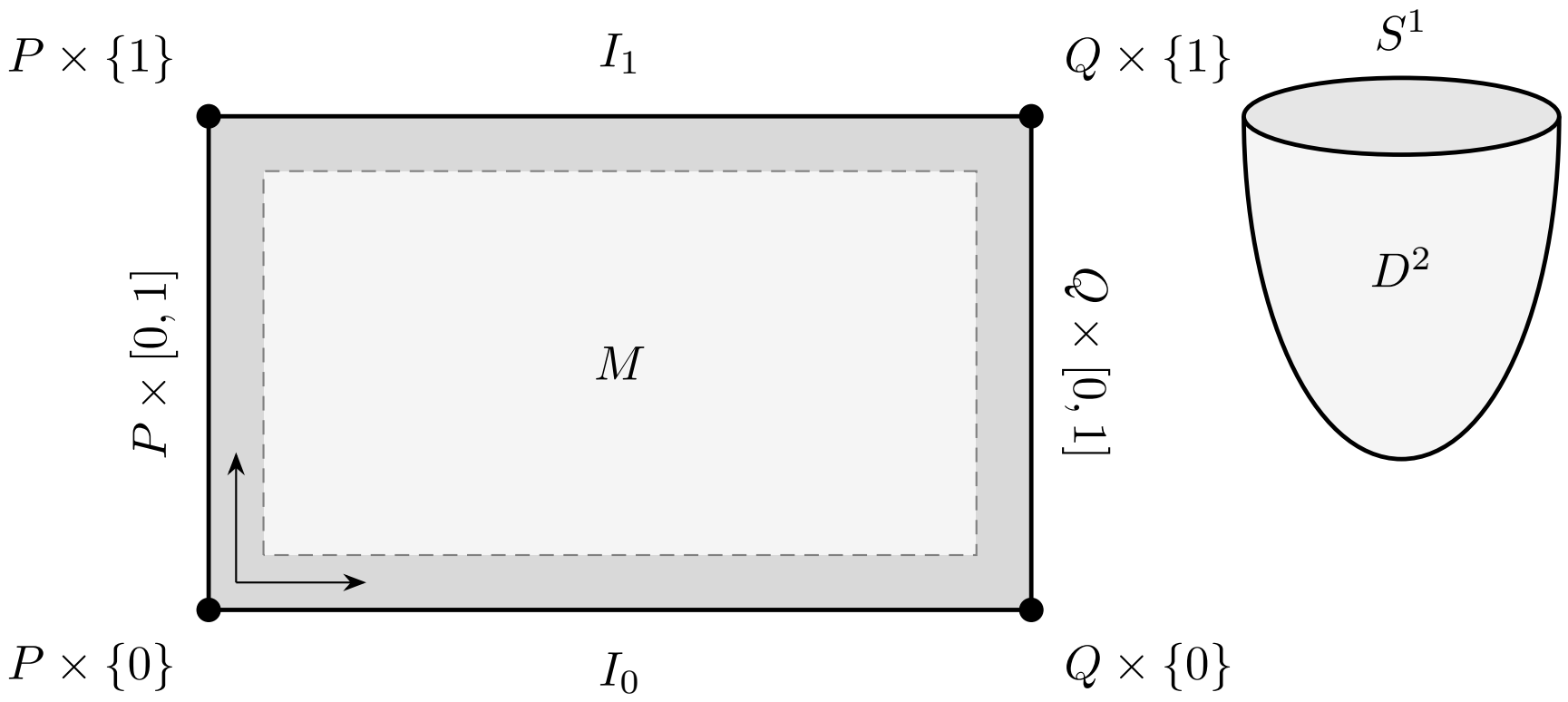

	The objects of $\Bord_2^{\fr}$ are finite sets of framed points, and its 1-morphisms are compact framed 1-manifolds with collared incoming and outgoing boundaries. Given two parallel 1-bordisms $L_0,L_1:P\to Q$, a 2-bordism from $L_0$ to $L_1$ can be represented by a compact framed surface with corners. As illustrated in Figure~\ref{fig:surface-bordism}, in addition to the incoming and outgoing 1-bordisms, the surface has side faces given by the products $P\times[0,1]$ and $Q\times[0,1]$. Horizontal composition is given by gluing along these side faces, while vertical composition is given by gluing along the incoming and outgoing 1-bordisms. The symmetric monoidal structure is given by disjoint union. We refer to Calaque and Scheimbauer for the construction of this two-fold complete Segal space, including the higher equivalences and coherences.
	
	The framed cobordism hypothesis \cite[Theorem 2.4.6]{Lurie} identifies evaluation at a positively framed point with an equivalence
	\begin{equation}\label{eq:ordinaryCH}
		\Fun^\otimes(\Bord_2^{\fr},\mathcal D)^\times
		\simeq (\mathcal D^{\mathrm{fd}})^\times,
	\end{equation}
	where $\mathcal D^{\mathrm{fd}}$ is the subcategory on the fully dualizable objects of a symmetric monoidal $(\infty,2)$-category $\mathcal D$. An object is fully dualizable in dimension two if it has a dual and its evaluation and coevaluation morphisms admit adjoints. We will apply this theorem to targets with duals, meaning that all objects have duals and all $1$-morphisms have both adjoints.
	
	\subsection{The homotopy type of the space of TFTs}
	We can now use the simplicial enhancement of our target category to construct a classifying space of TFTs. We give the definition for a simplicial object in symmetric monoidal $(\infty,d)$-categories, although our main interest will be in the case $d=2$.
	
	\begin{definition}[The simplicial space of ordinary theories]\label{def:ordinary-tft}
		Let $\mathcal C_\bullet$ be a simplicial object in symmetric monoidal $(\infty,d)$-categories with duals, with symmetric monoidal structure maps. Define the simplicial space $\TFT_{d,\mathcal C,\bullet}$ by
		\[
		\TFT_{d,\mathcal C,q}:=\Fun^\otimes(\Bord_d^{\fr},\mathcal C_q)^{\times}.
		\]
		For $\theta:[q]\to[r]$ the structure map is given by postcomposition with $\theta^*:\mathcal C_r\to\mathcal C_q$. We define the classifying space of these field theories to be
		\[
		\BTFT_{d,\mathcal C}:=|\TFT_{d,\mathcal C,\bullet}|.
		\]
		In the case $d=2$ and $\mathcal C_\bullet=\TwoV_\bullet$, let $\TFT_{2,\TwoV,q,n}$ denote the union of components consisting of theories which assign the 2-vector space of rank $n$ to a positively framed point. Write $\BTFT_{2,\TwoV,n}=|\TFT_{2,\TwoV,\bullet,n}|$. We have the decomposition
		\[
		\BTFT_{2,\TwoV}=\coprod_{n\geq0}\BTFT_{2,\TwoV,n}.
		\]
	\end{definition}
	
	Since all objects of $\TwoV_q$ are fully dualizable, we can apply the cobordism hypothesis \eqref{eq:ordinaryCH} in each degree to obtain an equivalence of simplicial spaces
	\begin{equation}\label{eq:ordinary-evaluation}
		\TFT_{2,\TwoV,\bullet}\simeq \TwoV_\bullet^\times.
	\end{equation}
	Thus we can compute the homotopy type of $\BTFT_{2,\TwoV}$ by describing the equivalences of 2-vector spaces in each degree and then realizing.
	
	By Lemma~\ref{lem:perm}, this calculation reduces to a description of matrices of lines. We write $\mathcal L_q$ for the monoidal groupoid of lines and continuous families of line isomorphisms over $\Delta^q$, with tensor product.
	
	\begin{theorem}\label{thm:ordinary-space}
		For each $n\geq0$ there is a natural equivalence
		\[
		\BTFT_{2,\TwoV,n}\simeq (B^2U(1))^n\mathbin{//}S_n,
		\]
		where the symmetric group acts by permutation of the factors.
	\end{theorem}
	\begin{proof}
		By Lemma~\ref{lem:perm}, the equivalences of the object $n$ in $\TwoV_q$ are precisely the monomial matrices of lines. Such a matrix is determined by a permutation $\sigma\in S_n$ and a tuple $(L_i)_{i=1}^n$ of lines, with entry $L_i$ in position $(\sigma(i),i)$ and zero elsewhere. An invertible $2$-morphism between two such matrices exists only if they have the same underlying permutation, in which case it is given by a tuple of isomorphisms of the corresponding lines in $\mathcal L_q$. In terms of this description, the composition of $(\sigma,(L_i))$ followed by $(\tau,(M_i))$ is given by
		\[
		(\tau\sigma,(M_{\sigma(i)}\otimes L_i)_{i=1}^n).
		\]
		
		We can describe the sub-bicategory consisting of the object $n$, its equivalences and the invertible $2$-morphisms between them using the bicategorical Grothendieck construction of \cite[Definition 7.2]{CCG}. Consider the diagram of bicategories
		\[
		\Phi_q:BS_n^{\mathrm{op}}\longrightarrow\operatorname{Bicat}
		\]
		which assigns to the single object of $BS_n$ the one-object bicategory $B(\mathcal L_q^n)$ associated to the monoidal groupoid $\mathcal L_q^n$. For each permutation $\sigma\in S_n$, the corresponding functor is given on $1$-morphisms by
		\[
		\Phi_q(\sigma)((L_i)_{i=1}^n)
		=(L_{\sigma(i)})_{i=1}^n
		\]
		and acts similarly on $2$-morphisms by permuting the factors.
		
		Since both $BS_n$ and $B(\mathcal L_q^n)$ have a single object, the Grothendieck construction $\int_{BS_n}\Phi_q$ also has a single object. Its $1$-morphisms are pairs $(\sigma,(L_i))$ consisting of a permutation and a tuple of lines. When $\sigma=\tau$, a $2$-morphism
		\[
		(\sigma,(L_i))\Rightarrow(\tau,(M_i))
		\]
		is given by a tuple of isomorphisms $L_i\to M_i$ in $\mathcal L_q$, and there are no such $2$-morphisms when $\sigma\neq\tau$. The composition of $1$-morphisms in the Grothendieck construction is given by
		\[
		(\tau,(M_i))\circ(\sigma,(L_i))
		=(\tau\sigma,\Phi_q(\sigma)((M_i))\otimes(L_i))
		=(\tau\sigma,(M_{\sigma(i)}\otimes L_i)_{i=1}^n).
		\]
		Comparing with the composition of monomial matrices above, we see that $\int_{BS_n}\Phi_q$ is equivalent to the sub-bicategory of $\TwoV_q$ consisting of the object $n$, its equivalences and the invertible $2$-morphisms between them.
		
		To compute the classifying space of this bicategory we use the homotopy colimit description of Carrasco, Cegarra and Garz\'on \cite[Theorem 7.3]{CCG}. We first explain how to pass between their conventions and ours. In Appendix~\ref{app:nerve} we use the Duskin nerve $N_{\mathrm D}$, whose $p$-simplices are normal lax functors, while their geometric nerve allows all lax functors. By \cite[Theorem 6.3]{CCG}, the inclusion of the normal lax functors induces a homotopy equivalence on realization. Also, in their convention for $[p]$ there is an arrow $j\to i$ for $i\leq j$. Reindexing by $i\mapsto p-i$ and reversing the barycentric coordinates identifies the realizations in the two conventions. Both comparisons are natural with respect to permutations of the factors and the simplicial operators in $q$.
		
		Writing $\TwoV_{q,n}^\times$ for the rank-$n$ component of the core of $\TwoV_q$, we can therefore apply Proposition~\ref{prop:app-comparison} and the homotopy colimit description to obtain
		\begin{align*}
			\TwoV_{q,n}^\times
			&\simeq \left|N_{\mathrm D}\left(\int_{BS_n}\Phi_q\right)\right|\\
			&\simeq \hocolim_{BS_n^{\mathrm{op}}}|N_{\mathrm D}(\Phi_q)|\\
			&\simeq \hocolim_{BS_n^{\mathrm{op}}}(B|\mathcal L_q|)^n\\
			&\simeq (B|\mathcal L_q|)^n\mathbin{//}S_n.
		\end{align*}
		Here $B|\mathcal L_q|$ denotes the delooping of the classifying space of the monoidal groupoid $\mathcal L_q$, and the homotopy quotient is taken with respect to the permutation action on the factors.
		
		Since the above equivalences are natural in $q$, using the cobordism hypothesis \eqref{eq:ordinary-evaluation} and Definition~\ref{def:ordinary-tft} we have
		\begin{align*}
			\BTFT_{2,\TwoV,n}
			&\simeq \hocolim_{[q]\in\Delta^{\mathrm{op}}}
			\TwoV_{q,n}^\times\\
			&\simeq \hocolim_{[q]\in\Delta^{\mathrm{op}}}
			\bigl((B|\mathcal L_q|)^n\mathbin{//}S_n\bigr)\\
			&\simeq \left(B\left(
			\hocolim_{[q]\in\Delta^{\mathrm{op}}}|\mathcal L_q|
			\right)\right)^n\mathbin{//}S_n\\
			&\simeq (B^2\C^\times)^n\mathbin{//}S_n\\
			&\simeq (B^2U(1))^n\mathbin{//}S_n.
		\end{align*}
		For the third equivalence we use that realization commutes with finite products and homotopy colimits, and hence with the bar construction and homotopy quotients. The fourth equivalence follows from Lemma~\ref{lem:singular} applied to the groupoid of lines, compatibly with tensor product. The last equivalence is induced by the inclusion $U(1)\hookrightarrow\C^\times$. For $n=0$ both sides are contractible.
	\end{proof}
	
	\subsection{The group completion of \texorpdfstring{$\BTFT_{2,\TwoV}$}{BTFT}}
	Having computed the homotopy type of $\BTFT_{2,\TwoV}$, we would like to construct a spectrum associated to this space using direct sum of field theories. Recall that on objects of $\TwoV$ we have $n\oplus m=n+m$, while on $1$- and $2$-morphisms $\oplus$ is given by block sum of matrices, with symmetry isomorphisms given by the corresponding block permutation matrices. In each degree $q$, this gives a symmetric monoidal structure on the core of $\TwoV_q$ and hence a special $\Gamma$-space, as described in Appendix~\ref{app:monoidal}. Using the equivalence \eqref{eq:ordinary-evaluation}, we can transfer this structure to the simplicial space of TFTs. In particular, if $b$ is a positively framed point, the direct sum of two TFTs $Z$ and $W$ is determined by
	\[
	(Z\oplus W)(b)=Z(b)\oplus W(b).
	\]
	By the cobordism hypothesis, this determines $Z\oplus W$ on all bordisms up to a contractible space of choices. The coherences for direct sum of TFTs are inherited from the symmetric monoidal structure on $\TwoV_q^\times$. Since this construction is natural in $q$ and realization commutes with finite products, we obtain a special $\Gamma$-space whose value on $1_+$ is $\BTFT_{2,\TwoV}$.
	
	We will also use the equivalent description of special $\Gamma$-spaces in terms of $E_\infty$-spaces, regarding a $\Gamma$-space as a covariant functor on finite pointed sets. After group completion we can pass to the associated connective spectrum by the equivalence between grouplike $E_\infty$-spaces and connective spectra, which we denote by $\operatorname{sp}$.
	
	\begin{proposition}\label{prop:free}
		With respect to the $\Gamma$-structure above, there is a natural equivalence of $E_\infty$-spaces
		\[
		\BTFT_{2,\TwoV}\simeq\operatorname{Free}_{E_\infty}(B^2U(1))
		=\coprod_{n\geq0}(B^2U(1))^n\mathbin{//}S_n,
		\]
		where $\operatorname{Free}_{E_\infty}$ denotes the free commutative monoid in spaces. Consequently there are equivalences
		\[
		(\BTFT_{2,\TwoV})^{\gp}\simeq\Omega^\infty\mathbb S[B^2U(1)],\qquad
		\operatorname{sp}\big((\BTFT_{2,\TwoV})^{\gp}\big)\simeq\mathbb S[B^2U(1)].
		\]
	\end{proposition}
	\begin{proof}
		By Theorem~\ref{thm:ordinary-space}, the space of rank-one theories is equivalent to $B^2U(1)$. Its inclusion into $\BTFT_{2,\TwoV}$ therefore extends to a map of $E_\infty$-spaces
		\[
		\operatorname{Free}_{E_\infty}(B^2U(1))\longrightarrow\BTFT_{2,\TwoV}.
		\]
		To see that this map is an equivalence, we consider direct sum of rank-one theories before realizing in $q$. Under evaluation at a point, the map in rank $n$ is given by
		\[
		(\TwoV_{q,1}^\times)^n\mathbin{//}S_n
		\longrightarrow\TwoV_{q,n}^\times.
		\]
		An equivalence of rank-one theories corresponds to a line, so the direct sum of $n$ such equivalences gives a diagonal matrix of lines. Permuting the summands gives the corresponding permutation matrix. Thus the displayed map is a map over $BS_n$, where the projection on the right assigns to a monomial matrix its underlying permutation.
		
		In the Grothendieck construction of Theorem~\ref{thm:ordinary-space}, every permutation acts on $B(\mathcal L_q^n)$ by an equivalence. By \cite[Theorem 7.4]{CCG}, the homotopy fiber of the projection on the right is therefore the classifying space of $B(\mathcal L_q^n)$. The map on homotopy fibers is induced by the functor taking a tuple of lines to the diagonal matrix with those entries. Since these are precisely the monomial matrices lying over the identity permutation, with isomorphisms given entrywise, this functor is an equivalence. It follows that the map over $BS_n$ is an equivalence. Realizing in $q$ gives the desired equivalence in each rank, since realization commutes with finite products and homotopy quotients.
		
		By the calculation of Segal in \cite[Proposition 3.6]{Segal}, the spectrum associated to this free $E_\infty$-space is $\mathbb S[B^2U(1)]$. Since we will use the suspension-spectrum adjunction to identify a map out of this spectrum in Section~\ref{sec:comparison-map}, we recall how this calculation follows from the universal properties of group completion and the free $E_\infty$-space. For any connective spectrum $E$, we have
		\begin{align*}
			\Map_{\Sp_{\geq0}}(\operatorname{sp}((\BTFT_{2,\TwoV})^{\gp}),E)
			&\simeq\Map_{\operatorname{CMon}(\sSet)}(\BTFT_{2,\TwoV},\Omega^\infty E)\\
			&\simeq\Map_{\sSet}(B^2U(1),\Omega^\infty E)\\
			&\simeq\Map_{\Sp_{\geq0}}(\Sigma^\infty_+B^2U(1),E).
		\end{align*}
		Here $\operatorname{CMon}(\sSet)$ denotes the category of $E_\infty$-spaces. The first equivalence uses the universal property of group completion, the second uses that of the free $E_\infty$-space, and the third is the suspension-spectrum adjunction. The spectrum equivalence follows by Yoneda.
	\end{proof}
	
	\section{Framed bordisms with singularities}\label{sec:singular}
	
	Having constructed a spectrum from the classifying space of ordinary 2-dimensional TFTs, we would like to understand its relationship with the iterated $K$-theory spectrum $K(ku)$. Since $B^2U(1)\simeq K(\Z,3)$, we have
	\[
	\pi_*\mathbb S[B^2U(1)]\otimes\mathbb Q
	\cong H_*(K(\Z,3);\mathbb Q)
	\cong \Lambda_{\mathbb Q}(x_3),\qquad |x_3|=3.
	\]
	In particular, $\pi_5\mathbb S[B^2U(1)]\otimes\mathbb Q=0$, whereas by the rational calculation of Ausoni and Rognes \cite[Theorem 3.3 and Remark 3.4]{AR}, we have $\pi_5K(ku)\otimes\mathbb Q\cong\mathbb Q^2$. Thus, if we wish to obtain a field-theoretic description of $K(ku)$, we need to extend our construction.
	
	Recall that in constructing $\BTFT_{2,\TwoV}$ we took the core of $\TwoV_q$ in each simplicial degree. By Lemma~\ref{lem:perm}, the only $1$-morphisms which occur in this core are the matrices whose dimension matrices are permutation matrices. This excludes, for example, the weakly invertible matrix \eqref{eq:tri}. As suggested in the introduction, we can incorporate such matrices by allowing our bordisms to have domain walls.
	
	\subsection{Framed bordisms with domain walls}
	The defects we consider are domain walls, which are distinguished curves in a surface or marked points in a transverse 1-bordism. We refer to the regular part of such a surface as the \emph{bulk} and to the label of a connected region of the bulk as its \emph{phase}. We equip each wall with a coorientation, i.e. a choice of positive normal direction, so that the regions incident to the wall are distinguished by their sides. The walls may be closed curves or meet the incoming and outgoing 1-bordisms, but we will not consider junctions of walls or walls terminating in the interior of the surface.
	
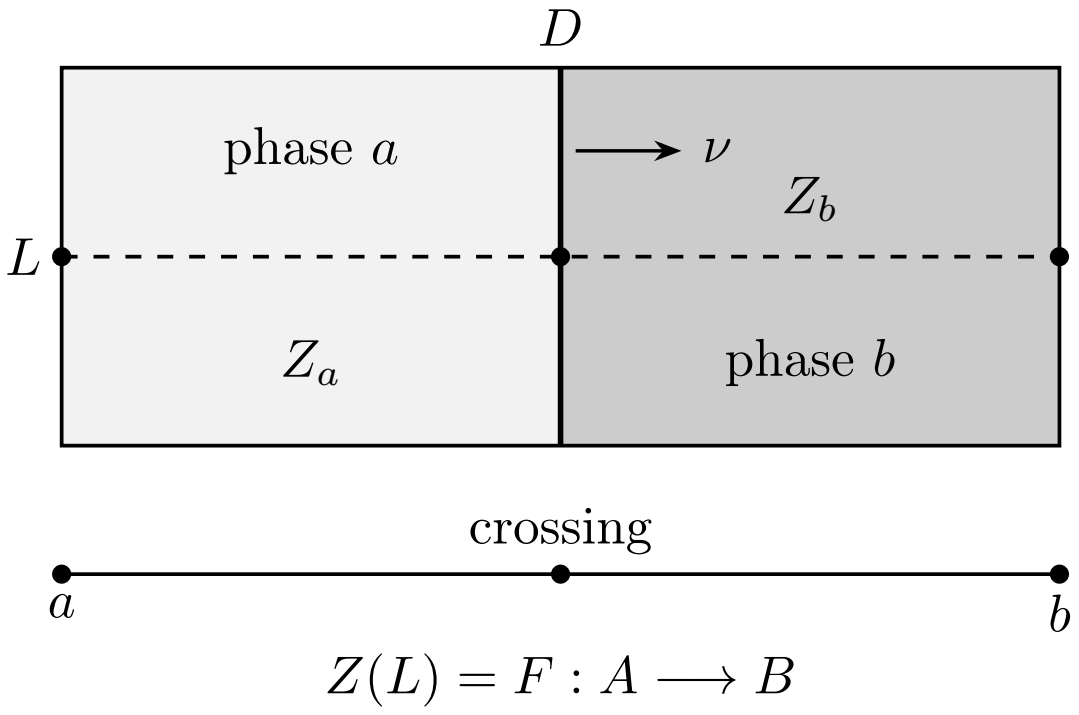
\begin{figure}[htbp]
		\centering
		\begin{tikzpicture}[x=1cm,y=1cm,font=\small,>=Stealth,
			wall/.style={line width=1.05pt},
			normal/.style={-{Stealth[length=1.8mm]},line width=.65pt},
			edge/.style={line width=.7pt}]
			\fill[black!5] (0,0) rectangle (3.3,2.5);
			\fill[black!20] (3.3,0) rectangle (6.6,2.5);
			\draw[edge] (0,0) rectangle (6.6,2.5);
			\draw[wall] (3.3,0)--(3.3,2.5) node[above] {$D$};
			\draw[normal] (3.4,1.95)--(4.1,1.95) node[right] {$\nu$};
			\node at (1.65,1.95) {phase $a$};
			\node at (4.95,.55) {phase $b$};
			\draw[dashed,edge] (0,1.25)--(6.6,1.25);
			\foreach \x in {0,3.3,6.6} \fill (\x,1.25) circle (1.8pt);
			\node[left] at (0,1.25) {$L$};
			\node at (1.65,.55) {$Z_a$};
			\node[above] at (4.95,1.35) {$Z_b$};
			\draw[edge] (0,-.85)--(6.6,-.85);
			\foreach \x in {0,3.3,6.6} \fill (\x,-.85) circle (1.8pt);
			\node[below] at (0,-.85) {$a$};
			\node[below] at (6.6,-.85) {$b$};
			\node[above] at (3.3,-.85) {crossing};
			\node at (3.3,-1.55) {$Z(L)=F:A\longrightarrow B$};
		\end{tikzpicture}
		\caption{A surface with one wall separating phases labeled $a$ and $b$. The horizontal interval $L$ crosses the wall in its positive normal direction. A TFT assigns to this interval a $1$-morphism $F:A\to B$, where $A$ and $B$ are the values of the bulk theories at the endpoints.}
		\label{fig:single-wall}
	\end{figure}

	Consider, for example, the surface in Figure~\ref{fig:single-wall}. We label the regions on either side of the wall by $a$ and $b$ and assign bulk theories $Z_a$ and $Z_b$ to these labels. If $Z_a$ and $Z_b$ take the values $A$ and $B$ on positively framed points, a TFT extending these bulk theories assigns to the interval $L$ a 1-morphism $F:A\to B$. We may take $Z_a=Z_b$, as we will do in Section~\ref{sec:hopf}.
	
	In order to consider several successive walls, we label the phases by $0,\ldots,p$ and use wall labels $w_i$ for walls between phases $i-1$ and $i$, with the positive normal pointing from $i-1$ to $i$. We denote a positively framed point of phase $i$ by $b_i$ and the interval with a single crossing of $w_i$ by $e_i:b_{i-1}\to b_i$, where the interval is directed along the positive normal. Taking $a=i-1$ and $b=i$ in Figure~\ref{fig:single-wall} and equipping the surface with the product framing gives the identity 2-morphism of $e_i$. Thus, if the value of a TFT on $e_i$ is $F_i$, its value on this surface is $1_{F_i}$.
	
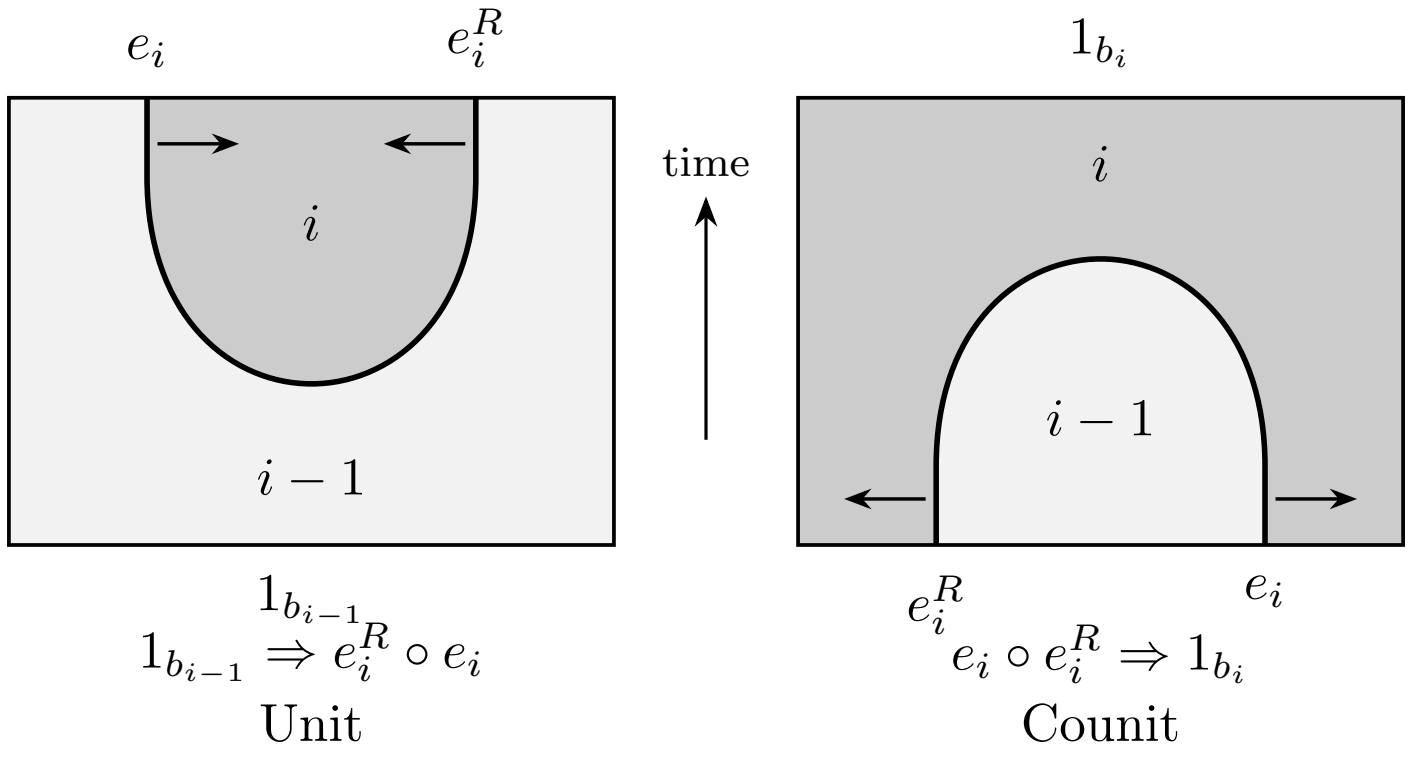
\begin{figure}[htbp]
		\centering
		\begin{tikzpicture}[x=.87cm,y=.87cm,font=\small,>=Stealth,
			wall/.style={line width=1.05pt}, normal/.style={-{Stealth[length=1.8mm]},line width=.65pt}]
			\fill[black!5] (0,0) rectangle (4.6,3.4);
			\fill[black!20] (1.05,3.4)--(1.05,2.8)
			..controls (1.05,.7) and (3.55,.7)..(3.55,2.8)--(3.55,3.4)--cycle;
			\draw[line width=.7pt] (0,0) rectangle (4.6,3.4);
			\draw[wall] (1.05,3.4)--(1.05,2.8)
			..controls (1.05,.7) and (3.55,.7)..(3.55,2.8)--(3.55,3.4);
			\draw[normal] (1.13,3.05)--(1.75,3.05);
			\draw[normal] (3.47,3.05)--(2.85,3.05);
			\node at (2.3,2.45) {$i$};
			\node at (2.3,.5) {$i-1$};
			\node[above=2pt] at (1.05,3.4) {$e_i$};
			\node[above=2pt] at (3.55,3.4) {$e_i^R$};
			\node[below=2pt] at (2.3,0) {$1_{b_{i-1}}$};
			\node at (2.3,-.83) {$1_{b_{i-1}}\Rightarrow e_i^R\circ e_i$};
			\node at (2.3,-1.35) {Unit};
			\begin{scope}[shift={(6,0)}]
				\fill[black!20] (0,0) rectangle (4.6,3.4);
				\fill[black!5] (1.05,0)--(1.05,.6)
				..controls (1.05,2.7) and (3.55,2.7)..(3.55,.6)--(3.55,0)--cycle;
				\draw[line width=.7pt] (0,0) rectangle (4.6,3.4);
				\draw[wall] (1.05,0)--(1.05,.6)
				..controls (1.05,2.7) and (3.55,2.7)..(3.55,.6)--(3.55,0);
				\draw[normal] (.97,.35)--(.35,.35);
				\draw[normal] (3.63,.35)--(4.25,.35);
				\node at (2.3,.95) {$i-1$};
				\node at (2.3,2.9) {$i$};
				\node[below=2pt] at (1.05,0) {$e_i^R$};
				\node[below=2pt] at (3.55,0) {$e_i$};
				\node[above=2pt] at (2.3,3.4) {$1_{b_i}$};
				\node at (2.3,-.83) {$e_i\circ e_i^R\Rightarrow 1_{b_i}$};
				\node at (2.3,-1.35) {Counit};
			\end{scope}
			\draw[-{Stealth[length=2mm]},line width=.6pt] (5.3,.8)--(5.3,2.65);
			\node[above,font=\scriptsize] at (5.3,2.65) {time};
		\end{tikzpicture}
		\caption{Bending a wall creates or removes a pair of crossings with opposite coorientations. With the corresponding framing conventions, these surfaces represent the unit and counit of $e_i\dashv e_i^R$.}
		\label{fig:wall-adjunction}
	\end{figure}

	We can also bend the wall so that a transverse slice intersects it twice. The coorientation points in opposite directions along the slice at the two crossings, as illustrated in Figure~\ref{fig:wall-adjunction}. We choose the framings on the bends so that the two crossings represent $e_i$ and its right adjoint $e_i^R$. The bend creating the pair gives the unit $1_{b_{i-1}}\Rightarrow e_i^R\circ e_i$, while the bend removing the pair in the other phase gives the counit $e_i\circ e_i^R\Rightarrow 1_{b_i}$. Gluing these surfaces as in the triangle identities gives a wall isotopic to a straight one. Thus the value of a wall in a TFT must admit an adjoint, but its unit and counit need not be invertible. For example, the matrix in \eqref{eq:tri} has right adjoint given by its dual transpose, even though the unit of the adjunction is not an isomorphism.
	
\begin{figure}[htbp]
		\centering
		\begin{tikzpicture}[x=.95cm,y=.95cm,font=\small,>=Stealth,
			wall/.style={line width=1.05pt}, norm/.style={-{Stealth[length=1.8mm]},line width=.7pt}]
			% Two curved walls, straight in collars of the incoming and outgoing faces.
			\fill[black!5] (0,0) rectangle (9,3.8);
			\fill[black!15] (2.8,0)--(2.8,.5)..controls (2.8,1.2) and (2.1,1.4)..(2.5,2.0)
			..controls (2.9,2.6) and (2.8,2.9)..(2.8,3.3)--(2.8,3.8)
			--(6.15,3.8)--(6.15,3.3)..controls (6.15,2.7) and (6.8,2.55)..(6.45,1.9)
			..controls (6.1,1.3) and (6.15,1)..(6.15,.5)--(6.15,0)--cycle;
			\fill[black!25] (6.15,0)--(6.15,.5)..controls (6.15,1) and (6.1,1.3)..(6.45,1.9)
			..controls (6.8,2.55) and (6.15,2.7)..(6.15,3.3)--(6.15,3.8)--(9,3.8)--(9,0)--cycle;
			\draw[line width=.75pt] (0,0) rectangle (9,3.8);
			\draw[wall] (2.8,0)--(2.8,.5)..controls (2.8,1.2) and (2.1,1.4)..(2.5,2.0)
			..controls (2.9,2.6) and (2.8,2.9)..(2.8,3.3)--(2.8,3.8);
			\draw[wall] (6.15,0)--(6.15,.5)..controls (6.15,1) and (6.1,1.3)..(6.45,1.9)
			..controls (6.8,2.55) and (6.15,2.7)..(6.15,3.3)--(6.15,3.8);
			\node[above] at (2.8,3.8) {$w_1$};
			\node[above] at (6.15,3.8) {$w_2$};
			\node at (1.4,2.7) {$0$}; \node at (4.5,2.7) {$1$}; \node at (7.75,2.7) {$2$};
			\draw[norm] (2.85,3.45)--(3.5,3.45);
			\draw[norm] (6.2,3.45)--(6.85,3.45);
			\draw[dashed,line width=.7pt] (0,1.9)--(9,1.9);
			\node[left] at (0,1.9) {$L$};
			\node[left] at (0,0) {$L_0$};
			\node[left] at (0,3.8) {$L_1$};
			\node[right,align=left] at (9,2.85) {\scriptsize side\\[-2pt]\scriptsize face};
			% Extracted interval, separated from surface by a little whitespace.
			\draw[line width=.8pt] (0,-1.15)--(9,-1.15);
			\foreach \x in {0,2.8,6.15,9} \fill (\x,-1.15) circle (1.8pt);
			\node[below=3pt] at (0,-1.15) {$b_0$};
			\node[below=3pt] at (9,-1.15) {$b_2$};
			\node[above=3pt] at (2.8,-1.15) {$w_1$};
			\node[above=3pt] at (6.15,-1.15) {$w_2$};
			\node[below=3pt] at (1.4,-1.15) {$0$};
			\node[below=3pt] at (4.48,-1.15) {$1$};
			\node[below=3pt] at (7.58,-1.15) {$2$};
			\draw[norm] (3.18,-.82)--(3.83,-.82);
			\draw[norm] (6.53,-.82)--(7.18,-.82);
			\node at (4.5,-2.02) {$e_2\circ e_1:b_0\longrightarrow b_2$};
		\end{tikzpicture}
		\caption{A surface with walls of types $w_1$ and $w_2$. A transverse cut $L$ gives a bordism representing the composite $e_2\circ e_1$. The two walls remain disjoint, with a region of phase $1$ between them.}
		\label{fig:chain-walls}
	\end{figure}
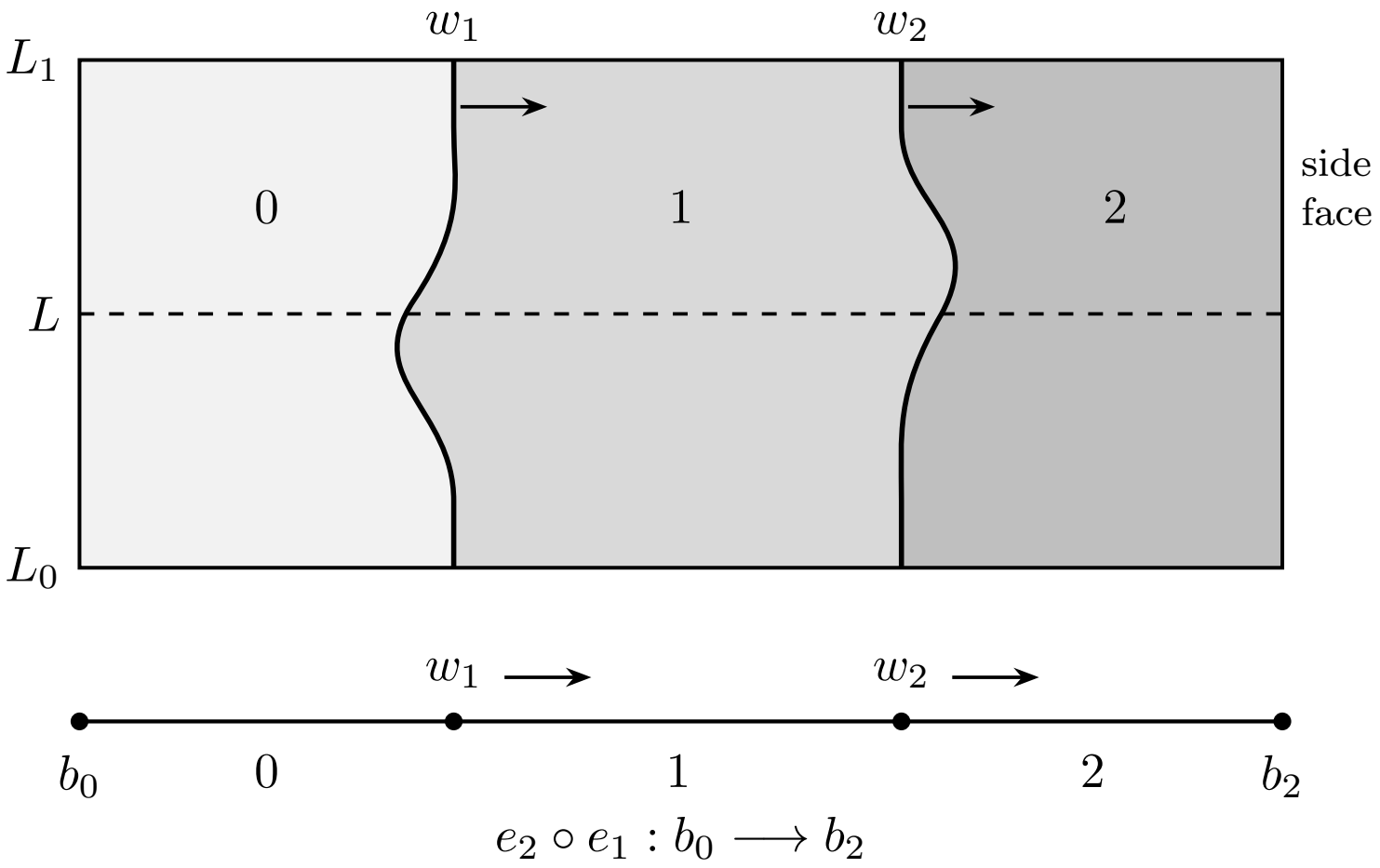

	By Lemma~\ref{lem:dual}, all 1-morphisms of $\TwoV$ have left and right adjoints, so we can use weakly invertible matrices as values of the crossing intervals. To take into account the composition of these matrices, consider the transverse interval $L$ in Figure~\ref{fig:chain-walls}. It intersects two walls and hence represents the composite $e_2\circ e_1$. The two marked points are separated by a region of phase $1$, and the composition of the corresponding 1-bordisms is given by gluing along a point of that phase.
	
\begin{figure}[htbp]
		\centering
		\begin{tikzpicture}[x=1cm,y=1cm,font=\small,>=Stealth,
			wall/.style={line width=1.05pt},
			normal/.style={-{Stealth[length=1.8mm]},line width=.65pt},
			edge/.style={line width=.7pt}]
			\fill[black!20] (0,0) circle (2);
			\fill[black!5] (0,0) circle (1.35);
			\fill[white] (0,0) circle (.7);
			\draw[edge] (0,0) circle (2);
			\draw[edge] (0,0) circle (.7);
			\draw[wall] (0,0) circle (1.35);
			\draw[normal] (1.38,0)--(1.9,0);
			\node at (0,1.025) {$i-1$};
			\node at (-1.68,0) {$i$};
			\draw[edge] (45:1.35)--(2.15,1.9) node[right] {$w_i$};
			\draw[edge] (-35:.7)--(2.15,-1.8) node[right] {$S^1\times\{-1\}$};
			\draw[edge] (0,-2)--(-2.15,-2.0) node[left] {$S^1\times\{1\}$};
		\end{tikzpicture}
		\caption{An annulus with a closed wall labeled $w_i$. The positive normal points from the inner region to the outer region. The inner and outer boundary circles are entirely in phases $i-1$ and $i$, respectively.}
		\label{fig:closed-wall}
	\end{figure}
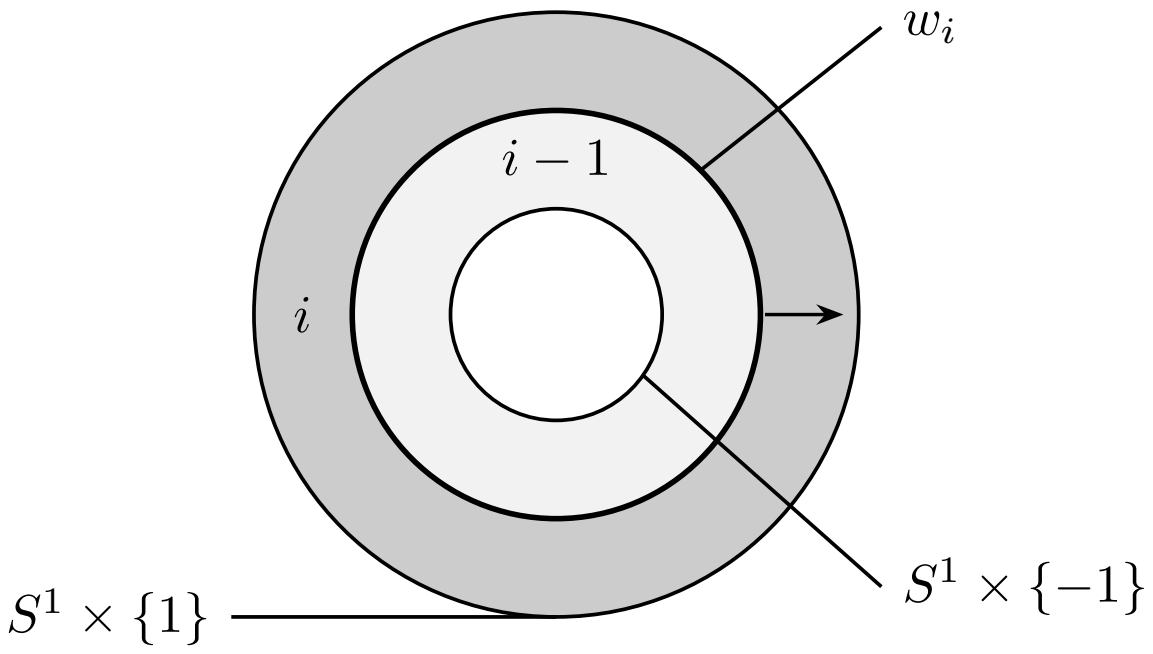

	Walls need not meet the boundary of a surface. For example, in the annulus $S^1\times[-1,1]$ we can take the wall $S^1\times\{0\}$, with phases $i-1$ and $i$ on the negative and positive sides respectively (Figure~\ref{fig:closed-wall}). With the product framing compatible with the framed crossing, this annulus gives a bordism from the circle of phase $i-1$ to the circle of phase $i$. A TFT valued in $\TwoV$ assigns to it a linear map between the vector spaces assigned to these circles. We will compute such a map in Section~\ref{sec:hopf}.
	
	\subsection{The chain bordism categories}
	We would like to use the cobordism hypothesis with singularities to describe the space of TFTs on the bordisms above. For this we specify the corresponding singularity datum in the sense of Lurie \cite[Definition Sketch 4.3.2 and Remarks 4.3.3--4.3.4]{Lurie}. Since we are interested in domain walls, we will only need data of length one, with discrete labels and two-point links.
	
	\begin{definition}[The chain singularity datum $\mathcal W_p$]\label{def:chaindatum}
		For $[p]\in\Delta$, we define the singularity datum $\mathcal W_p=(\mathcal W_p^0,X_1,\zeta_1,E_1\to X_1)$ as follows.
		\begin{itemize}
			\item The length-zero datum is $\mathcal W_p^0=(X_0,\zeta_0)$, where $X_0=\{0,\ldots,p\}$ is the space of bulk labels and $\zeta_0=X_0\times\mathbb R^2$.
			\item The space of wall labels is $X_1=\{w_1,\ldots,w_p\}$, with $\zeta_1=X_1\times\mathbb R$.
			\item $E_1\to X_1$ is the bundle of compact zero-manifolds with relative $\mathcal W_p^0$-structure whose fiber over $w_i$ consists of two points, one labeled $i-1$ and one labeled $i$. We refer to this fiber as the link of $w_i$. The relative framing on the link is taken with respect to the added directions $\zeta_{1,w_i}\oplus\mathbb R$, corresponding to the tangent direction along the wall and the radial direction. We choose these framings so that, in the standard frame of $\zeta_1$, the link represents $b_{i-1}^\vee\otimes b_i$.
		\end{itemize}
		The normal interval from $i-1$ to $i$ specifies the coorientation. The trivial bundles $\zeta_0$ and $\zeta_1$ prescribe the framed tangential structures on the regular and singular strata respectively. In degree $p=0$ this is the ordinary framed datum.
	\end{definition}
	
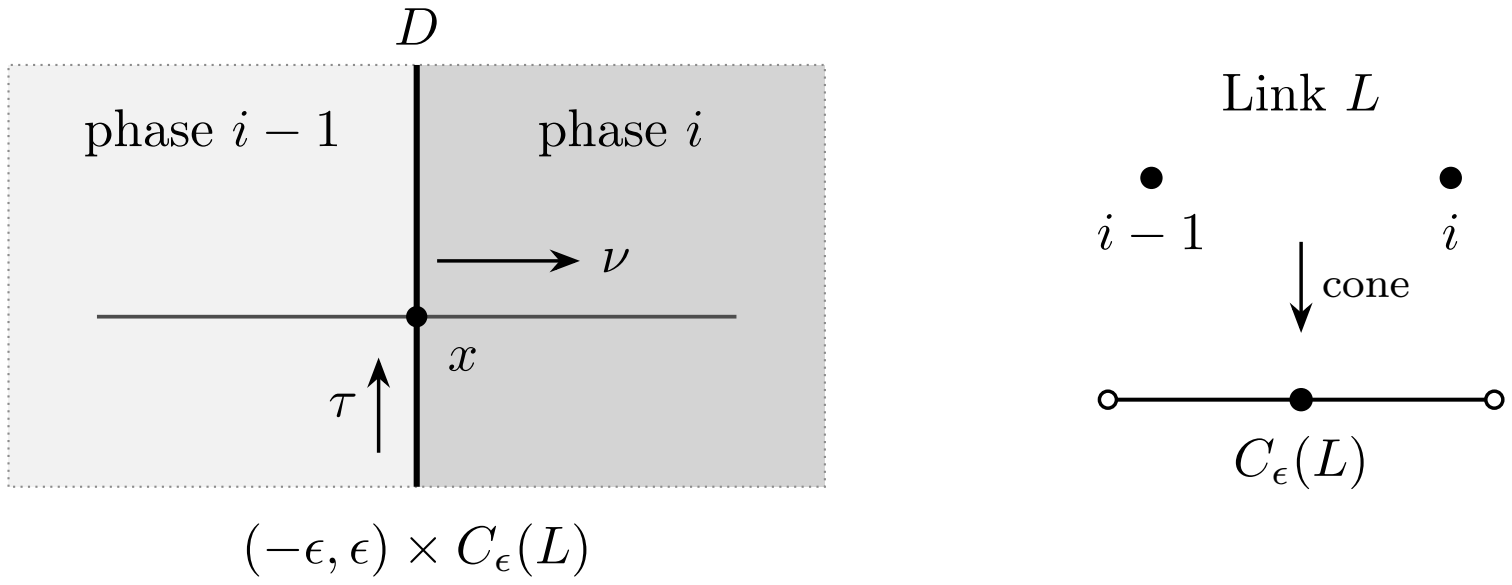
\begin{figure}[htbp]
		\centering
		\begin{tikzpicture}[x=.9cm,y=.9cm,font=\small,>=Stealth,
			wall/.style={line width=1.15pt}, arrow/.style={-{Stealth[length=2mm]},line width=.65pt}]
			\fill[black!5] (0,0) rectangle (3,3.1);
			\fill[black!17] (3,0) rectangle (6,3.1);
			\draw[black!45,densely dotted] (0,0) rectangle (6,3.1);
			\draw[wall] (3,0)--(3,3.1);
			\node[above] at (3,3.1) {$D$};
			\node at (1.5,2.6) {phase $i-1$};
			\node at (4.5,2.6) {phase $i$};
			\draw[black!70,line width=.7pt] (.65,1.25)--(5.35,1.25);
			\fill (3,1.25) circle (2pt);
			\node[below right=2pt] at (3,1.25) {$x$};
			\draw[arrow] (3.15,1.66)--(4.2,1.66) node[right] {$\nu$};
			\draw[arrow] (2.72,.25)--(2.72,.95) node[midway,left] {$\tau$};
			\node[below] at (3,-.12) {$(-\epsilon,\epsilon)\times C_\epsilon(L)$};
			\begin{scope}[shift={(8.0,0)}]
				\node at (1.5,2.9) {Link $L$};
				\fill (.4,2.27) circle (2.1pt) node[below=3pt] {$i-1$};
				\fill (2.6,2.27) circle (2.1pt) node[below=3pt] {$i$};
				\draw[arrow] (1.5,1.8)--(1.5,1.13) node[midway,right] {\scriptsize cone};
				\draw[line width=.75pt] (.08,.64)--(2.92,.64);
				\draw[fill=white,line width=.65pt] (.08,.64) circle (1.6pt);
				\draw[fill=white,line width=.65pt] (2.92,.64) circle (1.6pt);
				\fill (1.5,.64) circle (2.2pt);
				\node[below=3pt] at (1.5,.64) {$C_\epsilon(L)$};
			\end{scope}
		\end{tikzpicture}
		\caption{A neighborhood of a point on a cooriented wall. The transverse link $L$ consists of two points, and its cone is the transverse interval with a distinguished origin. The tangent direction $\tau$ and positive normal direction $\nu$ are indicated.}
		\label{fig:wall-link}
	\end{figure}

	To see how this datum specifies the local geometry of the bordisms, consider a point on a wall labeled $w_i$. Let $L$ denote its two-point link. Locally, a neighborhood of the wall is the product of an open interval in the wall with the cone
	\[
	C_\epsilon(L)=(L\times[0,\epsilon))/(L\times\{0\}).
	\]
	The cone is an interval in which the two half-intervals lie in phases $i-1$ and $i$, and the origin is the distinguished crossing point (Figure~\ref{fig:wall-link}). In dimension two, the tangent direction along the wall and the radial direction into either regular region determine the relative framing in this neighborhood.
	
	More generally, for a bordism of dimension $j=1,2$ with singular stratum $D$, a framing on the regular part is a trivialization of its tangent bundle stabilized by $\underline{\mathbb R}^{2-j}$. Along $D$, with wall label map $\ell:D\to X_1$, the framed structure includes an identification
	\[
	TD\oplus\underline{\mathbb R}^{2-j}\cong \ell^*\zeta_1.
	\]
	The local neighborhoods of $D$ are the fiberwise cones on the pullback $\ell^*E_1\to D$. In these neighborhoods the framings on the regular sheets are the ones induced by the framing on $D$ and the relative link framings in Definition~\ref{def:chaindatum}. This compatibility is part of the framed structure, in addition to the coorientation and the phase labels. At a boundary of a bordism the local descriptions must agree with the product structures in the collars.
	
	Although $p$ determines the set of possible wall labels, a bordism may have any number of components with a given label. Since the labels are discrete, each connected regular region has a constant bulk label and each connected wall has a constant wall label. We can therefore describe bordisms with $\mathcal W_p$-structure using labeled manifolds with embedded walls.
	
	\begin{definition}[The chain bordism category $\mathsf B^p$]\label{def:bord}
		Let $\mathsf B^p=\Bord_2^{\mathcal W_p}$ be the symmetric monoidal $(\infty,2)$-category of bordisms with $\mathcal W_p$-singularities of Lurie \cite[Definition Sketch 4.3.2 and Remark 4.3.9]{Lurie}. Using compact representatives with collars, we can describe the objects, 1-morphisms and 2-morphisms as follows. Throughout, we use the stabilized framings on the strata and the compatible conical neighborhoods described above.
		\begin{itemize}
			\item The objects are pairs $(P,\lambda)$, where $P$ is a finite zero-manifold framed in dimension two and $\lambda:P\to X_0$ is a label map.
			\item A $1$-bordism $P\to Q$ is a tuple $(L,D,\lambda,\ell,\tau)$, where
			\begin{enumerate}
				\item $L$ is a compact $1$-manifold with collared boundary identified with the incoming $P$ and outgoing $Q$.
				\item $D\subset\operatorname{int}(L)$ is a finite set of cooriented crossing points.
				\item $\lambda:L\setminus D\to X_0$ and $\ell:D\to X_1$ are locally constant maps.
				\item $\tau$ is a choice of stabilized framing of each regular stratum of $L\setminus D$, with the compatible framed singular-stratum data at $D$.
			\end{enumerate}
			At a crossing $d$ with $\ell(d)=w_i$, the negative and positive sides have labels $i-1$ and $i$ respectively, with the relative framing specified by the link. The endpoint labels and framings restrict to those of $P$ and $Q$.
			\item Given parallel $1$-bordisms $L_0,L_1:P\to Q$, a surface bordism $L_0\Rightarrow L_1$ is a tuple $(M,D,\lambda,\ell,\tau)$ with the following data.
			\begin{enumerate}
				\item A compact $2$-manifold with corners $M$, with collared boundary faces identified with $L_0$, $L_1$, $P\times[0,1]$, and $Q\times[0,1]$. These identifications agree on the corners. Empty faces are permitted.
				\item A compact properly embedded $1$-manifold $D\subset M$, with coorientation and the framed stratum and link data of $\mathcal W_p$. The boundary of $D$ consists of its intersections with $L_0$ and $L_1$. It is disjoint from the side faces.
				\item Locally constant maps $\lambda:M\setminus D\to X_0$ and $\ell:D\to X_1$.
				\item $\tau$ is a choice of framing of the tangent bundle of each regular stratum of $M\setminus D$.
			\end{enumerate}
			Along a component labeled $w_i$, the incident bulk labels are $i-1$ on the negative side and $i$ on the positive side. The local conical structures agree with these labels and framings. On the incoming and outgoing faces the wall data restrict to the marked crossings of $L_0$ and $L_1$, and all structures are products in the face collars. There are no interior wall endpoints or junctions.
		\end{itemize}
		The source and target maps are given by restriction to the incoming and outgoing faces. The identity bordisms are cylinders with the induced labels and product walls. We compose bordisms by gluing along collars, requiring the labels, framings and walls to agree there. For surfaces, gluing along the side faces gives horizontal composition, while gluing along the incoming and outgoing $1$-bordisms gives vertical composition. The symmetric monoidal structure is given by disjoint union, with the higher equivalences and coherences supplied by Lurie's construction.
	\end{definition}
	
	We take $b_i$ and $e_i$ to be the standard framed points and crossing intervals described in the preceding subsection, using the relative link framings of Definition~\ref{def:chaindatum}.
	
	\subsection{The cobordism hypothesis with singularities}
	We can now describe a TFT on $\mathsf B^p$ in terms of its restriction to the regular bordisms and its values on the intervals crossing walls. For this we take as given Lurie's cobordism hypothesis with singularities in the form stated below for the datum $\mathcal W_p$. For a formulation in terms of categorical spectra, see \cite[Definition 6.3.1 and Theorem 6.3.5]{Masuda}.
	
	For objects $A$ and $B$ of an $(\infty,2)$-category $\mathcal D$, let $\Map_{\mathcal D}(A,B)^\times$ denote the core of the mapping $(\infty,1)$-category $\Map_{\mathcal D}(A,B)$. Thus the points of this space are $1$-morphisms from $A$ to $B$ and the paths are invertible $2$-morphisms between them.
	
	\begin{theorem}[Cobordism hypothesis with length-one singularities, {\cite[Theorem 4.3.11]{Lurie}}]\label{thm:singCH}
		Let $\mathcal D$ be a symmetric monoidal $(\infty,2)$-category with duals and let $\mathcal W_p=(\mathcal W_p^0,X_1,\zeta_1,E_1\to X_1)$ be the datum of Definition~\ref{def:chaindatum}. Let $\widetilde X_1\to X_1$ be the orthonormal frame bundle of $\zeta_1$. For $\widetilde x\in\widetilde X_1$, the link with the specified frame determines an object $L_{\widetilde x}$ of $\Bord_2^{\mathcal W_p^0}$, the category of framed bordisms with only the bulk labels. The space of symmetric monoidal functors $\mathsf B^p\to\mathcal D$ is equivalent to the space of pairs consisting of a symmetric monoidal functor $Z_0:\Bord_2^{\mathcal W_p^0}\to\mathcal D$ and a homotopy-coherently $O(1)$-equivariant family
		\[
		\eta_{\widetilde x}:\mathbf 1\longrightarrow Z_0(L_{\widetilde x}),
		\qquad \widetilde x\in\widetilde X_1.
		\]
		The equivalence is natural in the target and is given by restriction to the lower singularity datum and evaluation on the conical generators (bordisms given by the cone on the specified link).
	\end{theorem}
	Here, as in the ordinary cobordism hypothesis, we take the maximal subgroupoids of the functor categories. The equivariance in the statement refers to the action on framed links and the corresponding action on the space of $1$-morphisms in the target, determined by duality. In particular, the link determines the target of the $1$-morphism assigned to the cone, once we have specified the theory $Z_0$ on regular bordisms.
	
	To apply the theorem to our wall crossings, we need to relate a conical generator whose boundary has value $A^\vee\otimes B$ to a morphism from $A$ to $B$. By duality there is an equivalence
	\begin{equation}\label{eq:bending}
		\Map_{\mathcal D}(A,B)^\times\simeq
		\Map_{\mathcal D}(\mathbf 1,A^\vee\otimes B)^\times.
	\end{equation}
	To pass from a $1$-morphism $F:A\to B$ to the corresponding morphism on the right, we compose the coevaluation $\mathbf 1\to A^\vee\otimes A$ with $1_{A^\vee}\otimes F$. Conversely, given $\eta:\mathbf 1\to A^\vee\otimes B$, we have the composite
	\[
	A\xrightarrow{1_A\otimes\eta} A\otimes A^\vee\otimes B
	\xrightarrow{\mathrm{ev}_A\otimes 1_B} B.
	\]
	The triangle identities show that these constructions are inverse to one another.
	
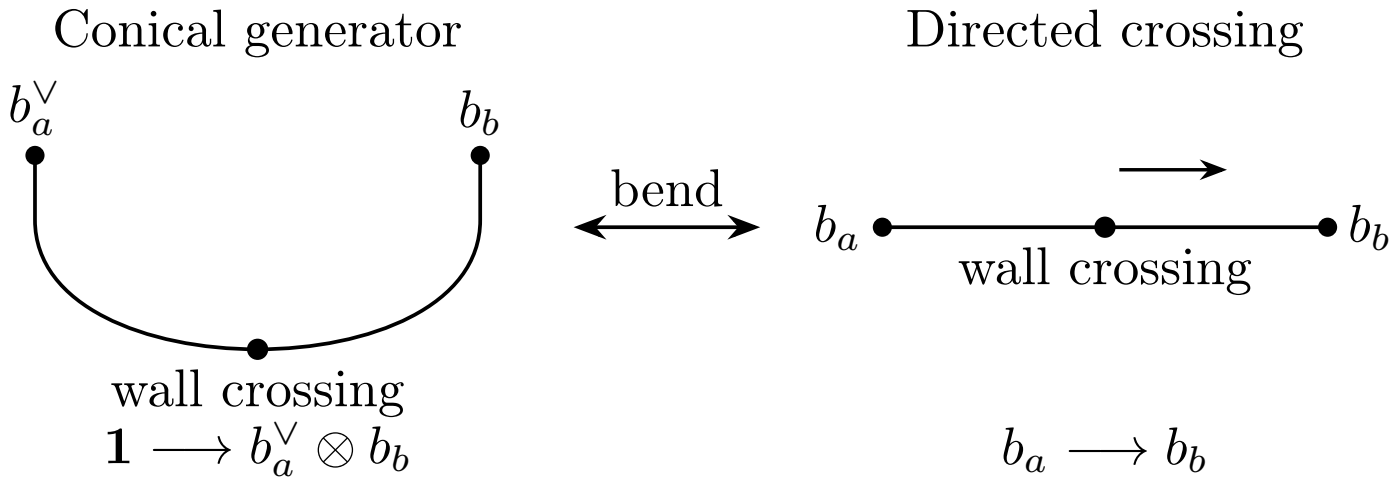
\begin{figure}[htbp]
		\centering
		\begin{tikzpicture}[x=.95cm,y=.95cm,font=\small,>=Stealth,
			wall/.style={line width=1.05pt},
			normal/.style={-{Stealth[length=1.8mm]},line width=.65pt},
			edge/.style={line width=.7pt}]
			\begin{scope}
				\node at (1.8,2.8) {Conical generator};
				\draw[edge] (.25,1.95)--(.25,1.5).. controls (.25,.3) and (3.35,.3)..(3.35,1.5)--(3.35,1.95);
				\fill (.25,1.95) circle (1.8pt) node[above] {$b_a^\vee$};
				\fill (3.35,1.95) circle (1.8pt) node[above] {$b_b$};
				\fill (1.8,.6) circle (2pt);
				\node[below] at (1.8,.6) {wall crossing};
				\node at (1.8,-.1) {$\mathbf 1\longrightarrow b_a^\vee\otimes b_b$};
			\end{scope}
			\draw[<->,edge] (4.0,1.45)--(5.3,1.45) node[midway,above] {bend};
			\begin{scope}[shift={(5.9,0)}]
				\node at (1.8,2.8) {Directed crossing};
				\draw[edge] (.25,1.45)--(3.35,1.45);
				\fill (.25,1.45) circle (1.8pt) node[left] {$b_a$};
				\fill (3.35,1.45) circle (1.8pt) node[right] {$b_b$};
				\fill (1.8,1.45) circle (2pt);
				\draw[normal] (1.9,1.85)--(2.65,1.85);
				\node[below] at (1.8,1.45) {wall crossing};
				\node at (1.8,-.1) {$b_a\longrightarrow b_b$};
			\end{scope}
		\end{tikzpicture}
		\caption{Two ways of regarding the interval with a wall crossing as a bordism. On the left both endpoints are outgoing, giving the conical generator. Here $b_a$ and $b_b$ denote positively framed points of the two phases. Bending the boundary point $b_a^\vee$ to the incoming side gives the directed crossing on the right. The framing data determining the dual boundary are suppressed.}
		\label{fig:conical-crossing}
	\end{figure}

	For the two-point links we consider, the conical generator in Theorem~\ref{thm:singCH} is a small interval containing a single defect crossing. Its two boundary points are the framed link points when the interval is regarded as a bordism from the empty manifold. Geometrically, the inverse in \eqref{eq:bending} bends one of the two outgoing boundary points to the incoming side. This gives a bordism from a point of one phase to a point of the other. Figure~\ref{fig:conical-crossing} illustrates the two descriptions of this interval. Thus the value of the conical generator can be specified by giving the $1$-morphism assigned to a wall-crossing interval. The equivariance in the theorem relates the values obtained using different tangent frames for the wall. In our singularity datum each wall label is equipped with a trivial tangent line, whose space of orthonormal frames is a free $O(1)$-torsor. We will use this in Proposition~\ref{prop:univ} to see why it suffices to specify the value of the crossing at a single frame.
	
	The values of a TFT on the intervals $e_i$ give a string of $p$ composable 1-morphisms in the target $\mathcal D$. In order to describe the space of such strings, let $\iota_1\mathcal D$ denote the underlying $(\infty,1)$-category of $\mathcal D$, obtained by retaining all objects and $1$-morphisms and only the invertible $2$-morphisms and higher coherences. As before, $(-)^\times$ denotes the maximal subgroupoid.
	
	\begin{proposition}\label{prop:univ}
		For every symmetric monoidal $(\infty,2)$-category $\mathcal D$ with duals, restriction to the positively framed bulk points and defect-crossing intervals induces a natural equivalence of spaces
		\begin{equation}\label{eq:univ}
			\Fun^\otimes(\mathsf B^p,\mathcal D)^{\times}
			\xrightarrow{\ \sim\ }\Fun([p],\iota_1\mathcal D)^{\times}.
		\end{equation}
	\end{proposition}
	\begin{proof}
		A bordism with the length-zero part of our singularity datum decomposes as a disjoint union of framed bordisms, one for each of the $p+1$ bulk labels. The corresponding symmetric monoidal bordism category is therefore the coproduct of $p+1$ copies of $\Bord_2^{\fr}$. By the ordinary cobordism hypothesis \eqref{eq:ordinaryCH}, the space of theories on this datum is equivalent to $(\mathcal D^\times)^{p+1}$.
		
		To determine the extensions of a bulk theory with point values $D_0,\ldots,D_p$, we apply Theorem~\ref{thm:singCH}. The homotopy fiber of restriction over the given bulk theory is a product of spaces of equivariant choices, one for each wall label. For the label $w_i$, the frame bundle of its trivial tangent line is the free $O(1)$-torsor $O(1)$. An equivariant section over this torsor is determined, up to a contractible choice, by its value at the chosen frame. At that frame the link has value $D_{i-1}^\vee\otimes D_i$, so the homotopy fiber of restriction is equivalent to
		\[
		\prod_{i=1}^p\Map_{\mathcal D}(\mathbf 1,D_{i-1}^\vee\otimes D_i)^\times
		\simeq\prod_{i=1}^p\Map_{\mathcal D}(D_{i-1},D_i)^\times,
		\]
		where the last equivalence is \eqref{eq:bending} and is natural under equivalences of the bulk values. By the Segal condition, a string of $p$ composable arrows of $\iota_1\mathcal D$ extends to a functor $[p]\to\iota_1\mathcal D$ up to a contractible space of choices. Hence we can identify the homotopy fiber of $\Fun([p],\iota_1\mathcal D)^\times\to(\mathcal D^\times)^{p+1}$ over $(D_0,\ldots,D_p)$ with the latter product. The evaluation map \eqref{eq:univ} lies over the equivalence on bulk theories and induces the displayed equivalence on each homotopy fiber, since evaluation on a crossing interval is obtained from evaluation on the conical generator by bending. It is therefore an equivalence, natural in $\mathcal D$.
	\end{proof}
	
	\subsection{The cosimplicial structure}
	We would like to use this description to define the maps between our bordism categories which correspond to composing adjacent wall crossings. Let $\operatorname{Cat}^{\otimes,\mathrm{dual}}_{(\infty,2)}$ denote the $(\infty,1)$-category of symmetric monoidal $(\infty,2)$-categories with duals and symmetric monoidal functors. Here we require that the objects have duals and the $1$-morphisms have both left and right adjoints. By the description of the singular bordism categories in \cite[Theorem 4.3.11 and Remarks 4.3.13--4.3.14]{Lurie}, each $\mathsf B^p$ itself has duals. Thus the left-hand side of \eqref{eq:univ}, regarded as a functor of $\mathcal D$, is represented by $\mathsf B^p$ in this category.
	
	\begin{corollary}\label{cor:cosimp}
		The categories $\mathsf B^p$ assemble into a cosimplicial object $\mathsf B^\bullet$ in $\operatorname{Cat}^{\otimes,\mathrm{dual}}_{(\infty,2)}$, with $\mathsf B^0\simeq\Bord_2^{\fr}$. For $\theta:[p]\to[q]$, the induced functor is characterized by
		\begin{equation}\label{eq:cabling}
			b_i\longmapsto b_{\theta(i)},\qquad e_i\longmapsto
			e_{\theta(i)}\circ\cdots\circ e_{\theta(i-1)+1},
		\end{equation}
		where an empty composite is an identity.
	\end{corollary}
	\begin{proof}
		Let $\theta:[p]\to[q]$ be a map in $\Delta$. For each $\mathcal D$, precomposition with $\theta$ gives a map
		\[
		\Fun([q],\iota_1\mathcal D)^\times\longrightarrow
		\Fun([p],\iota_1\mathcal D)^\times.
		\]
		As $\theta$ varies, these maps give a simplicial diagram of functors of $\mathcal D$. Using Proposition~\ref{prop:univ} and the full faithfulness of the Yoneda embedding, we obtain a cosimplicial object $\mathsf B^\bullet$, together with all the coherences for its structure maps. To determine the functor $\mathsf B^p\to\mathsf B^q$ corresponding to $\theta$, we apply the displayed map with $\mathcal D=\mathsf B^q$ to the string $b_0\xrightarrow{e_1}b_1\to\cdots\xrightarrow{e_q}b_q$ corresponding to the identity functor of $\mathsf B^q$. Restricting this string along $\theta$ gives exactly the assignments in \eqref{eq:cabling}.
	\end{proof}

	In particular, if a theory on $\mathsf B^2$ assigns matrices $A$ and $B$ to $e_1$ and $e_2$, its restriction along the inner coface assigns the matrix $B\star A$ to the single crossing of $\mathsf B^1$. In terms of the simple objects of the intermediate phase, the direct sum in the matrix multiplication formula \eqref{eq:mult} is the sum over the possible intermediate simple objects.
	
	\section{The homotopy type of the space of TFTs with defects}\label{sec:moduli}
	\subsection{The bisimplicial space of TFTs with defects}
	In Section~3 we used the simplicial structure of $\TwoV_\bullet$ to construct the classifying spaces of ordinary TFTs. Now that we have the cosimplicial object $\mathsf B^\bullet$, we can incorporate the composition of walls by allowing the source of our theories to vary as well.
	
	\begin{definition}[The bisimplicial space of TFTs with defects]\label{def:dtft}
		For $p,q\geq0$, define
		\[
		\DTFT_{2,p,q}=\Fun^\otimes(\mathsf B^p,\TwoV_q)^{\times}.
		\]
		Precomposition with the cosimplicial structure of $\mathsf B^\bullet$ and postcomposition with the simplicial structure of $\TwoV_\bullet$ give a bisimplicial space $\DTFT_{2,\bullet,\bullet}$. Let $\DTFT^w_{2,p,q,n}$ be its subspace consisting of theories $Z$ satisfying
		\[
		Z(b_i)=n\quad(0\leq i\leq p),\qquad
		d(Z(e_i))\in\GL_n(\Z)\quad(1\leq i\leq p).
		\]
		In degree $p=0$ the wall condition is vacuous. Use the superscript $\times$ for the analogous restriction to walls which are categorical equivalences. Define the classifying spaces
		\begin{equation}\label{eq:definition}
			\BDTFT^w_{2,n}:=\big|\DTFT^w_{2,\bullet,\bullet,n}\big|,\qquad
			\BDTFT^w_2:=\coprod_{n\geq0}\BDTFT^w_{2,n}.
		\end{equation}
		Here the realization is taken in both simplicial directions. We similarly define $\BDTFT^\times_{2,n}$ and $\BDTFT^\times_2$ using $\DTFT^\times_{2,\bullet,\bullet,n}$.
	\end{definition}
	An equivalence of field theories induces an isomorphism on $K_0$ at each bulk point. The naturality isomorphisms at wall crossings intertwine the induced maps on $K_0$, so the restrictions above are invariant under equivalences of field theories. All faces and degeneracies in $p$ preserve the restrictions by multiplicativity of the dimension matrix and \eqref{eq:cabling}. The operators in $q$ leave the dimensions of all matrix entries unchanged. Hence the restrictions define bisimplicial subspaces. Since colimits commute with one another, we have
	\begin{equation}\label{eq:double}
		\BDTFT^w_{2,n}\simeq\operatorname*{colim}_{q\in\Delta^{\mathrm{op}}}
		\operatorname*{colim}_{p\in\Delta^{\mathrm{op}}}\DTFT^w_{2,p,q,n}
		\simeq\big|p\mapsto|q\mapsto\DTFT^w_{2,p,q,n}|\big|.
	\end{equation}
	In wall degree zero we have the identification $\DTFT^w_{2,0,\bullet,n}\simeq\TFT_{2,\TwoV,\bullet,n}$ coming from $\mathsf B^0\simeq\Bord_2^{\fr}$.
	
	We will consider two kinds of families of TFTs with defects. If we fix $p$, a map from a space $Y$ to $|q\mapsto\DTFT^w_{2,p,q,n}|$ describes a family of theories on $\mathsf B^p$. More generally, by a family of TFTs with defects over $Y$ we mean a map $Y\to\BDTFT^w_{2,n}$. To see how the two are related, consider a family on $\mathsf B^1$. Upon realizing in the wall direction, each theory in the family gives a path between its two bulk theories. In particular, if we fix both bulk theories and identify them with the same theory $Z$, we obtain a family of loops based at $Z$. We will use this observation in Section~\ref{sec:hopf}.
	\subsection{The classifying space \texorpdfstring{$\BDTFT^w_{2,n}$}{BDTFT in rank n}}
	We first compute the realization of $\DTFT^w_{2,\bullet,\bullet,n}$ in the wall direction. In view of Proposition~\ref{prop:univ}, we would like to describe the $(\infty,1)$-category whose strings of morphisms correspond to theories with weakly invertible walls. Let $\A_{q,n}^w$ be the $(\infty,1)$-category associated to the one-object bicategory with object $n$, weakly invertible matrices as $1$-morphisms, and invertible $2$-morphisms of $\TwoV_q$. By Proposition~\ref{prop:app-homs}, its endomorphism space is the nerve of the monoidal groupoid $\GL_n(\V_q)$, with composition induced by matrix multiplication \eqref{eq:mult}. Since weak invertibility is invariant under invertible $2$-morphisms, this is a union of components of the endomorphism space of $n$ in $\iota_1\TwoV_q$.
	
	For an $(\infty,1)$-category $\A$, write
	\[
	N^{\mathrm R}(\A)_p=\Fun([p],\A)^{\times}
	\]
	for its Rezk nerve (see \cite{Rezk}), and $\A^{\gpd}$ for its groupoid completion, i.e. its localization at all morphisms. To see that $|N^{\mathrm R}(\A)|\simeq\A^{\gpd}$, let $Y$ be a space regarded as an $(\infty,1)$-category. Since $|[p]|$ is contractible, the constant simplicial space on $Y$ is equivalent to $N^{\mathrm R}(Y)$. By the adjunction between realization and the constant simplicial object and the full faithfulness of the Rezk nerve, maps from $|N^{\mathrm R}(\A)|$ to $Y$ correspond to functors $\A\to Y$. Hence the realization has the universal property of groupoid completion.
	
	\begin{proposition}\label{prop:rezk}
		Evaluation on the bulk points and wall intervals induces an equivalence of bisimplicial spaces
		\[
		\DTFT^w_{2,\bullet,\bullet,n}\simeq \bigl((p,q)\mapsto N^{\mathrm R}(\A_{q,n}^w)_p\bigr).
		\]
		Consequently $|p\mapsto\DTFT^w_{2,p,q,n}|\simeq (\A_{q,n}^w)^{\gpd}$ naturally in $q$. In particular, for each fixed $q$ the simplicial object in $p$ satisfies the Segal and completeness conditions.
	\end{proposition}
	\begin{proof}
		Applying Proposition~\ref{prop:univ} to $\mathcal D=\TwoV_q$ (which has duals by Lemma~\ref{lem:dual} and Definition~\ref{def:coeff}), we can identify $\DTFT^w_{2,p,q,n}$ with the space of strings of $p$ weakly invertible matrices between copies of $n$. An equivalence between such strings is given by equivalences at the vertices and invertible naturality data along the arrows. By Lemma~\ref{lem:perm}, these equivalences at the vertices are themselves weakly invertible. Thus the space of strings, including its equivalences, is precisely $N^{\mathrm R}(\A_{q,n}^w)_p$. The identification is natural in $p$ by Corollary~\ref{cor:cosimp} and in $q$ since evaluation on the generators commutes with restriction of the entry maps along maps of simplices. The remaining assertions follow from the description as a Rezk nerve and the description of its realization above.
	\end{proof}
	
	To compute $\BDTFT^w_{2,n}$ using Proposition~\ref{prop:rezk}, we recall the bar construction of \cite[\S3]{BDR}. For a monoidal groupoid $\mathcal M$, the groupoid in simplicial degree $p$ consists of diagrams
	\begin{equation}\label{eq:bdrnerve}
		M_{ij}\in\mathcal M\ (0\leq i<j\leq p),\qquad
		M_{jk}\star M_{ij}\xrightarrow{\sim}M_{ik}\ (i<j<k),
	\end{equation}
	with associative comparison maps on quadruples and identity data on degeneracies. Morphisms are compatible collections of isomorphisms. Restricting such a diagram to its consecutive edges gives an equivalence with $\mathcal M^p$.
	
	Note that Baas, Dundas and Rognes use the opposite order of composition in \cite[Definition 3.8]{BDR}. We can pass between the two conventions by reversing the indices, sending $(i,j)$ to $(p-j,p-i)$. Reversing the barycentric coordinates then identifies their realizations. We write $|B\mathcal M|$ using our order of composition, so that successive walls with values $A$ and $B$ compose as $B\star A$.
	
	The objects of the groupoids in \eqref{eq:bdrnerve} form the Duskin nerve of the one-object bicategory associated to $\mathcal M$. By Proposition~\ref{prop:app-comparison}, its realization is equivalent to both the groupoid completion of the associated $(\infty,1)$-category and $|B\mathcal M|$. These equivalences are natural in monoidal functors and compatible with products.
	\begin{theorem}\label{thm:rank}
		For each $n\geq0$ there is a natural weak equivalence
		\[
		\BDTFT^w_{2,n}\simeq |B\GL_n(\V)|.
		\]
	\end{theorem}
	\begin{proof}
		Write $\mathcal C^w_{q,n}$ for the one-object bicategory of the monoidal groupoid $\GL_n(\V_q)$. By definition of $\BDTFT^w_{2,n}$, Proposition~\ref{prop:rezk} and the Duskin nerve comparison above, we have
		\begin{align*}
			\BDTFT^w_{2,n}&=|\DTFT^w_{2,\bullet,\bullet,n}|\\
			&\simeq \hocolim_{[q]\in\Delta^{\mathrm{op}}}\left|N^{\mathrm R}(\A^w_{q,n})\right|\\
			&\simeq \hocolim_{[q]\in\Delta^{\mathrm{op}}}(\A_{q,n}^w)^{\gpd}\\
			&\simeq \hocolim_{[q]\in\Delta^{\mathrm{op}}}|N_{\mathrm D}(\mathcal C^w_{q,n})|\\
			&\simeq \hocolim_{[q]\in\Delta^{\mathrm{op}}}|B\GL_n(\V_q)|.
		\end{align*}
		The right-hand side is the realization of the simplicial groupoids of continuous families in the convention of \eqref{eq:bdrnerve}. For each bar degree $p$, forgetting to the consecutive entries is an equivalence with $\GL_n(\V_q)^p$, natural in $q$. For each allowable dimension matrix $D=(d_{ij})$ the corresponding component of $\GL_n(\V_q)$ is a one-object groupoid with automorphism group
		\[
		\prod_{i,j}C(\Delta^q,\GL_{d_{ij}}(\C)).
		\]
		The same argument as in Lemma~\ref{lem:singular} gives
		\[
		\big|q\mapsto |N\GL_n(\V_q)|\big|
		\simeq\coprod_{D\in\Mat_n(\N)\cap\GL_n(\Z)}\prod_{i,j}B\GL_{d_{ij}}(\C)
		\simeq |\GL_n(\V)|.
		\]
		We describe the comparison in the bar direction as well. Use the skeletal topological matrix groupoid with the same ordered-basis conventions as in Definition~\ref{def:coeff}. For fixed bar degree $p$ and groupoid nerve degree $r$, the space of triangular diagrams and $r$ composable isomorphisms of such diagrams has a disjoint union decomposition by its dimension data, with the topology on each part given by the entry and comparison isomorphisms. The equations for the comparison isomorphisms and the morphisms of diagrams are equations of continuous matrix operations. A continuous map from $\Delta^q$ into this space therefore gives precisely a diagram of the form \eqref{eq:bdrnerve} in $\GL_n(\V_q)$ together with $r$ composable isomorphisms. Conversely, such data define a continuous map, since the dimensions are constant and all the entry maps are continuous. Thus in every pair of bar and nerve degrees the $q$-direction is the ordinary singular complex of the corresponding topological space of diagrams. Evaluation of singular simplices gives a natural weak equivalence on realization in $q$, commuting with the bar and nerve operators. Taking the remaining realizations proves the desired equivalence, with the comparison to the original BDR convention given by reversal of barycentric coordinates as above. For $n=0$ both sides are contractible.
	\end{proof}

	\subsection{The \texorpdfstring{$\Gamma$}{Gamma}-structure on \texorpdfstring{$\BDTFT^w_2$}{BDTFT}}
	As in Section~3.3, we would like to define direct sum of field theories by taking direct sum of their values on the generators of the bordism category. Let $\A_q^w=\coprod_{n\geq0}\A_{q,n}^w$. The operation $\oplus$ on this category adds the ranks on objects and takes block sum of matrices on morphisms. It is compatible with composition since the mixed blocks in the product of block diagonal matrices are zero, and the symmetry is given by the block permutation matrices. As described in Appendix~\ref{app:monoidal}, this symmetric monoidal structure gives a special functor from finite pointed sets to $(\infty,1)$-categories, natural in $q$.
	
	By Proposition~\ref{prop:rezk} we can transfer the resulting structure on the Rezk nerve to the bisimplicial space of TFTs with defects. Given two theories on $\mathsf B^p$, their direct sum is the theory obtained by taking the direct sum of the values at each bulk point and the block sum of the matrices assigned to each wall crossing. The cobordism hypothesis with singularities determines the extension to bordisms up to a contractible space of choices, and the coherences for direct sum are inherited from the symmetric monoidal structure on $\A_q^w$.
	
	Taking the Rezk nerve preserves finite products, as does realization of simplicial spaces in either direction. We therefore obtain a special $\Gamma$-space whose value at $1_+$ is $\BDTFT^w_2=\coprod_n\BDTFT^w_{2,n}$. Since the comparisons of Theorem~\ref{thm:rank} are compatible with block sum and the block permutations, they give an equivalence of $E_\infty$-spaces
	\begin{equation}\label{eq:monoid}
		\BDTFT^w_2\simeq\coprod_{n\geq0}|B\GL_n(\V)|,
	\end{equation}
	where the symmetric monoidal structure on the right is the one coming from block sum in the bicategory $\GL(\V)$ of \cite[Definition 3.5 and Theorem 3.7]{Osorno}. The comparison at the level of special $\Gamma$-spaces is given in Appendix~\ref{app:monoidal}.
	
	\section{Ordinary theories and theories with defects}
	We can regard an ordinary TFT as a theory in wall degree zero. We would like to understand the resulting map from ordinary TFTs to theories with defects, beginning with the case in which every wall value is an equivalence.
	
	\begin{proposition}\label{prop:ordinary}
		The inclusion of wall degree zero induces an equivalence
		\[
		\BTFT_{2,\TwoV,n}\xrightarrow{\sim}\BDTFT^\times_{2,n}.
		\]
		Under Theorem~\ref{thm:rank}, the map $\BDTFT^\times_{2,n}\to\BDTFT^w_{2,n}$ is induced by the inclusion of the monoidal groupoid of monomial matrices of lines into $\GL_n(\V)$. In rank one this map is an equivalence.
	\end{proposition}
	\begin{proof}
		Fix a coefficient degree $q$. If we restrict the evaluation equivalence of Proposition~\ref{prop:rezk} to theories with invertible walls, we obtain the Rezk nerve of the maximal subgroupoid $(\A_{q,n}^w)^\times$. For a groupoid regarded as a space $G$, the map $G\to\Fun([p],G)^\times$ sending a point to the corresponding constant diagram is an equivalence for each $p$, since $|[p]|$ is contractible. Thus the map from degree zero into the realization of this Rezk nerve is an equivalence, naturally in $q$. Taking realization in $q$ and using Definition~\ref{def:ordinary-tft} gives the first assertion. By the description of the core in Theorem~\ref{thm:ordinary-space} and the naturality of the comparisons in Theorem~\ref{thm:rank}, the resulting map into $\BDTFT^w_{2,n}$ is induced by the inclusion of the monoidal groupoid of monomial matrices of lines. In rank one a matrix is weakly invertible precisely when its sole entry is a line, so the restrictions defining the two spaces coincide.
	\end{proof}
	
	\begin{example}[An additional loop in rank two]\label{ex:extra-loop}
		To see how the space changes when we allow weakly invertible walls, consider the matrix \eqref{eq:tri}. Its dimension matrix has determinant $1$, so Proposition~\ref{prop:univ} allows us to use it as a weakly invertible wall value. The theory with both bulk values equal to $2$ and this wall value defines a loop in $\BDTFT^w_{2,2}$ based at the ordinary theory of rank two. The dimension functor sends this loop to the unipotent matrix $\left(\begin{smallmatrix}1&1\\0&1\end{smallmatrix}\right)\in\GL_2(\Z)$, which has infinite order. By Proposition~\ref{prop:ordinary}, loops of ordinary theories have dimension monodromy in the permutation subgroup, up to conjugation. Hence this loop does not come from an ordinary family of theories. By taking block sum with $n-2$ constant rank-one theories, we obtain a loop in $\BDTFT^w_{2,n}$ whose dimension monodromy again has infinite order. Thus the inclusion of ordinary theories into theories with weakly invertible walls fails to be an equivalence in every rank $n\geq2$.
	\end{example}
	
	\section{Algebraic \texorpdfstring{$K$}{K}-theory}
	
	\subsection{The group completion theorem}
	We now take group completion with respect to direct sum, using the special $\Gamma$-space constructed in Section~5. Recall that if $P$ is the value of a special $\Gamma$-space at $1_+$, we can model its group completion $P^{\gp}$ by $\Omega BP$ using the induced coherently associative multiplication. In our case $\pi_0(\BDTFT^w_2)=\N$ with generator the rank-one theory. Using \eqref{eq:monoid}, we can identify the group completion of our classifying space with the algebraic $K$-theory space of the rig category $\V^\times$ defined in \cite[Definition 3.12]{BDR}. In other words,
	\begin{equation}\label{eq:kspace}
		(\BDTFT^w_2)^{\gp}\simeq\Omega B\left(\coprod_{n\geq0}|B\GL_n(\V)|\right)=\mathcal K(\V^\times).
	\end{equation}
	The comparison theorem of Baas--Dundas--Richter--Rognes applies to a topological rig category that is a groupoid and in which translation by each object under addition is faithful. These hypotheses hold for $\V^\times$ since all its arrows are isomorphisms and $f\mapsto\id_W\oplus f$ is injective on each morphism set. The associated ring spectrum $H(\V^\times)$ is $ku$, since additive group completion of $|\V^\times|$ with its tensor product gives the standard connective complex $K$-theory ring spectrum. Thus their Theorem 1.1 and Addendum 1.2 \cite{BDRR} yield
	\begin{equation}\label{eq:bddr}
		\mathcal K(\V^\times)\simeq\Omega^\infty K(ku).
	\end{equation}
	In order to use this equivalence to compute the spectrum associated to our $\Gamma$-space, we need a comparison which also respects the infinite loop space structures.
	
	\subsection{Comparison of the associated spectra}
	We would like to describe the comparison with algebraic $K$-theory on each of the spaces $\BDTFT^w_{2,n}$ in order to compute the classes represented by families of TFTs. Recall that for a connective ring spectrum $R$ we have the matrix ring spectrum
	\[
	M_n(R)=\operatorname{End}_R(R^{\oplus n})\simeq\prod_{i,j=1}^n R.
	\]
	The multiplication is given by composition, and $\GL_n(R)$ is the union of the components of $\Omega^\infty M_n(R)$ indexed by $\GL_n(\pi_0 R)$.
	
	\begin{proposition}\label{prop:matrix-comparison}
		The following hold.
		\begin{enumerate}
			\item There is a rank-preserving comparison
			\begin{equation}\label{eq:compare}
				c:\BDTFT^w_2\longrightarrow\coprod_{n\geq0}B\GL_n(ku)
			\end{equation}
			whose restriction $c_n$ to rank $n$ is induced by applying the additive group completion map $|\V^\times|\to\Omega^\infty ku$ to each entry of a matrix.
			\item The maps $c_n$ commute with stabilization and induce an equivalence
			\begin{equation}\label{eq:stable-comparison}
				\hocolim_n\BDTFT^w_{2,n}\xrightarrow{\simeq}B\GL_\infty(ku).
			\end{equation}
			\item There is an equivalence of infinite loop spaces for which the following diagram commutes up to homotopy for every $n$.
			\[
			\begin{array}{ccc}
				\BDTFT^w_{2,n}&\xrightarrow{c_n}&B\GL_n(ku)\\[3pt]
				\downarrow&&\downarrow\\[3pt]
				(\BDTFT^w_2)^{\gp}&\xrightarrow{\simeq}&\Omega^\infty K(ku).
			\end{array}
			\]
			Here the vertical maps are the inclusions of the indicated rank followed by group completion. The comparisons are compatible with block sum and natural with respect to taking dimensions.
		\end{enumerate}
	\end{proposition}
	\begin{proof}
		For a rig category $\mathcal R$ with associated ring spectrum $H\mathcal R$, the comparison of \cite[\S1.1]{BDRR} is induced by the stabilization map $|\mathcal R|\to\Omega^\infty H\mathcal R$ on the entries of matrices. We use this comparison for $\V_q^\times$ in each simplicial degree. It gives maps
		\[
		|B\GL_n(\V_q)|\longrightarrow B\GL_n(H(\V_q^\times))
		\]
		compatible with the simplicial operators, since restriction along maps of simplices is a strict rig functor. The comparison uses the matrix multiplication induced by the rig operations and commutes with block sum with an identity matrix.
		
		By Lemma~\ref{lem:singular}, realization of the coefficient spaces gives $|\V^\times|$ with its rig operations. Additive group completion of rig spaces is functorial and compatible with their multiplication. It commutes with realization, since realization preserves finite products and additive group completion is a left adjoint. Thus the equivalence $\left|[q]\mapsto H(\V_q^\times)\right|\simeq ku$ is induced by group completion of the realized rig space and respects the multiplication. Moreover,
		\[
		\left|[q]\mapsto\GL_n(H(\V_q^\times))\right|\simeq\GL_n(ku).
		\]
		Indeed, $\Omega^\infty$ on connective spectra and finite products of spaces commute with realization, and the invertible components in each degree are specified by the same subset $\GL_n(\Z)\subset\Mat_n(\Z)$. This equivalence respects matrix composition and block sum, since these are constructed from the addition and multiplication of the coefficient spectra. Taking bar constructions and using Theorem~\ref{thm:rank} gives \eqref{eq:compare}. We use the reversal of the bar convention in Section~5.2 on both sides, so that successive walls $A,B$ compose as $B\star A$. In this convention a wall gives the loop determined by the automorphism obtained by completing its entries. Since the hypotheses of the comparison theorem of \cite[Theorem 1.1]{BDRR} hold for $\V_q^\times$ in every degree, the stabilized maps are equivalences. Realization commutes with the homotopy colimit in rank, giving \eqref{eq:stable-comparison}.
		
		To pass from the finite-rank comparisons to a comparison of infinite loop spaces, we use Osorno's refinement of the BDRR theorem. By Appendix~\ref{app:monoidal}, the additive $\Gamma$-space of TFTs with defects is obtained by realizing Osorno's $\Gamma$-spaces for $\V_q^\times$ in $q$. Theorem 4.7 of \cite{Osorno} gives the desired refinement after group completion in each coefficient degree.
		
		In order to realize these comparisons in $q$, we use their naturality under strict rig functors. The categorical spectrum construction of \cite[\S4.3]{Osorno} is functorial under these functors. The maps in Theorem 4.5 are given by inclusion in degree zero and the column inclusions, which commute with applying a rig functor to the entries. Similarly, the identifications with the BDRR comparison in \cite[\S4.6]{Osorno} use the coefficient stabilization and matrix composition, which are natural under these functors. We can therefore use the zigzag of \cite[Corollary 4.6]{Osorno} to compare the group completions naturally in $q$ and compatibly with the maps from each rank.
		
		Since group completion commutes with realization, it remains to identify the realization of the group-completed $\Gamma$-spaces of free modules. The realization of their rank spaces computed above is compatible with block sum, so we obtain the group completion of the space of free $ku$-modules. This is $\Omega^\infty K(ku)$ since $ku$ is connective and finitely generated projective $\Z$-modules are free. This gives the bottom equivalence in the diagram.
		
		The functors $\dim:\V_q^\times\to\N$ preserve the rig operations and commute with the simplicial operators. The same comparisons apply to $\N$, whose coefficient spectrum is $H\Z$. Their naturality gives the asserted compatibility with dimensions, before and after stabilization and group completion.
	\end{proof}
	
	\begin{theorem}\label{thm:spectrum}
		There is an equivalence of connective spectra
		\[
		\operatorname{sp}\big((\BDTFT^w_2)^{\gp}\big)\simeq K(ku).
		\]
	\end{theorem}
	\begin{proof}
		The bottom map of the diagram in Proposition~\ref{prop:matrix-comparison} is an equivalence of grouplike $E_\infty$-spaces. Applying the equivalence between grouplike $E_\infty$-spaces and connective spectra gives the result. This proves part (2) of Theorem~\ref{thm:intro-k}.
	\end{proof}
	
	Having identified the spectrum associated to $\BDTFT^w_2$, we can describe linearization, the map $K(ku)\to K(\Z)$ induced by the zeroth Postnikov section $\pi:ku\to H\Z$, in terms of the wall values. Taking dimensions gives a strict rig functor $\V_q^\times\to\N$, which commutes with the simplicial operators. On the triangular diagrams of Section~5.2 it takes each matrix to its dimension matrix and each comparison isomorphism to an identity.
	
	\begin{lemma}\label{lem:comparison-naturality}
		The dimension functor induces a map of additive $E_\infty$-spaces
		\[
		\BDTFT^w_2\longrightarrow\coprod_{n\geq0}B\GL_n(\N),
		\]
		where $\GL_n(\N)=\Mat_n(\N)\cap\GL_n(\Z)$ is regarded as a discrete monoid. Under the spectrum comparisons, the induced map after group completion is $K(\pi):K(ku)\to K(\Z)$.
	\end{lemma}
	\begin{proof}
		The map of additive $E_\infty$-spaces is obtained by applying dimensions to the matrices and their comparison isomorphisms in the block-sum $\Gamma$-space. By Proposition~\ref{prop:matrix-comparison}, the comparison after group completion is natural for this functor. The resulting coefficient map $ku\to H\Z$ induces the identity on $\pi_0$, so it is the zeroth Postnikov section. Passing to connective spectra identifies the map with $K(\pi)$.
	\end{proof}
	
	In studying families of TFTs in Section~\ref{sec:virtual-families}, it will be useful to describe the group completion in terms of the plus construction. As in \cite{BDR} and \cite{BDRR}, we have
	\[
	(\BDTFT^w_2)^{\gp}\simeq\Z\times |B\GL_\infty(\V)|^+
	\simeq\Z\times B\GL_\infty(ku)^+.
	\]
	Here the stabilization maps are given by $A\mapsto A\oplus I_1$. Recall that the comparison in Proposition~\ref{prop:matrix-comparison} becomes an equivalence after stabilization. In a fixed rank it need not be an equivalence. For instance, $\BDTFT^w_{2,1}\simeq K(\Z,3)$, whereas $\pi_5 B\GL_1(ku)\cong\pi_4ku\cong\Z$.
	
	To see how the maps from the individual ranks fit together, let $T$ be the image of the constant rank-one theory in the group completion. Translating the image of a rank-$n$ theory by $-nT$ gives a point in the component of zero. Taking block sum with the constant rank-one theory adds $T$, which is precisely the additional class we subtract in rank $n+1$. The maps of $\Gamma$-spaces in the proof of Proposition~\ref{prop:matrix-comparison} preserve block sum, so these identifications are compatible with successive stabilizations on both sides of the comparison. Thus under \eqref{eq:stable-comparison} the map from the homotopy colimit to the component of zero agrees with the usual plus construction
	\[
	B\GL_\infty(ku)\longrightarrow B\GL_\infty(ku)^+.
	\]
	
	\section{The comparison map of spectra}
	\label{sec:comparison-map}
	We would now like to compare the spectra obtained from ordinary TFTs and from TFTs with weakly invertible defects. Recall from Section~6 that an ordinary TFT determines a theory in wall degree zero. Realizing in the wall direction therefore gives us a map
	\[
	j:\BTFT_{2,\TwoV}\longrightarrow\BDTFT^w_2.
	\]
	Since block sum in wall degree zero is direct sum of ordinary theories, $j$ is a map of $E_\infty$-spaces. By Proposition~\ref{prop:ordinary}, we can equivalently describe $j$ by realizing the inclusion of invertible walls into weakly invertible walls in both simplicial directions.
	
	The map $j$ induces a bijection on connected components, but by Example~\ref{ex:extra-loop} its restriction to rank $n\geq2$ fails to be an equivalence.
	
	Taking group completion, we obtain the following map of spectra
	\[
	\operatorname{sp}(j^{\gp}):\mathbb S[B^2U(1)]\longrightarrow K(ku).
	\]
	
	\begin{theorem}\label{thm:ausoni-map}
		Under the identifications of Proposition~\ref{prop:free} and Theorem~\ref{thm:spectrum}, the map $\operatorname{sp}(j^{\gp})$ is the map
		\begin{equation}\label{eq:phi}
			\phi:\mathbb S[B^2U(1)]\longrightarrow K(ku)
		\end{equation}
		whose suspension-spectrum adjoint is
		\begin{equation}\label{eq:phi-adj}
			B^2U(1)\longrightarrow B\GL_1(ku)\longrightarrow\Omega^\infty K(ku).
		\end{equation}
		The first arrow is obtained by delooping the inclusion of complex lines into the multiplicative units of $ku$. Under the identification $B^2U(1)\simeq K(\Z,3)$, the map of spectra \eqref{eq:phi} agrees with the map $\phi$ defined by Ausoni in \cite[\S3, immediately following (3.3)]{Ausoni}.
	\end{theorem}
	\begin{proof}
		Consider the diagram of additive $E_\infty$-spaces
		\[
		\begin{array}{ccc}
			\BTFT_{2,\TwoV}&\xrightarrow{\ j\ }&\BDTFT^w_2\\[3pt]
			\downarrow&&\downarrow\\[3pt]
			(\BTFT_{2,\TwoV})^{\gp}&\xrightarrow{\ j^{\gp}\ }&(\BDTFT^w_2)^{\gp}\simeq\Omega^\infty K(ku),
		\end{array}
		\]
		where the vertical maps are group completion. By the adjunctions in the proof of Proposition~\ref{prop:free}, $\operatorname{sp}(j^{\gp})$ is determined by the restriction of the upper-right composite to the rank-one space $B^2U(1)$. Under the comparison with BDR matrices this is the map
		\[
		B^2U(1)\simeq |B\GL_1(\V)|\longrightarrow\BDTFT^w_2\longrightarrow(\BDTFT^w_2)^{\gp}.
		\]
		In rank one the matrix comparison \eqref{eq:compare} is particularly simple. The groupoid $\GL_1(\V)$ consists of lines and their isomorphisms, and the map $|\V^\times|\to\Omega^\infty ku$ sends each line to its class in the space of multiplicative units, compatibly with tensor product. It follows that the displayed composite agrees with \eqref{eq:phi-adj} and factors through $BBU_\otimes$, where $BU_\otimes$ is the rank-one component of $\GL_1(ku)$, i.e. the space of virtual rank-one complex vector bundles with multiplication induced by tensor product. Thus \eqref{eq:phi-adj} is the composite of the delooping of $BU(1)\to BU_\otimes$ with the map $w:BBU_\otimes\to\Omega^\infty K(ku)$ of \cite[Equation (3.3)]{Ausoni}. Since the trivial rank-one theory is sent to the free rank-one $ku$-module, the restriction along $\mathbb S\to\mathbb S[B^2U(1)]$ is the unit of $K(ku)$. When considering positive homotopy groups we use additive translation to identify the rank-one component with the component of zero.
	\end{proof}
	
	Ausoni obtains $\phi$ as a map of commutative $\mathbb S$-algebras by applying the suspension spectrum adjunction to the map $B^2U(1)\to\GL_1(K(ku))$ induced by tensor product of rank-one $ku$-modules (see \cite[\S3]{Ausoni}). The Kronecker product also gives a symmetric monoidal structure on the category of wall data (Appendix~\ref{app:monoidal}). Establishing a coherently distributive structure with block sum and its compatibility with the ring-spectrum comparison would require an additional argument (cf. \cite[Remark 4.8]{Osorno}). For our purposes the equivalence of connective spectra in Theorem~\ref{thm:spectrum} suffices.
	
	\begin{remark}[Higher Bott element]
		One reason we are interested in the integral spectrum map $\phi$ is its role in the construction of the higher Bott element. For a prime $p\geq5$, let $V(1)$ be the Smith--Toda complex at $p$, and write $V(1)_k X=\pi_k(V(1)\wedge X)$ for a spectrum $X$. Ausoni defines the higher Bott element by
		\[
		b=\phi_*(b')\in V(1)_{2p+2}K(ku),\qquad b'\in V(1)_{2p+2}\mathbb S[K(\Z,3)]
		\]
		using the class $b'$ of \cite[Definition 2.6]{Ausoni} (see \cite[Definition 3.2]{Ausoni}). By Theorem~\ref{thm:ausoni-map}, the map $\phi$ is induced by the inclusion of invertible walls into weakly invertible walls, followed by the classifying-space and group completion constructions. In particular, $b$ comes from the suspension spectrum of the rank-one space of ordinary TFTs. Write $ku_p^\wedge$ for the $p$-completion of $ku$. By \cite[Theorem 1.1]{Ausoni}, the image of $b$ in $V(1)_*K(ku_p^\wedge)$ is non-nilpotent and satisfies
		\[
		b^{p-1}=-v_2,
		\qquad |v_2|=2p^2-2,
		\]
		where $v_2$ denotes the class inducing height-two periodicity in $V(1)$-homotopy. For each $m\geq1$ the class $(b')^m$ in $V(1)_*\mathbb S[B^2U(1)]$ maps to $b^m$, since Ausoni's map is a ring-spectrum map. The class $b$ is not the reduction of an integral or mod $p$ homotopy class \cite[Theorem 1.1 and the discussion following it]{Ausoni}. In Remark~\ref{rem:chromatic-families} we relate the integral classes constructed in Section~\ref{sec:hopf} to some of the generators in this calculation.
	\end{remark}
	
	\section{Examples of TFTs with defects}\label{sec:hopf}
	Having identified the spectrum associated to our classifying space with $K(ku)$, we would like to construct examples of field theories which represent elements of its homotopy groups. We will work with defects between 2-dimensional Dijkgraaf--Witten theories so that we can describe the bulk theories in terms of representations of finite groups and the wall values in terms of bimodules. We first construct a theory with a single wall representing a class in degree one, and then use vector bundles of multiplicity spaces to construct families representing classes in higher odd degrees.
	
	\subsection{Dijkgraaf--Witten theories and their defects}
	Let $G$ be a finite group and let $Z_G$ be the untwisted 2-dimensional Dijkgraaf--Witten theory, restricted to framed bordisms. Its value on a positively framed point is the group algebra $\C[G]$ in the bicategory of algebras and bimodules (see Freed, Hopkins, Lurie and Teleman \cite[Example 3.14]{FHLT}). In terms of 2-vector spaces this value is the category $\operatorname{Rep}(G)$ of finite-dimensional complex representations of $G$. By Maschke's theorem (see \cite[Part I]{Serre}), if $V_1,\ldots,V_n$ are representatives of the irreducible representations of $G$, we have an equivalence
	\[
	\operatorname{Rep}(G)\longrightarrow\V^n,\qquad
	V\longmapsto (\operatorname{Hom}_G(V_i,V))_{i=1}^n.
	\]
	We use this equivalence to identify the point value with $n$ in our matrix model. By the ordinary cobordism hypothesis, the framed restriction of $Z_G$ is determined by this point value.
	
	In order to describe the wall values between two copies of $Z_G$ in terms of representations, let $R=\C[G]$. A wall value can be specified by an $(R,R)$-bimodule $M$ of finite dimension over $\C$. The corresponding linear functor is $F_M=M\otimes_R-$. We recall the description of these bimodules in terms of matrices of vector spaces. For $A=(A_{ji})\in\Mat_n(\V)$ put
	\begin{equation}\label{eq:dw-bimod}
		M_A=\bigoplus_{i,j=1}^n A_{ji}\otimes_\C V_j\otimes_\C V_i^*.
	\end{equation}
	Here $V_j$ is a left $R$-module and $V_i^*$ is a right $R$-module, with $(f\cdot r)(v)=f(rv)$. By the decomposition of the semisimple algebra $R$ into matrix algebras, the $V_j\otimes V_i^*$ are precisely the simple $(R,R)$-bimodules. Thus \eqref{eq:dw-bimod} gives an equivalence of categories of matrices and bimodules. Moreover, evaluation induces
	\[
	V_i^*\otimes_R V_k\cong
	\begin{cases}\C&i=k,\\0&i\ne k.\end{cases}
	\]
	It follows that $M_A\otimes_R V_i\cong\bigoplus_j A_{ji}\otimes V_j$ and that
	\begin{align*}
		M_B\otimes_R M_A
		&\cong\bigoplus_{i,j,k} B_{kj}\otimes A_{ji}\otimes V_k\otimes V_i^*\\
		&\cong M_{B\star A}.
	\end{align*}
	The comparison isomorphisms are compatible with iterated relative tensor products, since the evaluations on the intervening pairs of dual factors are independent of the order in which we perform them. The identity matrix corresponds to the regular bimodule $R$. Hence the groupoid of bimodules for which $K_0(F_M)$ is invertible is equivalent as a monoidal groupoid, with relative tensor product, to $\GL_n(\V)$. The same description works in each coefficient degree by using the constant representations $V_j$ and continuous families of maps between the multiplicity spaces. In particular, by choosing $G$ to be the cyclic group of order $n$, which has $n$ irreducible representations, we can describe every rank-$n$ wall value for $n\geq1$ in terms of bimodule defects between copies of a framed Dijkgraaf--Witten theory.
	
	For the examples below we would like to obtain the bimodules from finite gauge data. Write $\mathsf{B}G$ for the one-object groupoid of $G$. Recall Morton's 2-linearization of finite groupoids \cite[Definition 5.1.1 and Theorem 7.1.2]{Morton}. A span of finite groupoids
	\[
	\mathsf{B}G\xleftarrow{p} X\xrightarrow{q}\mathsf{B}G
	\]
	gives a linear functor $q_!p^*:\operatorname{Rep}(G)\to\operatorname{Rep}(G)$, where $p^*$ is restriction and $q_!$ is left Kan extension along $q$. For a group homomorphism $h:H\to G$ the latter operation is given by $\C[G]\otimes_{\C[H]}-$, with the right action on $\C[G]$ induced by $h$. Disjoint union of spans gives direct sum of these functors. We take such a linear functor as the value of the interval $e_1$ in $\mathsf B^1$, and take $Z_G$ on each bulk phase. Proposition~\ref{prop:univ} then gives a framed TFT with defects with these values. The theory belongs to $\DTFT^w_{2,1,0,n}$ when the dimension matrix of $q_!p^*$ is invertible over $\Z$.
	
	Dougherty, Park and Yetter \cite{DPY} give a state-sum construction of 2-dimensional Dijkgraaf--Witten theories with codimension-one defects. Here we use finite correspondences to describe the functors assigned to wall crossings and the cobordism hypothesis with singularities to extend these data to framed bordisms.
	
	\subsection{A TFT representing an element of \texorpdfstring{$\pi_1K(ku)$}{the first homotopy group of K(ku)}}
	Let $G=\Z/2$ and denote the trivial and sign representations by $\mathbf 1$ and $\varepsilon$. Write $h:G\to G$ for the trivial homomorphism. Consider the span
	\begin{equation}\label{eq:dw-span-one}
		\mathsf{B}G\xleftarrow{p}\mathsf{B}G\amalg\mathsf{B}G\xrightarrow{q}\mathsf{B}G,
		\qquad p=\id\amalg\mathsf{B}h,\quad q=\mathsf{B}h\amalg\id.
	\end{equation}
	Let $V_{\mathrm{triv}}$ denote a vector space $V$ with the trivial action of $G$. The linear functor associated to \eqref{eq:dw-span-one} is
	\begin{equation}\label{eq:dw-wall-one}
		F(V)=q_!p^*(V)\cong(\C[G]\otimes_\C V^G)\oplus V_{\mathrm{triv}}.
	\end{equation}
	In the first summand $G$ acts by the left regular action on $\C[G]$. Indeed, left Kan extension along $\mathsf{B}h$ gives $\C[G]\otimes_\C V_G$, where $V_G$ is the vector space of coinvariants. Averaging identifies $V_G$ with $V^G$. The second summand is restriction along $\mathsf{B}h$. The corresponding bimodule is $(R\otimes_\C\mathbf 1^*)\oplus(\mathbf 1\otimes_\C R)$, where the two copies of $R$ carry the left and right regular actions respectively. Since $\C[G]\cong\mathbf 1\oplus\varepsilon$, we have
	\[
	F(\mathbf 1)\cong\mathbf 1^{\oplus2}\oplus\varepsilon,
	\qquad F(\varepsilon)\cong\mathbf 1.
	\]
	So in the matrix model of $\TwoV$ the functor $F$ is represented by
	\[
	A=\begin{pmatrix}\C^2&\C\\\C&0\end{pmatrix},\qquad
	\det d(A)=\det\begin{pmatrix}2&1\\1&0\end{pmatrix}=-1.
	\]
	Let $Z:\mathsf B^1\to\TwoV$ be the TFT with $Z(b_0)=Z(b_1)=2$ (using the above identification of $\operatorname{Rep}(G)$ with $\V^2$) and $Z(e_1)=A$. Its restrictions to the two bulk phases are equivalent to $Z_G$. By Proposition~\ref{prop:univ} and Definition~\ref{def:w}, $Z$ determines a point of $\DTFT^w_{2,1,0,2}$. Choose the endpoint identifications with $Z_G$ supplied by the homotopy fiber of the two restriction maps in Proposition~\ref{prop:univ}, using the identity identifications at the point values $2$. With these identifications, realization in the wall direction gives a loop based at $Z_G$. Taking its image under realization in the coefficient direction and group completion and translating the rank-two component to the component of zero gives an element $[Z]\in\pi_1K(ku)$.
	
	\begin{proposition}\label{prop:dw-one}
		The element $[Z]$ is the generator of $\pi_1K(ku)\cong\Z/2$.
	\end{proposition}
	\begin{proof}
		For a connective ring spectrum $R'$ we have $\pi_1K(R')\cong K_1(\pi_0R')$ (see \cite[Corollary 4]{LurieLower}). For $R'=ku$ this gives
		\[
		\pi_1K(ku)\cong\GL_\infty(\Z)_{\mathrm{ab}}
		\xrightarrow{\det}\{1,-1\}.
		\]
		The determinant is an isomorphism since the stable special linear group over $\Z$ is generated by elementary matrices, each of which is a commutator after stabilization. Under the comparison \eqref{eq:compare}, the loop determined by $Z$ maps to the loop in $B\GL_2(ku)$ determined by $A$. Taking $\pi_0$ of the matrix of entries over $ku$ gives $d(A)$. Hence $[Z]$ corresponds to $\det d(A)=-1$.
	\end{proof}
	
	The same element of $\pi_1K(ku)$ is represented by the invertible wall interchanging $\mathbf 1$ and $\varepsilon$, since its dimension matrix also has determinant $-1$. We would like to give an example which cannot be obtained from ordinary TFTs. Recall from the beginning of Section~\ref{sec:singular} that $\pi_5\mathbb S[B^2U(1)]\otimes\mathbb Q=0$ and that $\pi_5K(ku)\otimes\mathbb Q\cong\mathbb Q^2$.
	
	\subsection{A second TFT on bordisms with one wall label}
	For our construction of families we again take $G=\Z/2$, this time using the span
	\begin{equation}\label{eq:dw-span-five}
		\mathsf{B}G\longleftarrow *\amalg\mathsf{B}(G\times G)\longrightarrow\mathsf{B}G,
	\end{equation}
	where the two maps out of $*$ are induced by the inclusion of the trivial group, and the maps out of $\mathsf{B}(G\times G)$ are induced by the first and second projections, respectively. The corresponding linear functor is
	\[
	V\longmapsto (\C[G]\otimes_\C V)\oplus (V^G)_{\mathrm{triv}},
	\]
	with the regular action on the first factor of the first summand. In fact the first span gives induction of the underlying vector space and the second span gives coinvariants for the first factor of $G\times G$ with the trivial action of the second factor. The associated bimodule is $(\C[G]\otimes_\C\C[G])\oplus\C$, where the two copies of $\C[G]$ carry the left and right regular actions respectively and $\C$ is the trivial bimodule. The matrix of this bimodule is $\left(\begin{smallmatrix}\C^2&\C\\\C&\C\end{smallmatrix}\right)$.
	
	Note that the simple bimodule $\mathbf 1\otimes\mathbf 1^*$ occurs with multiplicity two. To construct a family of such wall values we can replace its multiplicity space by a complex vector space $W$ of dimension two and allow $W$ to vary. In terms of \eqref{eq:dw-bimod}, this gives the bimodule
	\[
	M_W=(W\otimes\mathbf 1\otimes\mathbf 1^*)\oplus
	(\mathbf 1\otimes\varepsilon^*)\oplus
	(\varepsilon\otimes\mathbf 1^*)\oplus
	(\varepsilon\otimes\varepsilon^*).
	\]
	
	Consider the TFT with wall functor $M_W\otimes_{\C[G]}-$, expressed in the matrix model as a functor
	\[
	Z_W:\mathsf B^1\longrightarrow\TwoV
	\]
	whose values on the positively framed points $b_0,b_1$ and the crossing interval $e_1$ are given by
	\begin{equation}\label{eq:hopf-wall}
		Z_W(b_0)=Z_W(b_1)=2,\qquad Z_W(e_1)=A_W=
		\begin{pmatrix}W&\C\\\C&\C\end{pmatrix}.
	\end{equation}
	In terms of linear functors, $Z_W(e_1):\V^2\to\V^2$ is given by
	\[
	(V_1,V_2)\longmapsto ((W\otimes V_1)\oplus V_2,V_1\oplus V_2).
	\]
	Since $d(A_W)=\left(\begin{smallmatrix}2&1\\1&1\end{smallmatrix}\right)$ has determinant one, Proposition~\ref{prop:univ} gives a theory in $\DTFT^w_{2,1,0,2}$, up to a contractible space of choices relative to its specified values. Before using these theories to construct a family over $S^4$, we would like to see what $Z_W$ assigns to some of the surfaces with domain walls considered in Section~\ref{sec:singular}. For this we use the explicit duality maps of Lemma~\ref{lem:dual}.
	
	For the ordinary bordisms of either phase, take the dual of $2$ to be $2$, and take the evaluation and coevaluation matrices with entries $\C$ at the pairs $(i,i)$ and zero otherwise. For the crossing $e_1^R$ obtained by taking a right adjoint of $e_1$, we have
	\[
	Z_W(e_1^R)=A_W^\vee=\begin{pmatrix}W^*&\C\\\C&\C\end{pmatrix}.
	\]
	Consider the surface with a bend in the wall giving the unit $1_{b_0}\Rightarrow e_1^R\circ e_1$. Its value is the matrix of linear maps $\eta:I_2\Rightarrow A_W^\vee\star A_W$, where
	\[
	A_W^\vee\star A_W=
	\begin{pmatrix} (W^*\otimes W)\oplus\C & W^*\oplus\C\\
		W\oplus\C & \C\oplus\C\end{pmatrix}.
	\]
	The diagonal entries of $\eta$ are given by
	\[
	\eta_{11}(1)=\left(\sum_{a=1}^2 w_a^*\otimes w_a,1\right),\qquad
	\eta_{22}(1)=(1,1),
	\]
	where $(w_a)$ is a basis for $W$ and $(w_a^*)$ is the dual basis. The off-diagonal entries are the unique maps out of the zero vector space. For the surface giving the counit $e_1\circ e_1^R\Rightarrow 1_{b_1}$, its value $\epsilon:A_W\star A_W^\vee\Rightarrow I_2$ has diagonal maps
	\[
	\epsilon_{11}:(W\otimes W^*)\oplus\C\to\C,\qquad
	(v\otimes f,z)\longmapsto f(v)+z,
	\qquad \epsilon_{22}(a,b)=a+b.
	\]
	We extend the first formula linearly, and take the unique maps to zero in the off-diagonal entries. Interchanging the dual factors in these constructions gives the left adjunction. We can use these formulas together with matrix composition and composition of linear maps to evaluate composites of the corresponding bordisms. Proposition~\ref{prop:univ} ensures the extension to the entire framed bordism category with these specified wall values.
	
	We can use these adjunction maps to compute the value of $Z_W$ on the annulus in Figure~\ref{fig:closed-wall}. Rescaling the interval, we write $M=S^1\times[0,1]$ and $D=S^1\times\{1/2\}$, with bulk labels $0$ below the wall and $1$ above it. We take the framing given by the periodic coordinate and the transverse coordinate, in the order prescribed by the framed crossing, with the induced framings on the boundary circles. We use the corresponding trace framing on a circle, namely the framing obtained by closing the identity interval in the periodic direction. Write $X=Z_W(b_0)$, $Y=Z_W(b_1)$ and $F=Z_W(e_1)$. We can calculate this annulus using the functoriality of categorical trace for right adjointable morphisms (see \cite[\S2.1, equation (2.1)]{HSS}). Write $\operatorname{Tr}_X(H)$ for the trace of an endomorphism $H$ of $X$, obtained by composing the coevaluation, $H\otimes 1$, the symmetry, and the evaluation.
	
	Cutting the annulus in the periodic direction gives the square which is the identity of $e_1$. To close this square, use the unit of the right adjunction on its incoming side, move the crossing past the cut, and use the counit on the outgoing side. The first and last operations are the bends of the wall discussed in Section~\ref{sec:singular}. The middle operation identifies the two cyclic orders of the crossing and its adjoint. Closing the cut identifies the two product collars without a twist in their framing. Thus the trace of the square is the framed annulus with a single closed wall, with the two boundary circles carrying the trace framings. In particular its value is the composite
	\[
	\operatorname{Tr}_X(1_X)\xrightarrow{\operatorname{Tr}_X(\eta)}
	\operatorname{Tr}_X(F^R F)\xrightarrow{\cong}
	\operatorname{Tr}_Y(F F^R)\xrightarrow{\operatorname{Tr}_Y(\epsilon)}
	\operatorname{Tr}_Y(1_Y).
	\]
	The middle isomorphism is the cyclicity isomorphism for the trace, geometrically obtained by moving the cut on the circle. We use throughout the trace framings and the adjunction data specified above.
	
	For a matrix endomorphism $H$ of the rank-$n$ object, the evaluation and coevaluation matrices give $\operatorname{Tr}(H)=\bigoplus_i H_{ii}$. Hence $Z_W(S^1_i)\cong\C^2$ for $i=0,1$, with summands indexed by the simple objects. More generally for a wall with matrix $A:X\to Y$ the unit on the $i$th summand maps into $\bigoplus_j A_{ji}^*\otimes A_{ji}$ by the sum of the coevaluations. Cyclicity interchanges these factors and rearranges the sum by the index $j$. The counit on the $j$th summand sums the evaluation maps over $i$. Thus the $(j,i)$ entry of the map on the circle values is
	\[
	\C\xrightarrow{\mathrm{coev}}A_{ji}^*\otimes A_{ji}
	\xrightarrow{\mathrm{sym}}A_{ji}\otimes A_{ji}^*
	\xrightarrow{\mathrm{ev}}\C.
	\]
	The resulting map is multiplication by $\dim_\C A_{ji}$. The bases for this calculation in the representation category are the trace classes of the identities of the simple representations, or equivalently their classes in $HH_0(\C[G])$ under the Morita description. These need not be the bases obtained from group elements. Applying the formula to $A_W$ gives
	\begin{equation}\label{eq:hopf-annulus}
		Z_W(M,D)=\begin{pmatrix}2&1\\1&1\end{pmatrix}:\C^2\longrightarrow\C^2.
	\end{equation}
	
	\subsection{The family of TFTs associated to the Hopf bundle}
	Let $H\to S^4=\mathbb H P^1$ be the tautological quaternionic line bundle, regarded as a complex vector bundle of rank two, whose unit sphere bundle is the Hopf fibration $S^7\to S^4$. Using the theories constructed above, we would like to take $W=H_x$ in \eqref{eq:hopf-wall} as $x$ varies over $S^4$. In the bimodule description we replace the multiplicity space of $\mathbf 1\otimes\mathbf 1^*$ by $H$ and take the other three multiplicity bundles to be trivial. Each individual wall is isomorphic to the one coming from the finite span \eqref{eq:dw-span-five}, and the transition functions of $H$ act by linear automorphisms of this bimodule.
	
	To describe the family in our bisimplicial space of TFTs, fix the theory $Z_{\C^2}$. For each $q$, an element of $C(\Delta^q,\GL_2(\C))$ gives an automorphism of the wall matrix $A_{\C^2}$ in $\TwoV_q$ by acting on the upper-left entry and by the identity on all other entries. In terms of functors, for $g\in\GL_2(\C)$ the natural isomorphism at $(V_1,V_2)$ is
	\[
	((g\otimes 1_{V_1})\oplus 1_{V_2},1_{V_1\oplus V_2}).
	\]
	To keep track of the restrictions to the two bulk theories, consider the homotopy fiber $P_q$ of
	\[
	\DTFT^w_{2,1,q,2}\xrightarrow{(d_1,d_0)}\TFT_{2,\TwoV,q,2}^2
	\]
	at the pair of constant bulk theories $(Z_G,Z_G)$, with their point values identified with $2$. The constant theories are obtained from the theory in coefficient degree zero by postcomposition with the functor $\TwoV_0\to\TwoV_q$ induced by the unique map $[q]\to[0]$. By Proposition~\ref{prop:univ}, this fiber is naturally equivalent to $N\GL_2(\V_q)$. The automorphisms above give a map from the nerve of the one-object groupoid with automorphism group $C(\Delta^q,\GL_2(\C))$ into this fiber, natural in $q$. Realizing in $q$ and applying Lemma~\ref{lem:singular} gives a map
	\[
	B\GL_2(\C)\longrightarrow |P_\bullet|\longrightarrow |q\mapsto\DTFT^w_{2,1,q,2}|.
	\]
	Composing with the classifying map of $H$ gives a family of TFTs with defects over $S^4$, in the sense of a map from $S^4$ to the realized space of theories in wall degree one. Equivalently, in local trivializations of $H$ the theory is $Z_{\C^2}$ and the transition functions of $H$ act by the natural isomorphisms above. In the usual clutching description of $H$ these functions are given on the equator $S^3$ by the standard representation $SU(2)\to\GL_2(\C)$, up to the choice of clutching convention.
	
	For each $q$, realization of a $1$-simplex in the wall direction gives a path between its two endpoint restrictions. Using the endpoint paths in the homotopy fiber $P_q$ to complete it to a loop at $Z_G$, and then realizing in $q$, we obtain a map $|P_\bullet|\to\Omega\BDTFT^w_{2,2}$. Thus the family gives a map $S^4\to\Omega\BDTFT^w_{2,2}$, based in the loop space at the loop corresponding to $A_{\C^2}$. Under Theorem~\ref{thm:rank}, this is the composite
	\[
	S^4\xrightarrow{\ A_H\ }|\GL_2(\V)|
	\longrightarrow\Omega|B\GL_2(\V)|,
	\qquad A_H=\begin{pmatrix}H&\underline\C\\\underline\C&\underline\C\end{pmatrix},
	\]
	where $\underline\C$ denotes the trivial line bundle. The second map sends a matrix to the path of its corresponding $1$-simplex, directed from vertex $0$ to vertex $1$. We use the convention that multiplication of loops is composition (the right factor is traversed first), so the triangle with successive edges $A,B$ represents the product $B\star A$. At a chosen basepoint $x_0\in S^4$, multiply on the right by the inverse of the loop corresponding to $A_H(x_0)$ and use the cancellation homotopy at $x_0$ to obtain a based family in the component of the constant loop. Taking its based homotopy class gives an element of $\pi_5\BDTFT^w_{2,2}$. Applying group completion, and translating the rank-two component to the component of zero, gives an element $\alpha_H\in\pi_5K(ku)$ by Theorem~\ref{thm:spectrum}.
	
	\subsection{The class in algebraic \texorpdfstring{$K$}{K}-theory}
	Recall from Section~\ref{sec:comparison-map} the map
	\[
	w:BBU_\otimes\longrightarrow B\GL_1(ku)\longrightarrow\Omega^\infty K(ku),
	\]
	where $BU_\otimes$ is the identity component of $\GL_1(ku)$. As in Section~\ref{sec:comparison-map}, we translate the rank-one component to the component of zero when taking homotopy groups. Let $\beta$ denote a Bott generator of $\pi_2ku$. We write $w_*(\beta^2)$ for the image of the element corresponding to $\beta^2$ under $\pi_5BBU_\otimes\cong\pi_4ku$, using the loop of a $1$-simplex directed from source to target in the free-module classifying space, as in \eqref{eq:compare}.
	
	\begin{proposition}\label{prop:hopf}
		With the orientation of $S^4$ chosen so that $[H]-2$ corresponds to $\beta^2$, the element $\alpha_H$ is $w_*(\beta^2)$. In particular, it has infinite order and does not lie in the image of $\pi_5\mathbb S[B^2U(1)]\to\pi_5K(ku)$.
	\end{proposition}
	\begin{proof}
		Let $u=[H]-2\in\widetilde{ku}^0(S^4)\cong\pi_4ku$. This is a generator. Indeed, the clutching function of $H$ generates $\pi_3U(2)$ and the inclusion $U(2)\to U$ induces an isomorphism on $\pi_3$, by the fibrations $U(m)\to U(m+1)\to S^{2m+1}$ for $m\geq2$. By Bott periodicity \cite{Bott} we may identify $u$ with $\beta^2$ after choosing the orientation.
		
		With the convention for composition in Section~7.2, the matrix comparison \eqref{eq:compare} takes $A_H$ to the family of automorphisms of $ku^{\oplus2}$ represented in $\Mat_2(ku^0(S^4))$ by
		\[
		\begin{pmatrix}2+u&1\\1&1\end{pmatrix}.
		\]
		Multiplying on the right by the inverse of its value at $x_0$ gives
		\begin{align*}
			\begin{pmatrix}2+u&1\\1&1\end{pmatrix}
			\begin{pmatrix}1&-1\\-1&2\end{pmatrix}
			&=\begin{pmatrix}1+u&-u\\0&1\end{pmatrix}\\
			&=\begin{pmatrix}1&1\\0&1\end{pmatrix}
			\begin{pmatrix}1+u&0\\0&1\end{pmatrix}
			\begin{pmatrix}1&-1\\0&1\end{pmatrix}.
		\end{align*}
		Here multiplication by the constant inverse corresponds to the translation in the loop space used to define $\alpha_H$. These matrix identities compute the class in $\pi_4\GL_2(ku)\cong\Mat_2(\pi_4ku)$ after translation to the identity. Conjugation by a component of $\GL_2(ku)$ acts on this group by the corresponding change of basepoint in $B\GL_2(ku)$. Under the map to $\Omega^\infty K(ku)$ this action becomes trivial, since the fundamental group of an infinite loop space acts trivially on higher homotopy groups. So $\alpha_H$ is also the image of the family represented by $\operatorname{diag}(1+u,1)$. This latter family is obtained by block sum of the family in $\GL_1(ku)$ corresponding to $u$ with the identity of $ku$. Since block sum with the identity induces stabilization, its class in $\pi_5K(ku)$ is $w_*(\beta^2)$.
		
		By \cite[Theorem 1.1(a)]{AR}, the sequence
		\[
		BBU_\otimes\xrightarrow{w}\Omega^\infty K(ku)
		\xrightarrow{K(\pi)}\Omega^\infty K(\Z)
		\]
		is a split homotopy fiber sequence after rationalization, where we take the fiber over the class of the free rank-one module and $\pi:ku\to H\Z$ is the zeroth Postnikov section. In particular $w$ is rationally injective on homotopy groups. Since $\pi_5BBU_\otimes\cong\Z$, it follows that $\alpha_H$ has infinite order. It spans the one-dimensional rational summand coming from $BBU_\otimes$ in degree five. On the other hand, $\pi_5\mathbb S[B^2U(1)]\otimes\mathbb Q=0$, so $\alpha_H$ cannot be in the image of the map of Theorem~\ref{thm:ausoni-map}.
	\end{proof}
	
	Note that the value of the annulus in \eqref{eq:hopf-annulus} is the same for each theory of this family. It is the family of isomorphisms of the wall values coming from the transition functions of $H$ which gives the nontrivial class in $K(ku)$.
	
	\subsection{Families of defects and the rational kernel of linearization}
	In the preceding example we used a rank-two vector bundle to vary a single entry of a weakly invertible matrix. We can do the same with bundles of arbitrary rank, without changing the two bulk theories. Let $k\geq1$ and choose a complex vector bundle $E\to S^{2k}$ of rank $r\geq1$ such that
	\[
	[E]-r=\beta^k\in\widetilde{ku}^0(S^{2k})\cong\pi_{2k}ku.
	\]
	Such a bundle exists by Bott periodicity \cite{Bott}, since a generator is represented by a clutching map $S^{2k-1}\to U(r)$ for sufficiently large $r$. Fix a trivialization of its fiber at a basepoint $x_0\in S^{2k}$. As before, let $Z_G$ be the framed restriction of the Dijkgraaf--Witten theory for $G=\Z/2$, with its point value identified with $2$. We consider the family of wall matrices
	\begin{equation}\label{eq:bott-wall}
		A_E=\begin{pmatrix} E&\underline\C\\ \underline\C^{\,r-1}&\underline\C\end{pmatrix},
		\qquad
		D_r=d(A_E(x))=\begin{pmatrix}r&1\\r-1&1\end{pmatrix}.
	\end{equation}
	The dimension matrix has determinant one. In particular, each of these matrices gives a weakly invertible wall between two copies of $Z_G$.
	
	\begin{proposition}\label{prop:bott-families}
		For every $k\geq1$, the family \eqref{eq:bott-wall} determines a class in $\pi_{2k+1}\BDTFT^w_{2,2}$ whose image in $\pi_{2k+1}K(ku)$ is
		\[
		\alpha_k=w_*(\beta^k).
		\]
		Here $\beta^k$ is regarded as an element of $\pi_{2k+1}BBU_\otimes\cong\pi_{2k}ku$. The class has infinite order, has zero image under linearization $K(\pi)$, and
		\[
		\ker\left(\pi_{2k+1}K(ku)\otimes\mathbb Q
		\xrightarrow{K(\pi)_*}\pi_{2k+1}K(\Z)\otimes\mathbb Q\right)
		=\mathbb Q\{\alpha_k\}.
		\]
		For $k\geq2$, $\alpha_k$ is not in the image of $\pi_{2k+1}\mathbb S[B^2U(1)]\to\pi_{2k+1}K(ku)$.
	\end{proposition}
	\begin{proof}
		For each $q$, take the constant wall with matrix $A_E(x_0)$ in $\TwoV_q$. The group $C(\Delta^q,\GL_r(\C))$ acts by isomorphisms on its upper-left entry and by the identity on all other entries. As in the construction of the Hopf family, this gives a map from the nerve of the one-object groupoid with this automorphism group into the degreewise homotopy fiber of the endpoint restriction at $(Z_G,Z_G)$, natural in $q$. After realizing in $q$ we compose the resulting map from $B\GL_r(\C)$ with the classifying map of $E$. Realizing in the wall direction using the two endpoint identifications gives a family of loops in $\BDTFT^w_{2,2}$ based at $Z_G$. Multiplying on the right by the inverse of the loop at $x_0$ gives a based map from $S^{2k}$ to the loop space. We use the composition convention of Section~7.2.
		
		Let $u=[E]-r$. Under the comparison \eqref{eq:compare}, the family is represented by the matrix $D_r+\left(\begin{smallmatrix}u&0\\0&0\end{smallmatrix}\right)$ over $ku^0(S^{2k})$. To translate to the identity we multiply on the right by $D_r^{-1}$. Since the first row of $D_r^{-1}$ is $(1,-1)$ for every $r$, we obtain
		\[
		\begin{pmatrix}r+u&1\\r-1&1\end{pmatrix}D_r^{-1}
		=\begin{pmatrix}1+u&-u\\0&1\end{pmatrix}.
		\]
		As in Proposition~\ref{prop:hopf}, conjugating $\operatorname{diag}(1+u,1)$ by $\left(\begin{smallmatrix}1&1\\0&1\end{smallmatrix}\right)$ gives this matrix. Since the fundamental group of the component of zero in $\Omega^\infty K(ku)$ acts trivially on higher homotopy groups, the two families have the same image in $\pi_{2k+1}K(ku)$. The diagonal family is obtained by stabilizing the family of units $1+u$, so this image is $w_*(\beta^k)$.
		
		The composite $K(\pi)\circ w$ is homotopic to the constant map at the class of the free rank-one module, since $\GL_1(H\Z)$ is discrete and the identity component of $\GL_1(ku)$ maps to its identity. By the rationally split fiber sequence of \cite[Theorem 1.1(a)]{AR}, $w$ is rationally injective and its rational image is the kernel of $K(\pi)_*$. Bott periodicity gives $\pi_{2k+1}BBU_\otimes\cong\Z$ with generator corresponding to $\beta^k$, and the remaining positive homotopy groups of $BBU_\otimes$ vanish. This proves the assertions about linearization and infinite order. For $k\geq2$, the calculation at the beginning of Section~\ref{sec:singular} gives $\pi_{2k+1}\mathbb S[B^2U(1)]\otimes\mathbb Q=0$. Thus the class $\alpha_k$, which has infinite order, cannot be obtained from ordinary TFTs.
	\end{proof}
	
	Notice that although the rank of the bundle $E$ may increase with $k$, both bulk theories are still the Dijkgraaf--Witten theory for $\Z/2$, of rank two. Moreover, pulling the family of walls back along a based map $S^{2k}\to S^{2k}$ of degree $m$ gives a family representing $m\alpha_k$, since the suspension of this map also has degree $m$. Taking $E=H$ when $k=2$ recovers Proposition~\ref{prop:hopf}. When $k=1$, the class $w_*(\beta)$ can also be obtained from rank-one ordinary TFTs using the inclusion $BU(1)\to BU_\otimes$ of complex lines.
	
	\begin{remark}\label{rem:chromatic-families}
		We can relate the classes of Proposition~\ref{prop:bott-families} to Ausoni's calculation of the $V(1)$-homotopy groups at primes $p\geq5$. Recall from \cite[Equation (3.2) and Definition 3.2]{Ausoni} that the class
		\[
		\sigma_k\in V(1)_{2k+1}K(ku)
		\]
		is obtained from the element of $\pi_{2k}BU_\otimes$ corresponding to the $k$th power of the Bott generator, by suspension into $BBU_\otimes$ and the map induced by $w$ in $V(1)$-homotopy. Thus, choosing $\beta$ compatibly with Ausoni's Bott generator, Proposition~\ref{prop:bott-families} identifies the image of our class under the coefficient map
		\[
		\pi_{2k+1}K(ku)\longrightarrow V(1)_{2k+1}K(ku),
		\qquad \alpha_k\longmapsto\sigma_k,
		\]
		induced by $\mathbb S\to V(1)$. In particular, the family associated to the quaternionic Hopf bundle gives $\sigma_2$.
		
		Recall from Section~8 the higher Bott element $b$. In \cite[Theorem 8.1]{Ausoni} the images of $\sigma_1,\ldots,\sigma_{p-2}$ under $K(ku)\to K(ku_p^\wedge)$ occur as generators of free $\mathbb F_p[b]$-summands of $V(1)_*K(ku_p^\wedge)$. Since $b^{p-1}=-v_2$ there, these classes are not $v_2$-torsion. So the families of defects above give integral representatives of classes from which height-two periodic families in Ausoni's calculation originate.
	\end{remark}
	
	\subsection{The image of spherical families}
	We would like to know which elements of the homotopy groups of $K(ku)$ can be obtained from maps from spheres into the spaces $\BDTFT^w_{2,n}$ before group completion. Let $s_n:\BDTFT^w_{2,n}\to\Omega^\infty_0K(ku)$ be the map induced by group completion, followed by translation by the negative of the constant rank-$n$ theory. We use the constant theory as the basepoint of $\BDTFT^w_{2,n}$.
	
	\begin{theorem}\label{thm:finite-rank-image}
		For $n\geq2$ and $d\geq2$, we have
		\begin{equation}\label{eq:finite-rank-image}
			\operatorname{im}(s_n)_*=w_*(\pi_dBBU_\otimes)
			=\begin{cases}
				\Z\{\alpha_k\}&d=2k+1,\ k\geq1,\\
				0&d\text{ even}.
			\end{cases}
		\end{equation}
		Here $\alpha_k=w_*(\beta^k)$ is the class of Proposition~\ref{prop:bott-families}. For $n=1$, the image is $\Z\{\alpha_1\}$ when $d=3$ and is zero in all other degrees $d\geq2$.
	\end{theorem}
	\begin{proof}
		By the comparison \eqref{eq:compare} and Theorem~\ref{thm:spectrum}, the map $s_n$ factors through $B\GL_n(ku)$. Let $j_n:B\GL_n(ku)\to\Omega^\infty_0K(ku)$ be the stabilization map with the rank translated to zero. For $d\geq2$,
		\[
		\pi_dB\GL_n(ku)\cong\pi_{d-1}\GL_n(ku)
		\cong\Mat_n(\pi_{d-1}ku).
		\]
		The action of $\pi_1B\GL_n(ku)\cong\GL_n(\Z)$ on this group is conjugation. The target of $j_n$ is a connected infinite loop space, so the action becomes trivial after applying $(j_n)_*$. We use the matrix trace to compute the resulting homomorphism, as in the degree-three calculation of \cite[Proof of Theorem 2.1(a)]{ADR}.
		
		Write $e_{ij}$ for the elementary matrix with its only nonzero entry a $1$ in position $(i,j)$. If $i\ne j$ and $x\in\pi_{d-1}ku$, conjugating $xe_{jj}$ by $I+e_{ij}$ gives
		\[
		(I+e_{ij})xe_{jj}(I-e_{ij})=xe_{jj}+xe_{ij}.
		\]
		Thus $(j_n)_*(xe_{ij})=0$. Conjugation by permutation matrices identifies the images of $xe_{ii}$ for all $i$. Under $\pi_dBBU_\otimes\cong\pi_{d-1}ku$, the class of $xe_{11}$ maps to $w_*(x)$ by stabilization from rank one. It follows that
		\begin{equation}\label{eq:matrix-trace-image}
			(j_n)_*(C)=w_*\big(\operatorname{tr}(C)\big),\qquad
			C\in\Mat_n(\pi_{d-1}ku).
		\end{equation}
		This also holds for $n=1$ by the definition of $w$. Since $\pi_*ku=\Z[\beta]$, the image of $(s_n)_*$ is contained in the right-hand side of \eqref{eq:finite-rank-image}. For $n=2$ the classes $\alpha_k$ are in the image by Proposition~\ref{prop:bott-families}. For $n>2$, taking block sum with $n-2$ constant rank-one theories gives the same classes in $K(ku)$. They have infinite order by Proposition~\ref{prop:bott-families}. Finally, for $n=1$ use $\BDTFT^w_{2,1}\simeq B^2U(1)$ and Theorem~\ref{thm:ausoni-map}.
	\end{proof}
	
	It follows that the rational image of $\pi_d\BDTFT^w_{2,n}$ for $n\geq2$ is the entire kernel of rational linearization for $d\geq2$. In degree one, Proposition~\ref{prop:dw-one} shows that the rank-two space already maps surjectively onto $\pi_1K(ku)\cong\Z/2$, and the rationalization of this latter group is zero.
	
	We can use the trace formula \eqref{eq:matrix-trace-image} to determine the class represented by a family of single walls whose matrix entries are complex vector bundles over a sphere.
	
	\begin{remark}
		Consider a family of single walls over $S^{2k}$ for $k\geq1$, with fixed bulk theories of rank $n$. Let $E=(E_{ij})$ be the matrix of complex vector bundles over $S^{2k}$ describing the wall values, with dimension matrix $D=(\operatorname{rank}E_{ij})\in\GL_n(\Z)$, and define the integer matrix $C$ by $[E_{ij}]-\operatorname{rank}E_{ij}=C_{ij}\beta^k$ in $\widetilde{ku}^0(S^{2k})$. Normalizing at the basepoint as in Proposition~\ref{prop:bott-families} gives $(D+C\beta^k)D^{-1}=I+CD^{-1}\beta^k$, so by \eqref{eq:matrix-trace-image} the resulting class in $\pi_{2k+1}K(ku)$ is $\operatorname{tr}(CD^{-1})\,\alpha_k$. In particular, varying the $(i,j)$ entry contributes $C_{ij}(D^{-1})_{ji}\,\alpha_k$, which vanishes whenever $(D^{-1})_{ji}=0$. For example, for the wall of Example~\ref{ex:extra-loop} with $D=\left(\begin{smallmatrix}1&1\\0&1\end{smallmatrix}\right)$, a bundle in the upper-right entry gives the zero class.
	\end{remark}
	
	\section{Virtual TFTs and homology spheres}\label{sec:virtual-families}
	\subsection{The monopole and the half-monopole}
	The image calculation of Theorem~\ref{thm:finite-rank-image} raises the question of how to represent classes that require group completion. In degree three we can see this explicitly using the calculation of Ausoni, Dundas and Rognes \cite{ADR}. Let $\mu$ be the image of the generator of $\pi_3B^2U(1)$ under the comparison with $K(ku)$, so $\mu=\alpha_1$ for compatible choices of generators. This is the class of the magnetic monopole regarded as a virtual 2-vector bundle. By \cite[Theorem 2.1 and Corollary 2.2]{ADR}, there is a decomposition
	\begin{equation}\label{eq:half-monopole}
		\pi_3K(ku)\cong\Z\{\varsigma\}\oplus\Z/24\{\nu\},
		\qquad \mu=2\varsigma-\nu,
	\end{equation}
	where $\varsigma$ is the half-monopole and $\nu$ is the image of the generator of $\pi_3\mathbb S$ under the unit of $K(ku)$. In their choice of generators the linearization sends $\varsigma$ to a generator $\lambda$ of $\pi_3K(\Z)\cong\Z/48$ and sends $\nu$ to $2\lambda$. In particular, $\Z\{\mu\}$ is its kernel.
	
	\begin{corollary}\label{cor:half-monopole}
		For every $n\geq1$, the image of $\pi_3\BDTFT^w_{2,n}\to\pi_3K(ku)$ is $\Z\{2\varsigma-\nu\}$. The image of the group completion of ordinary TFTs, i.e. of $\phi_*:\pi_3\mathbb S[B^2U(1)]\to\pi_3K(ku)$, is the subgroup $\Z\{2\varsigma\}\oplus\Z/24\{\nu\}$ of index two. In particular, the half-monopole can be obtained neither from a spherical family of weakly invertible defects at any finite bulk rank nor from a virtual ordinary TFT.
	\end{corollary}
	\begin{proof}
		The first assertion is Theorem~\ref{thm:finite-rank-image} together with \eqref{eq:half-monopole}. For the second, splitting off the basepoint of $B^2U(1)$ gives a splitting of spectra
		\[
		\mathbb S[B^2U(1)]\simeq\mathbb S\vee\Sigma^\infty K(\Z,3),
		\]
		where the second suspension spectrum is reduced. Since $K(\Z,3)$ is 2-connected, the stable Hurewicz map identifies the third homotopy group of its reduced suspension spectrum with $H_3(K(\Z,3);\Z)\cong\Z$. By Theorem~\ref{thm:ausoni-map}, the two summands of $\pi_3\mathbb S[B^2U(1)]$ map to $\nu$ and $\mu$, respectively. The subgroup generated by these elements is the subgroup generated by $2\varsigma$ and $\nu$, as required.
	\end{proof}
	
	In particular, linearization identifies the quotient of $\pi_3K(ku)$ by the subgroup represented by spherical families at finite rank with $\pi_3K(\Z)\cong\Z/48$. We would like to use this description of the quotient to construct a virtual family representing $\varsigma$.
	
	\subsection{Families over homology spheres}
	To see why it may help to change the parameter space, let $Z:Y\to\BDTFT^w_{2,n}$ be a family of TFTs with weakly invertible defects. Taking dimensions of the entries of the wall matrices gives a composite
	\[
	Y\xrightarrow{\ Z\ }\BDTFT^w_{2,n}\longrightarrow B\GL_n(\N)
	\longrightarrow B\GL_n(\Z),
	\]
	which classifies a local system of free abelian groups of rank $n$ on $Y$. We call this the \emph{dimension local system} of $Z$. By Lemma~\ref{lem:comparison-naturality}, applying linearization to the class of $Z$ amounts to taking the class of this local system in algebraic $K$-theory.
	
	When $Y=S^3$, the dimension local system is trivial since $S^3$ is simply connected. Thus the corresponding class in $\pi_3K(\Z)$ is zero, whereas the half-monopole maps to a generator. An integral homology $3$-sphere, on the other hand, may have nontrivial fundamental group, and its plus construction is still homotopy equivalent to $S^3$. This suggests that we consider families over integral homology spheres and apply the plus construction to their classifying maps.
	
	To carry this out for $d\geq2$, we recall the description of group completion in Section~7. Let
	\[
	X=\hocolim_n\BDTFT^w_{2,n},
	\]
	where the transition maps take block sum with a constant rank-one theory. By Proposition~\ref{prop:matrix-comparison} and the plus-construction description of Section~7, there are equivalences
	\begin{equation}\label{eq:stable-tft-plus}
		X\simeq B\GL_\infty(ku),\qquad X^+\simeq\Omega^\infty_0K(ku).
	\end{equation}
	In the homology sphere theorem of Hausmann and Vogel, the plus construction is taken with respect to the maximal locally perfect subgroup of the fundamental group. We first check that this agrees with the plus construction in \eqref{eq:stable-tft-plus}. By the stable matrix comparison we have $\pi_1X\cong\GL_\infty(\Z)$, and the plus construction in \eqref{eq:stable-tft-plus} kills its commutator subgroup $E_\infty(\Z)$. For $m\geq3$ the elementary group $E_m(\Z)$ is finitely generated, and the elementary commutator relations show that it is perfect. Thus its increasing union $E_\infty(\Z)$ is locally perfect. As the quotient $\GL_\infty(\Z)/E_\infty(\Z)$ is abelian, this is the maximal locally perfect subgroup of $\pi_1X$.
	
	\begin{definition}\label{def:hs-family}
		Let $M$ be a closed pointed oriented PL $d$-manifold with the integral homology of $S^d$, for $d\geq2$. A rank-$n$ family of TFTs with weakly invertible defects over $M$ is a pointed map $Z:M\to\BDTFT^w_{2,n}$. Two such families are stably homology cobordant if, after taking block sum with constant rank-one theories to reach a common rank, there is an oriented PL cobordism $W$ from $M_0$ to $M_1$ and a map $W\to\BDTFT^w_{2,N}$ restricting to the stabilized families on the boundary, up to pointed homotopy, such that
		\[
		H_*(W,M_i;\Z)=0\qquad (i=0,1).
		\]
		We require a PL arc in $W$ joining the two basepoints which maps to the basepoint of $\BDTFT^w_{2,N}$.
	\end{definition}
	
	For $M$ as in Definition~\ref{def:hs-family}, the fundamental group of $M$ is perfect since $H_1(M;\Z)=0$. It is also finitely generated since $M$ is a finite CW complex, so it is locally perfect. Thus $M^+$ is simply connected and has the integral homology of $S^d$. Choosing a disk in $M$ disjoint from the basepoint and collapsing the complement of its interior gives a pointed map $c:M\to S^d$ of degree one, with the orientation induced from $M$. The resulting map $c^+:M^+\to S^d$ is a homology equivalence between simply connected spaces and hence a homotopy equivalence.
	
	Given a family $Z$ over $M$, we can now stabilize and apply the plus construction to obtain the homotopy commutative diagram
	\begin{equation}\label{eq:hs-diagram}
		\begin{array}{ccc}
			M&\xrightarrow{\ Z\ }&X\\[3pt]
			\downarrow&&\downarrow\\[3pt]
			M^+\simeq S^d&\xrightarrow{\ Z^+\ }&X^+\simeq\Omega^\infty_0K(ku),
		\end{array}
	\end{equation}
	where the top map is the composite of $Z$ with the structure map $\BDTFT^w_{2,n}\to X$.
	
	\begin{definition}\label{def:virtual-spherical-family}
		For a family $Z:M\to\BDTFT^w_{2,n}$ as in Definition~\ref{def:hs-family}, we call the pointed homotopy class of the composite
		\[
		S^d\xrightarrow{(c^+)^{-1}}M^+\xrightarrow{Z^+}X^+
		\]
		the \emph{virtual family over $S^d$ associated to $Z$}.
	\end{definition}
	We use the orientation of $M$ to choose the degree-one map $c$. The homotopy class is independent of this choice, since $[M,S^d]$ is classified by degree for a $d$-dimensional CW complex $M$. Via \eqref{eq:stable-tft-plus} we regard this class, denoted by $[Z^+]$, as an element of $\pi_dK(ku)$.
	
	The use of acyclic maps in this construction is related to the description of virtual 2-vector bundles in \cite[Definition 4.8]{BDR}.
	
	We would like to determine which elements of $\pi_dK(ku)$ can be obtained from virtual families of this form. Write $\Omega_d^{\mathrm{HS}}(X)_{\mathrm{PL}}$ for the group of pointed maps from oriented integral PL homology $d$-spheres to $X$ modulo pointed PL homology cobordism, with addition given by connected sum. Hausmann and Vogel \cite{HV} show that the map from this group to $\pi_d(X^+)$ given by the plus construction is surjective for $d=3$ and is an isomorphism for $d\geq5$ (see \cite[Theorem 2.1]{Jahren}).
	
	\begin{theorem}\label{thm:hs-families}
		For $d=3$ or $d\geq5$, every element of $\pi_dK(ku)$ can be represented by a family of TFTs with weakly invertible defects over an oriented integral PL homology $d$-sphere, by the construction of \eqref{eq:hs-diagram}. For $d\geq5$, the group of stable homology cobordism classes of the families in Definition~\ref{def:hs-family}, with addition induced by connected sum, is isomorphic to $\pi_dK(ku)$.
	\end{theorem}
	\begin{proof}
		Since $M$ is a finite CW complex, every pointed map $M\to X$ factors up to pointed homotopy through some finite stage $\BDTFT^w_{2,n}$ of the filtered homotopy colimit. Thus every element of $\Omega_d^{\mathrm{HS}}(X)_{\mathrm{PL}}$ is represented by a finite-rank family.
		
		We also need to see that a pointed homology cobordism between two such families can be realized at some common finite rank. Let $W$ be the cobordism, let $J$ be the arc joining the basepoints and choose a finite triangulation of $W$ in which $A=\partial W\cup J$ is a subcomplex. After stabilizing the two families to the same rank, we obtain a map on $A$ by taking the constant map on $J$. The space of extensions of these data to $W$ is the homotopy fiber of
		\[
		\Map(W,X)\longrightarrow\Map(A,X)
		\]
		over the given map on $A$. Since both $W$ and $A$ are finite CW complexes, mapping out of either commutes with filtered homotopy colimits. These colimits also commute with finite homotopy limits in spaces, so the extension is represented at some finite stage. As $A\hookrightarrow W$ is a cofibration, we can arrange for the extension to agree with the prescribed map on $A$, in particular to be constant on $J$.
		
		It follows that the group of stable homology cobordism classes of these families is $\Omega_d^{\mathrm{HS}}(X)_{\mathrm{PL}}$, with addition given by connected sum. The result now follows from the theorem of Hausmann and Vogel and \eqref{eq:stable-tft-plus}.
	\end{proof}
	
	When $d=3$ we may also take the homology sphere to be smooth, since the smooth and PL versions agree in this dimension (see \cite[Remark 2.2]{Jahren}).
	
	\subsection{A family representing the half-monopole}\label{sec:half-representative}
	By Theorem~\ref{thm:hs-families}, there is a family of TFTs with weakly invertible defects over an integral homology $3$-sphere representing the half-monopole $\varsigma$. We can say a little more about the dimension local system of such a family. Suppose we start with a local system of finitely generated free abelian groups on an integral homology $3$-sphere whose classifying map represents $\lambda$ after stabilization and the plus construction. We will see that, up to adding a trivial summand, we can take this to be the dimension local system of a family representing $\varsigma$.
	
	To obtain such a local system, we apply the degree-three theorem of Hausmann and Vogel to $B\GL_\infty(\Z)$ and the class $\lambda\in\pi_3B\GL_\infty(\Z)^+$. Since a PL homology sphere is a finite CW complex, we obtain an oriented integral homology $3$-sphere $M$ and a pointed map $M\to B\GL_n(\Z)$ for some finite $n$ which represents $\lambda$ after stabilization and the plus construction. Fix any such map. It is determined up to pointed homotopy by a homomorphism
	\[
	\rho:\pi_1(M)\longrightarrow\GL_n(\Z).
	\]
	Since $\pi_1(M)$ is perfect, the image of $\rho$ is contained in $\operatorname{SL}_n(\Z)$. We would like to lift $B\rho$ along the map $B\GL_n(ku)\to B\GL_n(\Z)$. This map induces an isomorphism on fundamental groups. Moreover, $B\GL_n(\Z)$ is aspherical and
	\[
	\pi_2B\GL_n(ku)\cong\Mat_n(\pi_1ku)=0.
	\]
	It follows from the long exact sequence of homotopy groups that the homotopy fiber is $2$-connected. Since $M$ has dimension three, the obstructions to lifting $B\rho$ vanish.
	
	Stabilizing a choice of lift and using the equivalence $X\simeq B\GL_\infty(ku)$ of Proposition~\ref{prop:matrix-comparison}, we obtain a pointed map $M\to X$. As in the proof of Theorem~\ref{thm:hs-families}, this map factors up to pointed homotopy through some finite stage, giving a family
	\[
	Z_\rho:M\longrightarrow\BDTFT^w_{2,N}
	\]
	for some $N$. By the compatibility with dimensions in Proposition~\ref{prop:matrix-comparison}, its dimension local system agrees stably with the one classified by $\rho$. Increasing $N$ if necessary, we can take this local system to be the direct sum of the one classified by $\rho$ and a trivial local system of rank $N-n$. Applying Lemma~\ref{lem:comparison-naturality}, we have
	\[
	K(\pi)_*[Z_\rho^+]=\lambda.
	\]
	By \eqref{eq:half-monopole}, there is an integer $a$ such that $[Z_\rho^+]=\varsigma+a\mu$. Let $c:M\to S^3$ be a degree-one map as above and let $G_{-a}:S^3\to\BDTFT^w_{2,1}\simeq B^2U(1)$ classify the gerbe with Dixmier--Douady number $-a$. The family
	\begin{equation}\label{eq:half-representative}
		Z_\rho\oplus (G_{-a}\circ c):M\longrightarrow\BDTFT^w_{2,N+1}
	\end{equation}
	then represents the half-monopole after the plus construction. To see this, the second summand contributes $-a\mu$ by Theorem~\ref{thm:ausoni-map} and the fact that $c^+:M^+\to S^3$ preserves degree. Block sum induces addition on the group completion, giving the class $\varsigma+a\mu-a\mu=\varsigma$. Since the dimension local system of the rank-one family is trivial, this correction preserves the prescribed stable dimension local system.
	
	As in Section~9.1, we can use the framed Dijkgraaf--Witten theory for the cyclic group of order $N+1$ as the rank-$(N+1)$ bulk theory in the wall diagrams. The dimension monodromy of the family must be nontrivial, since its class maps to $\lambda$ under linearization.

	\appendix
	\section{A 2-fold complete Segal-space nerve for bicategories}\label{app:nerve}
	To regard the bicategories $\TwoV_q$ as $(\infty,2)$-categories, we use a nerve obtained from the coherent cellular nerve of Leinster \cite[Definition J]{Leinster} studied by Campbell \cite{Campbell}, together with the comparisons of models for higher categories of Ara \cite{Ara} and Bergner--Rezk \cite{BRII}. Our main interest here is in describing the underlying $(\infty,1)$-category of the resulting 2-fold complete Segal space, so that we can identify its groupoid completion with the classifying space used in Section~5. We work throughout with bicategories whose hom-categories are ordinary categories, as is the case for $\TwoV_q$ when the sets of continuous families of linear maps in a fixed degree $q$ are regarded as discrete.
	
	\subsection{The nerve of a bicategory}
	Recall that an object of $\Theta_2$ is of the form $[a;b_1,\ldots,b_a]$. We regard it as a strict $2$-category with objects $0,\ldots,a$ and hom-categories
	\[
	[a;b_1,\ldots,b_a](i,j)=
	\begin{cases}
		[b_{i+1}]\times\cdots\times[b_j]&i<j,\\
		*&i=j,\\
		\varnothing&i>j.
	\end{cases}
	\]
	Composition is given by concatenation of the factors. Let $\mathcal I_c$ denote the category with objects $0,\ldots,c$ and a unique morphism between any two objects. We regard an ordinary category as a bicategory with only identity $2$-morphisms.
	
	For a bicategory $\mathcal D$, write $N^{\mathrm{coh}}\mathcal D$ for its coherent cellular nerve. By \cite[\S3]{Campbell}, it is given by
	\[
	(N^{\mathrm{coh}}\mathcal D)_\theta
	=\operatorname{PsFun}_{\mathrm{nor}}(\theta,\mathcal D),
	\qquad \theta\in\Theta_2,
	\]
	where $\operatorname{PsFun}_{\mathrm{nor}}$ denotes the set of normal pseudofunctors, i.e. pseudofunctors whose identity constraints are identities. To obtain a nerve in bisimplicial spaces, we use the functor from $\Delta\times\Delta$ to $\Theta_2$ for the two categorical directions and use the groupoids $\mathcal I_c$ for the space direction.
	
	\begin{definition}\label{def:app-nerve}
		For a bicategory $\mathcal D$, define the trisimplicial set $N_2\mathcal D$ by
		\begin{equation}\label{eq:app-nerve}
			(N_2\mathcal D)_{a,b,c}
			=\operatorname{PsFun}_{\mathrm{nor}}([a;b,\ldots,b]\times\mathcal I_c,\mathcal D).
		\end{equation}
		In the first two indices the simplicial operators are given by precomposition with the maps in $\Theta_2$ coming from the functor
		\[
		d:\Delta\times\Delta\longrightarrow\Theta_2,\qquad
		([a],[b])\longmapsto[a;b,\ldots,b]
		\]
		of \cite[\S6.7]{Campbell}. In the last index they are given by the functors $\mathcal I_{c'}\to\mathcal I_c$ induced by maps $[c']\to[c]$ in $\Delta$. We view $N_2\mathcal D$ as a bisimplicial space by regarding $c\mapsto(N_2\mathcal D)_{a,b,c}$ as a simplicial set.
	\end{definition}
	
	A normal pseudofunctor $F:\mathcal D\to\mathcal E$ induces a map $N_2F$ by postcomposition. Also, since a normal pseudofunctor into a product is a pair of normal pseudofunctors, we have
	\[
	N_2(\mathcal D\times\mathcal E)\cong N_2\mathcal D\times N_2\mathcal E.
	\]
	These identifications are natural and compatible with the projections.
	
	\begin{proposition}\label{prop:app-complete}
		The bisimplicial space $N_2\mathcal D$ satisfies the homotopy Segal, completeness and essential constancy conditions for a 2-fold complete Segal space. Its mapping $(\infty,1)$-category from $x$ to $y$ is represented by the ordinary nerve $N(\mathcal D(x,y))$. The functor $N_2$ takes biequivalences to equivalences of $(\infty,2)$-categories.
	\end{proposition}
	\begin{proof}
		Let $\pi:\Theta_2\to\Delta$ denote the projection and write $K[c]=\pi^*N\mathcal I_c$, as in \cite[Example 7.16]{Campbell}. The right adjoint $t^!$ in Ara's comparison of 2-quasi-categories and $\Theta_2$-spaces is described in \cite[\S8.8]{Campbell} by the formula
		\[
		(t^!X)_{\theta,c}=\operatorname{Hom}(\Theta_2[\theta]\times K[c],X),
		\]
		where $\Theta_2[\theta]$ is the representable presheaf at $\theta$. Since $\mathcal I_c$ has only identity $2$-morphisms, $K[c]\cong N^{\mathrm{coh}}\mathcal I_c$. Similarly $N^{\mathrm{coh}}\theta\cong\Theta_2[\theta]$ for $\theta\in\Theta_2$. The coherent cellular nerve is fully faithful on normal pseudofunctors \cite[\S3]{Campbell} and preserves products. Hence
		\begin{align*}
			(t^!N^{\mathrm{coh}}\mathcal D)_{\theta,c}
			&\cong\operatorname{Hom}(N^{\mathrm{coh}}(\theta\times\mathcal I_c),N^{\mathrm{coh}}\mathcal D)\\
			&\cong\operatorname{PsFun}_{\mathrm{nor}}(\theta\times\mathcal I_c,\mathcal D).
		\end{align*}
		Restricting along $d$ we get a natural isomorphism
		\[
		N_2\mathcal D\cong d^*t^!N^{\mathrm{coh}}\mathcal D.
		\]
		By \cite[Corollary 5.11]{Campbell}, $N^{\mathrm{coh}}\mathcal D$ is a 2-quasi-category. By \cite[Theorem 8.4]{Ara}, $t^!N^{\mathrm{coh}}\mathcal D$ is a Rezk $\Theta_2$-space. In fact it is a weak 2-category in Rezk's sense by \cite[Theorem 8.12]{Campbell}. The restriction $d^*$ preserves the locality conditions by \cite[Proposition 6.3 and Corollaries 7.1--7.3]{BRII}. Thus an injectively fibrant replacement of $N_2\mathcal D$ in the category of bisimplicial spaces is a 2-fold complete Segal space. The replacement is a degreewise weak equivalence. We use $N_2\mathcal D$ to denote the $(\infty,2)$-category presented by this 2-fold complete Segal space.
		
		To compute the mapping category, let $Z=t^!N^{\mathrm{coh}}\mathcal D$. The maps $[0]\to[1;b]$ picking out the two objects give the endpoint restriction
		\[
		Z_{[1;b],\bullet}\longrightarrow Z_{[0],\bullet}\times Z_{[0],\bullet}.
		\]
		This is a Kan fibration by the injective fibrancy of the $\Theta_2$-space $Z$, so its fiber at $(x,y)$ computes the homotopy fiber. As $b$ varies, these fibers give the hom complete Segal space of $Z$. They also compute the mapping category in $d^*Z$, since $d([1],[b])=[1;b]$ and $d([0],[b])=[0]$. Taking the zeroth row in the space direction recovers the hom-quasi-category of $N^{\mathrm{coh}}\mathcal D$, as in the proof of \cite[Proposition 8.10]{Campbell}. This is the ordinary nerve of $\mathcal D(x,y)$ by \cite[Example 6.4]{Campbell}. The identification is natural under postcomposition, and composition is the one supplied by the composition comparisons in the coherent cellular nerve. In particular, a biequivalence induces equivalences on mapping categories and is essentially surjective on objects. This proves the final assertion by the Dwyer--Kan criterion for 2-fold complete Segal spaces \cite[\S8]{BRII}.
	\end{proof}
	
	For the computation of the classifying spaces in Section~5, we also need to identify the underlying $(\infty,1)$-category of this nerve. Write $\mathcal D_{\mathrm{iso}}$ for the bicategory with the same objects and $1$-morphisms as $\mathcal D$ and with only its invertible $2$-morphisms. Let $N_{\mathrm D}$ denote the Duskin nerve \cite{Duskin}, whose simplices are normal lax functors from ordinals. As all $2$-morphisms of $\mathcal D_{\mathrm{iso}}$ are invertible, its simplices are normal pseudofunctors. In particular, we have
	\begin{align*}
		(N_2\mathcal D)_{a,0,0}
		&\cong\operatorname{PsFun}_{\mathrm{nor}}([a],\mathcal D)\\
		&\cong\operatorname{PsFun}_{\mathrm{nor}}([a],\mathcal D_{\mathrm{iso}})\\
		&=N_{\mathrm D}(\mathcal D_{\mathrm{iso}})_a.
	\end{align*}
	This is also the identification of the underlying quasi-category of the coherent cellular nerve in \cite[Example 7.6]{Campbell}.
	
	\begin{proposition}\label{prop:app-comparison}
		There is a natural equivalence of $(\infty,1)$-categories
		\[
		\iota_1(N_2\mathcal D)\simeq N_{\mathrm D}(\mathcal D_{\mathrm{iso}}).
		\]
		If $\mathcal C$ is a bicategory with only invertible $2$-morphisms, the groupoid completion of $\iota_1(N_2\mathcal C)$ is naturally equivalent to the classifying space of $\mathcal C$ in the sense of \cite{CCG}.
	\end{proposition}
	\begin{proof}
		Let $Q=N_{\mathrm D}(\mathcal D_{\mathrm{iso}})$, which is a quasi-category by the result just recalled. For the underlying complete Segal space of $N_2\mathcal D$, we have
		\begin{align*}
			(N_2\mathcal D)_{a,0,c}
			&\cong\operatorname{PsFun}_{\mathrm{nor}}([a]\times\mathcal I_c,\mathcal D_{\mathrm{iso}})\\
			&\cong\operatorname{Hom}_{\mathrm{sSet}}(\Delta[a]\times N\mathcal I_c,Q).
		\end{align*}
		For the last identification, a map from the nerve of an ordinary category to $Q$ specifies an object for each object, a $1$-morphism for each arrow and an invertible composition cell for each composable pair. The compatibility for composable triples is the pseudofunctor axiom, and degeneracies impose normality. This is exactly the data of the indicated normal pseudofunctor. The formula on the right is Joyal--Tierney's complete Segal-space nerve of a quasi-category \cite[Theorems 4.11 and 4.12]{JT}, so it represents $Q$.
		
		Taking groupoid completion amounts to taking the realization of the quasi-category as a simplicial set. If $\mathcal C=\mathcal C_{\mathrm{iso}}$, this gives $|N_{\mathrm D}\mathcal C|$. Using the same reversal of vertices as in the proof of Theorem~\ref{thm:ordinary-space}, we can apply \cite[Theorem 6.2]{CCG} to see that the inclusion of the simplicial set of normal lax functors $[a]\to\mathcal C$ into the corresponding simplicial category of normal lax functors and transformations relative to objects induces a homotopy equivalence on classifying spaces, and that space agrees with the bicategorical classifying space by \cite[Theorem 6.4]{CCG}. These comparisons are natural for normal pseudofunctors. In the present case the normal lax functors are pseudofunctors and the transformations relative to objects are the invertible comparisons between the strings with fixed vertices. This proves the assertion.
	\end{proof}
	
	For example, let $\mathcal C$ be the one-object bicategory of a monoidal groupoid $\mathcal M$. A simplex of $N_{\mathrm D}\mathcal C$ consists of objects $M_{ij}$ of $\mathcal M$ for $i<j$, together with isomorphisms
	\[
	M_{jk}\star M_{ij}\xrightarrow{\sim}M_{ik}
	\]
	satisfying associativity on quadruples. Its degeneracies use identities and unitors. The simplicial groupoid of these data and compatible entrywise isomorphisms is the bar construction in the convention of \eqref{eq:bdrnerve}, related to \cite[Definition 3.8]{BDR} by the reversal described in Section~5.2. Proposition~\ref{prop:app-comparison} therefore gives
	\[
	\big(\iota_1N_2\mathcal C\big)^{\gpd}\simeq|N_{\mathrm D}\mathcal C|\simeq|B\mathcal M|.
	\]
	In particular, the second equivalence is induced by including the objects of the groupoids of triangular diagrams into their nerves. This is the bicategorical classifying-space comparison used for the BDR model in \cite[Example 3.3]{BBK}. Since these inclusions commute with postcomposition, the comparison preserves the wall values and their fusion data and is natural for the products and coefficient functors used in Section~5. The topology on the hom-groupoids is recovered by realization in the coefficient direction, as in that section.
	
	\begin{proposition}\label{prop:app-homs}
		For $n,m\geq0$, the mapping $(\infty,1)$-category from $n$ to $m$ in $N_2(\TwoV_q)$ is the ordinary nerve of the category of $m\times n$ matrices of finite free $C(\Delta^q,\C)$-modules. Its core is the space
		\begin{equation}\label{eq:app-homcore}
			\coprod_{(d_{ji})\in\N^{m\times n}}
			B\!\left(\prod_{j,i}C(\Delta^q,\GL_{d_{ji}}(\C))_{\mathrm{disc}}\right).
		\end{equation}
		The restriction of $\iota_1N_2(\TwoV_q)$ to the object $n$ and the weakly invertible matrices gives $\A_{q,n}^w$ of Section~5. Its groupoid completion is naturally equivalent to $|B\GL_n(\V_q)|$.
	\end{proposition}
	\begin{proof}
		By Proposition~\ref{prop:app-complete}, we can compute the mapping category directly in the bicategory $\TwoV_q$. Its core is the groupoid of matrices and invertible families of entry maps, giving \eqref{eq:app-homcore}. Proposition~\ref{prop:app-comparison} identifies the underlying $(\infty,1)$-category with the Duskin nerve of the bicategory obtained by retaining only the invertible $2$-morphisms. Restricting to the object $n$ and its weakly invertible matrices therefore gives the Duskin nerve of the one-object bicategory associated to $\GL_n(\V_q)$. Applying the bar comparison above identifies its groupoid completion with $|B\GL_n(\V_q)|$. Since these identifications use the matrices and their composition isomorphisms directly, they preserve the generating wall values and commute with the simplicial operators.
	\end{proof}
	
	\subsection{The symmetric monoidal structures on \texorpdfstring{$\TwoV$}{2V}}\label{app:monoidal}
	Recall that a symmetric monoidal structure on an $(\infty,2)$-category is given by a special functor $T:\mathrm{Fin}_*\to\operatorname{Cat}_{(\infty,2)}$, where $\mathrm{Fin}_*$ is the category of finite pointed sets. Thus $T(0_+)\simeq *$ and the singleton projections give equivalences $T(k_+)\simeq T(1_+)^k$. We use a construction modeled on \cite[\S5]{Osorno} for the Kronecker product. Write $[n]_0=\{1,\ldots,n\}$.
	
	\begin{definition}[The tensor diagram]\label{def:tensor-gamma}
		For $k_+=\{*,1,\ldots,k\}$ let $\mathcal T_q(k_+)$ be the bicategory with the following data, indexed by subsets of $\{1,\ldots,k\}$.
		\begin{enumerate}
			\item An object is a family of index sets $I_S=[n_S]_0$, with $I_\varnothing=[1]_0$, and bijections $\lambda_{S,T}:I_{S\cup T}\to I_S\times I_T$ for disjoint $S,T$, satisfying the unit, associativity and symmetry identities for products.
			\item A $1$-morphism $A:I\to J$ is a family of matrices $A_S:I_S\to J_S$, with $A_\varnothing=I_1$, together with invertible $2$-morphisms in $\TwoV_q$ whose entries are
			\begin{equation}\label{eq:tensor-decomp}
				\alpha_{S,T}(j,i):A_{S\cup T}(j,i)\xrightarrow{\sim}
				A_S(j_S,i_S)\otimes A_T(j_T,i_T),
			\end{equation}
			where the indices on the right are given by the decomposition bijections. These are continuous families on $\Delta^q$ satisfying the unit, associativity and symmetry identities for tensor products pointwise, with the indices identified by the $\lambda$.
			\item A $2$-morphism $f:A\Rightarrow A'$ is a family of $2$-morphisms $f_S:A_S\Rightarrow A'_S$ in $\TwoV_q$, with $f_\varnothing=1_{I_1}$, such that $(f_S\otimes f_T)\alpha_{S,T}=\alpha'_{S,T}f_{S\cup T}$ on each entry at every point of $\Delta^q$.
		\end{enumerate}
		Composition is componentwise matrix composition. The decomposition of $B\star A$ is obtained by applying the decompositions of $B$ and $A$ and then the interchange isomorphism
		\[
		(B_S\otimes B_T)\star(A_S\otimes A_T)
		\xrightarrow{\sim}(B_S\star A_S)\otimes(B_T\star A_T).
		\]
		Here the matrices are indexed using the $\lambda$. On each summand this is the map $(b_S\otimes b_T)\otimes(a_S\otimes a_T)\mapsto(b_S\otimes a_S)\otimes(b_T\otimes a_T)$, followed by distributivity over the intermediate indices. Identities have the canonical decompositions, and associators, unitors and compositions of cells are componentwise.
	\end{definition}
	
	\begin{proposition}\label{prop:tensor-gamma}
		The bicategories $\mathcal T_q(k_+)$ form a functor of $\mathrm{Fin}_*$ into bicategories and strict functors, natural in $q$. The singleton restriction $\mathcal T_q(k_+)\to\TwoV_q^k$ is a biequivalence. Applying $N_2$ gives the symmetric monoidal structure on $N_2(\TwoV_q)$ with multiplication the Kronecker product.
	\end{proposition}
	\begin{proof}
		The composition comparisons respect the subset decompositions, associators and unitors since both composites in each compatibility diagram agree on the summand indices and on pure tensors. In particular, matrix composition is compatible with the $\alpha$ by their associativity and symmetry identities. The bicategory axioms hold componentwise. A pointed map $h:k_+\to l_+$ induces a strict functor by restriction along inverse images of subsets not containing the basepoint.
		
		A family of singleton objects extends by taking ordered products of index sets. For fixed $I,J$, the ordered tensor products of singleton matrices, reindexed by the $\lambda$, extend any singleton $1$-morphism. The iterated $\alpha$ identify any $1$-morphism with this extension of its singleton data and uniquely determine its comparison-compatible $2$-morphisms from their singleton components. Hence singleton restriction is essentially surjective on objects and an equivalence on hom-categories. This also applies to the empty family. By Proposition~\ref{prop:app-complete} and preservation of products by $N_2$, the diagram is special. The fold map uses the Kronecker product with the comparison in Definition~\ref{def:tensor-gamma}. All constructions commute with precomposition of the entry maps along the affine maps of simplices.
	\end{proof}
	
	We can restrict this construction to weakly invertible matrices and invertible entry maps, since the Kronecker product of two unimodular dimension matrices is unimodular. Similarly, the Kronecker product of permutation matrices is a permutation matrix, so the construction also restricts to equivalence matrices.
	
	To construct the additive $\Gamma$-spaces used in Sections~3 and~5, we use Osorno's special $\Gamma$-bicategory $\mathbb W\GL(\V_q)$ \cite[Theorems 2.1 and 3.7, \S5.2]{Osorno}. With our ordered-basis conventions, direct sums concatenate bases, and zero summands contribute no basis vectors. Thus block sum is strictly associative and unital and satisfies
	\[
	(B\oplus B')\star(A\oplus A')=(B\star A)\oplus(B'\star A').
	\]
	The associators for matrix composition on the block sum restrict to the associators in the individual blocks, and the symmetry is given by the block permutations, as required in Osorno's construction. Since the operations are compatible with precomposition of entry maps, this gives a diagram natural in $q$ which restricts to equivalence matrices. Applying $N_2$ and taking groupoid completion of the underlying $(\infty,1)$-categories, we recover Osorno's additive classifying-space diagram by Proposition~\ref{prop:app-comparison}.
	
	Finally, we need to compare the additive $\Gamma$-space obtained by realization in $q$ with the one associated to the topological rig category $\V^\times$. In each nerve degree, the data of the diagrams at $k_+$ are matrices and comparison isomorphisms satisfying the compatibility equations for subsets of $\{1,\ldots,k\}$. The dimensions of the entries are discrete and the operations on the comparison isomorphisms are continuous. Just as in the proof of Theorem~\ref{thm:rank}, continuous families over $\Delta^q$ therefore give the singular simplices of the corresponding topological space of diagrams. The singular realization comparison commutes with all the subset restrictions, in particular those defining the fold map. At $1_+$ the comparison is an equivalence by Section~5. Since both diagrams are special by Osorno's construction and realization preserves finite products, it is an equivalence at every $k_+$. In this way we identify the additive structure on $\BDTFT^w_2$ with Osorno's additive $E_\infty$-space \cite[Theorem 3.8]{Osorno}. This is the structure used for group completion in Section~7, whereas the Kronecker product above gives the symmetric monoidal structure of the target for our TFTs.
	
\end{document}